\documentclass{biometrika}

\usepackage{amsmath}
\usepackage{amssymb}
\usepackage{mathtools}
\usepackage{newtxtext}
\usepackage[subscriptcorrection]{newtxmath}
\usepackage{graphicx}
\usepackage{booktabs}
\usepackage{multirow}
\usepackage{bm}

\usepackage{comment,longtable}
\usepackage{xcolor}

\newcommand{\Pn}{P_n}
\newcommand{\Pz}{P_0}

\graphicspath{{./}{./Bivariate_RealData_Analysis_Results_08142026/}}

\def\T{{\mathrm{\scriptscriptstyle T}}}
\def\E{\mathbb{E}}

\def\Var{\operatorname{var}}

\def\Ind{\mathbf{1}}

\def\CiD{\stackrel{d}{\longrightarrow}}

\long\def\ae#1{}

\newcommand{\yl}[1]{#1}
\newcommand{\ylon}{}
\newcommand{\ylb}[1]{#1}

\newcommand{\runinhead}[1]{\par\medskip\noindent\textit{#1}.\enspace}
\newcommand{\paragraph}[1]{\par\medskip\noindent\textit{#1}\enspace}

\begin{document}

\jname{Biometrika}
\jyear{2026}
\cyear{2026}
\markboth{}{Bivariate survival under right censoring}

\title{Nonparametric estimation of the bivariate survival function under right censoring}

\title{Nonparametric estimation of the bivariate survival function
under right censoring}

\author{A. ERTEFAIE$^\dagger$}
\affil{Department of Biostatistics, Epidemiology and Informatics,\\
University of Pennsylvania, Philadelphia, Pennsylvania, U.S.A.\\
ertefaie@upenn.edu}

\author{Y. LI$^\dagger$}
\affil{University of California, Berkeley, California, U.S.A.}

\author{\and M. J. VAN DER LAAN}
\affil{University of California, Berkeley, California, U.S.A.}

\maketitle
\thispagestyle{empty}

\begingroup
\renewcommand{\thefootnote}{\textdagger}
\footnotetext{These authors contributed equally to this work.}
\endgroup

\begin{abstract}
Bivariate right-censored data arise when two potentially censored event times are observed on the same unit, as in paired-organ studies. The nonparametric maximum likelihood estimator
of the joint survival function is generally inconsistent in this setting, because the
self-consistency equation asks that the mass of a singly censored observation be redistributed
along a half-line on which complete observations occur with probability zero.
We estimate the two half-line conditional survival functions externally, represent
them through conditional hazards fitted by the highly adaptive lasso, and define our
estimator as the root of the resulting modified self-consistency equation. A one-step
targeted maximum likelihood update along a multivariate universal least favourable
submodel removes the regularization bias of the cross-validated initial fit. We derive the
canonical gradients of the two plug-in terms and, through an implicit function theorem
for the self-consistency operator, show that the estimator is uniformly consistent and
that the scaled process converges weakly to a tight mean-zero Gaussian process.
We use a fold-based jackknife to construct pointwise confidence intervals without explicitly evaluating the estimator’s influence function. Simulations and an analysis of the Diabetic Retinopathy Study
illustrate the proposal.
\end{abstract}


\section{Introduction}
Bivariate censored survival data arise in many biomedical applications where two event times are of interest but may be incompletely observed—for example, the joint time to graft failure and death in transplant studies, the progression of disease in two organs, or paired outcomes in ophthalmologic studies. In such settings, the parameter of interest is typically the joint survival function  or the associated failure-time distribution, together with features of the dependence structure. However, right, interval, or more complex censoring patterns make standard product-limit methods inadequate and pose substantial challenges for nonparametric estimation. In fact, as noted by \cite{gill1992}, the analysis of censored multivariate data is a “{\it notoriously tough}” problem.

\cite{efron1967} showed that the nonparametric maximum likelihood estimator (NPMLE) for incomplete data can be characterized as the solution to a self-consistency equation \citep{gill1989}. This equation can be solved using the Expectation-Maximization (EM) algorithm, which iteratively redistributes the empirical mass across the regions compatible with each observation until the self-consistency condition is satisfied \citep{dempster1977maximum,turnbull1976empirical}. In the  context of bivariate censored data, each observation initially gets a mass $1/n$, which needs to be redistributed over the half-lines and quadrants induced by singly and doubly censored observations.  The redistribution must be informed by complete observations on those lines or regions. However, the probability of having complete observations on half-lines is zero, which leads to the main challenge in solving the self-consistency equation in bivariate survival data subject to censoring. In fact, \cite{tsai1986} showed that in such settings, the NPMLE is generally not consistent. In univariate censored data, there is a positive probability of observing complete data following any censored observation time, which makes redistribution of the mass $1/n$ possible and leads to the Kaplan–Meier estimator.

The inconsistency of the NPMLE motivated several alternative estimators.  \citet{dabrowska1988} proposed a bivariate analogue of the Kaplan–Meier estimator based on a product-integral representation of the joint survival function in terms of marginal and interaction hazards. The estimator extends the univariate product-limit construction to the plane and yields marginal Kaplan–Meier estimators. However, the resulting estimator is not guaranteed to be a proper survival function in finite samples and may exhibit non-monotonicity under realistic censoring schemes. \citet{prentice1992covariance} proposed an alternative estimator based on conditional hazard representations of the joint survival function. Their construction yields a Volterra-type integral equation, whose solution is expressed through a Peano series. Simulation studies \citep{vanderlaan1997nonparametric} suggest that the Prentice–Cai and Dabrowska estimators have very similar finite-sample behaviour in common continuous-data settings, although they can differ for discrete distributions and neither unmodified construction is guaranteed to be a proper survival function in every finite sample. Other estimators include  smoothing-based estimators built from conditional survival functions \citep{tsai1986}, as well as approaches derived from integral equation representations of the survival function \citep{bickel1988}. Additional estimators have been proposed by \citet{campbell1981}, \citet{campbell1982}, \citet{langberg1982}, and \citet{hanley1983}.

\cite{pruitt1991strong} proposed to estimate the conditional density of survival on half-lines using a kernel density estimator and plug it into the self-consistency equation. Because these estimated conditional densities are held fixed and are not updated by the EM algorithm, the resulting estimator solves a modified self-consistency equation. This approach, however, inherits the shortcomings of kernel density based estimators such as sensitivity to bandwidth selection, and poor performance  when the underlying distribution is skewed or heavy-tailed. \Citet{van1996efficient} showed that Pruitt's estimator will be consistent when   undersmoothed properly. However, the proposed undersmoothing criterion is asymptotic and there is no data-driven approach for selection of such a bandwidth. \Citet{van1996efficient} also showed that Pruitt's estimator is not asymptotically efficient
(except at some special points), %
 and proposed an efficient estimator, which modifies the data and uses interval-censoring machinery to “repair” the NPMLE and obtain an efficient estimator of the bivariate survival function. Related work by \cite{betensky1999non} developed an NPMLE for bivariate interval-censored data using constrained convex optimization, establishing existence and uniqueness and giving algorithms for computation. %

We propose a new nonparametric estimator of the bivariate survival function that combines the classical self-consistency framework with modern machine learning. The estimator is defined as the solution to a modified self-consistency equation in which the two half-line conditional survival functions are estimated externally. Specifically, we represent these half-line conditional survival functions through conditional hazard functions and estimate the hazards using the highly adaptive lasso \citep{van2017generally}. This avoids the main difficulty in the original EM/self-consistency equation: singly censored observations require redistribution of mass along half-lines, but fully observed events fall exactly on those half-lines with probability zero. The resulting estimator is not the NPMLE; rather, it is a modified self-consistency estimator that uses highly adaptive lasso-based nuisance estimates to stabilize the redistribution of mass for singly censored observations. To quantify uncertainty, one could in principle use resampling methods. However, classical approaches such as the nonparametric bootstrap are computationally prohibitive in this setting because they require repeatedly refitting the highly adaptive lasso nuisance estimators and re-solving the modified self-consistency equation. To address this challenge, we propose a novel V-fold jackknife procedure for constructing confidence intervals.

The contributions of this paper are fourfold. First, we develop a flexible nonparametric estimator of the bivariate survival function within the self-consistency framework by replacing the half-line conditional survival functions with highly adaptive lasso-based estimators of the corresponding conditional hazards. Second, we derive asymptotic linear representations for the two plug-in terms in the modified self-consistency equation that involve these estimated half-line conditional survival functions. These representations provide the key input for studying the effect of nuisance-function estimation. Third, using an implicit function theorem, we establish uniform consistency and weak convergence of the proposed bivariate survival estimator as a stochastic process. Fourth, we introduce a computationally efficient V-fold jackknife procedure for inference, which avoids repeatedly solving the modified self-consistency equation under the nonparametric bootstrap. This approach also provides a practical inference strategy for Pruitt’s estimator \citep{pruitt1991strong}, for which bootstrap inference is computationally burdensome and lacks clear theoretical justification due to its reliance on kernel-based nuisance estimation.

\section{Notation}
Let $T=(T_1,T_2)\sim F$ denote the bivariate failure time with the corresponding bivariate survival function $S$. Also, let $C=(C_1 ,C_2)\sim G$ be the bivariate censoring variables with the corresponding bivariate survival function $\Bar{G}$. Let $\delta_{1i} =I(T_{1i} \leq C_{1i})$ and $\delta_{2i}=I(T_{2i} \leq C_{2i})$. Under right censoring, we observe $n$ independent and identically distributed copies of  $O_i=(Y_{1i},Y_{2i},\delta_{1i},\delta_{2i})\sim P_{F,G}$ where  $(Y_{1i},Y_{2i})= (T_{1i} \wedge C_{1i},T_{2i} \wedge C_{2i})$ and $P_{F,G}$ is a distribution function indexed by $F$ and $G$. A censored sample will contain fully observed data when $(\delta_{1i},\delta_{2i})=(1,1)$; partially observed data when $(\delta_{1i},\delta_{2i})=(1,0)$ or $(\delta_{1i},\delta_{2i})=(0,1)$; and doubly censored data when $(\delta_{1i},\delta_{2i})=(0,0)$. We define the corresponding failure counting processes as $N_1(u)=I(Y_1 \leq u,\delta_1=1)$ and $N_2(u)=I(Y_2 \leq u,\delta_2=1)$. 

We assume $T=(T_1,T_2)$ is independent of $C=(C_1 ,C_2)$ to make $F$ and $G$ identifiable from the observed data distribution $P_{F,G}$. We use lower case letters to denote realizations of random variables. We are interested in the bivariate survival function $S(t_1,t_2) = \mathrm{pr}(T_1>t_1,T_2>t_2)$.  We use \(\|f\|_v^*\) to denote the sectional variation norm of a function \(f\).

\section{Self-consistency equation} \label{sec:sc}

For a candidate bivariate survival function \(S\) and an observed-data distribution \(P\), define the self-consistency operator
\[
U^*(S,P)(t)
=
S(t)-\int P_S(T>t\mid O=o)\,dP(o),
\]
where \(P_S(T>t\mid O=o)\) denotes the conditional probability induced by \(S\). The bivariate survival function \(S\) satisfies 
$U^*(S,P)=0$.
Equivalently, $S(t)=\int P_S(T>t\mid O=o)\,dP(o)$. 
Let $P_{11}(.) = P(Y\leq ., \delta=(1,1))$ be the sub-distribution of doubly uncensored observations. Similarly, we define and denote sub-distributions for $\delta=(0,1)$, $\delta=(1,0)$ and $\delta=(0,0)$  as $P_{01}$, $P_{10}$ and $P_{00}$, respectively.  
Define the survival functions on the half-lines corresponding to the singly censored observations as 
\begin{align}
    W_{1}(t_1,y_1,y_2) &= P(T_1>t_1 \mid T_1>y_1, T_2=y_2),\\
    W_{2}(t_2,y_1,y_2) &= P(T_2>t_2 \mid T_2>y_2, T_1=y_1).    
\end{align}
Then, the self-consistency equation for the bivariate survival function can be presented as
\begin{align*}
    S(t) = \int_{t_1}^\infty \int _{t_2}^\infty dP_{11}(y_1,y_2)
    &+\int_{0}^\infty \int _{t_2}^\infty W_{1}(t_1,y_1,y_2) dP_{01}(y_1,y_2) \\
    &+\int_{t_1}^\infty \int _{0}^\infty W_{2}(t_2,y_1,y_2) dP_{10}(y_1,y_2)\\
    &+\int_{0}^\infty \int _{0}^\infty \frac{S(t_1 \vee y_1,t_2 \vee y_2)}{S(y_1,y_2)} dP_{00}(y_1,y_2).
\end{align*}

An NPMLE $S_n$ solves $U^*(S_n,P_n)=0$, where $P_n$ is the empirical distribution of $O_1,\ldots,O_n$ \citep{efron1967,gill1989}. It can be computed by the EM algorithm \citep{dempster1977maximum,turnbull1976empirical}, which iterates $S\mapsto\int P_S(T>\cdot\mid O=o)\,dP_n(o)$: each observation carries mass $1/n$, and the mass of a censored observation is redistributed over its half-line or quadrant in proportion to the current estimate. For continuous data the uncensored observations fall on the half-line of a singly censored one with probability zero, so this redistribution is not informed by them and the NPMLE is inconsistent \citep{tsai1986}. \citet{pruitt1991strong} therefore estimated $W_1$ and $W_2$ beforehand by kernel-weighted product-limit estimators, computed from the observations in a strip around each half-line, and held them fixed in the iteration \citep[Section~3.1]{vanderlaan1997nonparametric}. His estimator depends on a bandwidth for which no data-driven choice is available; uniform consistency, weak convergence and the validity of a bootstrap that resamples from smoothed estimates have been established for a modification of it under smoothness conditions \citep[Section~3.1]{vanderlaan1997nonparametric}.

\section{The proposed estimation procedure} \label{sec:est}
\subsection{The modified self-consistency equation}
Let $P_n$ be the empirical distribution function of $O_i=(Y_{1i},Y_{2i},\delta_{1i},\delta_{2i})$, $i=1,2,\cdots,n$,  and $P_{n11}$, $P_{n01}$, $P_{n10}$, $P_{n00}$ its subdistributions for $\delta=(1,1),(0,1),(1,0),(0,0)$. An NPMLE solves the equation of Section~\ref{sec:sc} with these empirical subdistributions in place of $P_{11},\ldots,P_{00}$ and with $W_1$, $W_2$ replaced by the half-line conditional survival functions induced by the estimate itself; for continuous data the uncensored observations carry no information about the latter. We instead replace $W_1$ and $W_2$ by estimators $W_{1n}$ and $W_{2n}$ that are computed beforehand and held fixed, and define $S_n$ as a solution of the modified self-consistency equation
\begin{equation}\label{eq:msc}
S_n(t)=\Psi_n(t)+\int_0^\infty\int_0^\infty\frac{S_n(t_1\vee y_1,t_2\vee y_2)}{S_n(y_1,y_2)}\,dP_{n00}(y_1,y_2),
\end{equation}
where
\begin{align*}
\Psi_n(t)={}&\int_{t_1}^\infty\int_{t_2}^\infty dP_{n11}(y_1,y_2)+\int_0^\infty\int_{t_2}^\infty W_{1n}(t_1,y_1,y_2)\,dP_{n01}(y_1,y_2)\\
&+\int_{t_1}^\infty\int_0^\infty W_{2n}(t_2,y_1,y_2)\,dP_{n10}(y_1,y_2)
\end{align*}
collects the terms that do not involve $S_n$. The asymptotic behaviour of $S_n$ is therefore driven by the two terms of $\Psi_n$ that involve $W_{1n}$ and $W_{2n}$.

We estimate $W_1$ and $W_2$ through conditional hazards. Let $d\Lambda_1(u\mid y_2)=P(Y_1\in du,\delta_1=1\mid Y_1\ge u,Y_2=y_2,\delta_2=1)$ be the hazard of an observed failure of the first coordinate among the subjects whose second coordinate is an observed failure at $y_2$, and define $d\Lambda_2(u\mid y_1)$ in the same way with the coordinates interchanged. Under Assumption~\ref{assump:indep} of Section~\ref{sec:th}, $d\Lambda_1(u\mid y_2)=\mathrm{pr}(T_1\in du\mid T_1\ge u,T_2=y_2)$, so that $W_1=W_1(\Lambda_1)$ and $W_2=W_2(\Lambda_2)$, where
\begin{align}
W_{1}(\Lambda_1)(t_1,y_1,y_2)&=\prod_{u\in(y_1,\,t_1\vee y_1]}\{1-d\Lambda_1(u\mid y_2)\},\label{eq:estw1}\\
W_{2}(\Lambda_2)(t_2,y_1,y_2)&=\prod_{u\in(y_2,\,t_2\vee y_2]}\{1-d\Lambda_2(u\mid y_1)\}.\label{eq:estw2}
\end{align}
Given estimators $\Lambda_{1n}$ and $\Lambda_{2n}$, constructed in Section~\ref{sec:target}, we set $W_{kn}=W_k(\Lambda_{kn})$ $(k=1,2)$.

Let $\mathcal M$ be the model for the distribution of $O$ implied by Assumption~\ref{assump:indep}, and $\mathcal M^{+}\supset\mathcal M$ the nonparametric model. In $\mathcal M$ the hazards $\Lambda_1$ and $\Lambda_2$ are induced by one bivariate failure-time distribution and are not variation independent; in $\mathcal M^{+}$ they are defined by the displays above and this compatibility constraint is ignored. The two terms of $\Psi_n$ that involve $W_{1n}$ and $W_{2n}$ estimate
\begin{align}
\Upsilon_1(\Lambda_1;P_0,t)&=\int_0^\infty\int_{t_2}^\infty W_1(\Lambda_1)(t_1,y_1,y_2)\,dP_{01}(y_1,y_2),\label{eq:Ups1}\\
\Upsilon_2(\Lambda_2;P_0,t)&=\int_{t_1}^\infty\int_0^\infty W_2(\Lambda_2)(t_2,y_1,y_2)\,dP_{10}(y_1,y_2),\label{eq:Ups2}
\end{align}
where $P_{01}$ and $P_{10}$ are the subdistributions of $P_0$. We write $\Upsilon_k(t)=\Upsilon_k(\Lambda_k;P_0,t)$ and $\Upsilon_{kn}(t)=\Upsilon_k(\Lambda_{kn};P_0,t)$. The two arguments are kept apart because the error of each term splits into an empirical-process part, due to replacing $P_{01}$ and $P_{10}$ by $P_{n01}$ and $P_{n10}$, and the part $\Upsilon_{kn}(t)-\Upsilon_k(t)$ due to estimating the hazard. Theorem~\ref{th:w1w2} shows that $\Lambda_k\mapsto\Upsilon_k(\Lambda_k;P_0,t)$ is pathwise differentiable in $\mathcal M^{+}$ and gives its canonical gradient. Since $\mathcal M\subset\mathcal M^{+}$, this is a gradient, but in general not the canonical gradient, in $\mathcal M$, so the resulting estimator need not be efficient in $\mathcal M$.

\subsection{The targeted learning approach}\label{sec:target}

We estimate the conditional hazards using an initial highly adaptive
lasso fit followed by a targeted maximum likelihood update to reduce
regularization bias. For $k=1,2$, the conditional cumulative hazard $\Lambda_k$ is estimated from the the $n_k$ subjects with $\delta_{3-k}=1$, treating $(Y_k,\delta_k)$ as a right-censored response and the observed failure time $Y_{3-k}$ as a covariate.
 We use a
piecewise-constant hazard model with a highly adaptive lasso basis
expansion of the log-hazard. Using the corresponding Poisson likelihood
representation, with exposure offsets, the coefficients are estimated
by $\ell_1$-penalized Poisson regression, with the penalty selected
by $V$-fold cross-validation. This initial fit gives $\Lambda_{kn}$ and, through \eqref{eq:estw1} and \eqref{eq:estw2}, $W_{1n}$ and $W_{2n}$.

The penalty is tuned for the hazards, not for $\Upsilon_1$ and $\Upsilon_2$. The proof of Theorem~\ref{th:w1w2} shows that, up to terms that are $o_p(n^{-1/2})$ under its assumptions, $\Upsilon_{kn}(t)-\Upsilon_k(t)=(P_n-P_0)D^*_{\Upsilon_k,t}-P_nD^*_{\Upsilon_{kn},t}$, where $D^*_{\Upsilon_k,t}$ is the canonical gradient of Theorem~\ref{th:w1w2}(a) and $D^*_{\Upsilon_{kn},t}$ is its estimate at the fitted hazard. This is why Theorem~\ref{th:w1w2}(b) assumes $P_nD^*_{\Upsilon_{kn},t}=o_p(n^{-1/2})$ uniformly in $t$, which a cross-validated fit need not satisfy. We therefore propose an update rule of the initial fits so that these empirical means become negligible. %

Let $\eta^{(k)}=\log\lambda_k$ denote the current conditional
log-hazard. A perturbation of $\eta^{(k)}$ in the direction of a bounded function $h(u,y)$ has score
\[
A_k(h)(O)=\delta_{3-k}\int h(u,Y_{3-k})\left\{dN_k(u)-I(Y_k\ge u)\,d\Lambda_k(u\mid Y_{3-k})\right\}, \qquad k=1,2.
\]
Corollary~\ref{coro:collapse} provides explicit functions
$H_t^{(k)}$ such that
\[
D^*_{\Upsilon_k,t}=A_k(H_t^{(k)}).
\]
The functions $H_t^{(k)}$ are the clever covariates: perturbing the log-hazard
in direction $H_t^{(k)}$ produces the corresponding canonical
gradient as the likelihood score.

Consider a finite number of  targeting points $t^{(1)},\ldots,t^{(m)}$. Let $d_{k,\ell}
=
P_nD^*_{\Upsilon_k,t^{(\ell)}}$ and $\bm d_k=(d_{k,1},\ldots,d_{k,m})^\top$ evaluated at the current fit,  with Euclidean norm $\|d_k\|$. Starting from the initial fit, and separately for $k=1,2$, we repeat the update
\begin{equation}\label{eq:update}
\eta^{(k)}\leftarrow\eta^{(k)}+\epsilon\sum_{\ell=1}^{m}\frac{d_{k,\ell}}{\|d_k\|}\,H^{(k)}_{t^{(\ell)}},
\end{equation}
where $\epsilon>0$ is the step size. We recomputing $d_k$ and the clever covariates before each step; like the initial fit. The key intuition of this update rule is that the score of the perturbation in \eqref{eq:update} has empirical mean $\|d_k\|$, so a sufficiently small step increases the log-likelihood while $d_k\neq 0$. As $\epsilon\to 0$ the iterates trace a single path, the universal least favourable submodel of \citet{van2016one}, and at a maximum of the likelihood on this path all $m$ score equations $d_{k,\ell}=0$ hold. that is the main objective of the update procedure (i.e., $P_nD^*_{\Upsilon_k,t^{(\ell)}}=0$) is achieved. The update is one-step in this sense: for each $k$, one maximization along one path addresses all $m$ equations, whereas the iterative targeted maximum likelihood estimator fits a new submodel at each iteration \citep{van2018targeted}.

The updated hazards yield conditional survival estimates
$W_{1n}^{*}$ and $W_{2n}^{*}$ through the product-integral
representations above. Our final estimator $S_n$ solves the
modified self-consistency equation with these updated conditional
survivals held fixed. Details of the initial fitting, justification of the update rule, stopping criterion, and numerical implementation are
provided in Section~\ref{s:tmle} of the Supplementary Material.

\section{Inference using V-fold Jackknife} \label{sec:jack}

In Section \ref{sec:th}, we show that the proposed bivariate survival estimator is uniformly consistent and that $n^{1/2}(S_n-S_0)$ converges weakly to a mean-zero Gaussian process. \cite{cai2020nonparametric} showed that the nonparametric bootstrap is consistent for estimating the normal limit distribution of the plug-in highly adaptive lasso estimator. This result implies that the variance of the estimator can be estimated using a nonparametric bootstrap approach. While this is appealing, from a computational perspective, bootstrap methods are not practical in this setting. To address this limitation, we propose a novel V-fold jackknife variance estimator \cite{li2026v}. The approach is broadly applicable to estimators whose influence function — and hence closed-form variance expression — is unavailable including estimators for interval censored data and non-$\sqrt n$ estimators (e.g., dose response curve estimators).

\begin{remark}
    Nonparametric bootstrap validity is generally not automatic for machine-learning-based estimators. In particular, when the estimator depends on adaptive nuisance estimation or other smoothing steps, the bootstrap may fail to consistently reproduce the sampling distribution of the estimator \citep{cai2020nonparametric}. This issue is also relevant for Pruitt-type estimators, where the unknown components of the self-consistency equation are estimated by kernel smoothing. Since these estimators rely on smoothing-based nuisance estimation rather than on a finite-dimensional influence-function representation, bootstrap validity is not immediate and, to our knowledge, no general valid inference procedure has been established for that estimator. From this perspective, the proposed V-fold jackknife provides the first principled route to valid large-sample inference for estimators of the Pruitt type, including our HAL-based modification.
\end{remark}

The data set is randomly divided into $V$ mutually exclusive and exhaustive sets; each set is of approximate size $n V^{-1}$. The empirical distribution of a  validation sample is denoted as  $P_{n,v}^1$, for $v=1,\cdots,V$. We also denote $P_{n,-v}$ as the empirical distribution of data that excludes the $v$th fold. Let $S_n(t)$ and $S_{n,-v}(t)$ denote the full-sample and $P_{n,-v}$ based solutions of the modified self-consistency equation (\ref{eq:msc}). Let $IC_{Jack}(v) = V S_n(t)-(V-1)S_{n,-v}(t) $ and $S_{n,Jack} = V^{-1} \sum_{v=1}^V IC_{Jack}(v)$. We define the V-fold jackknife variance estimator   as
\begin{align} \label{eq:jackest}
    \hat \sigma_{Jack}^2=(V-1)^{-1}\sum_v\{IC_{Jack}(v)-S_{n,Jack}\}^2.
\end{align}
Define the jackknife standard error $\widehat{SE} = \hat \sigma_{Jack} / V^{1/2}$. The $V$-fold jackknife $(1-\alpha)$-level confidence interval for $S(t)$ is
\begin{align} \label{eq:ci}
        S_n(t) \pm t_{V-1,\,1-\alpha/2}  \widehat{SE},
\end{align}
where $t_{V-1,\,1-\alpha/2}$ denotes the $(1-\alpha/2)$-quantile of the Student $t$-distribution with $V-1$ degrees of freedom. While the theoretical details of this procedure are presented in \cite{li2026v}, Section \ref{sm:vfold} in the Supplementary Material
 presents the general idea and the intuition behind this approach. 

\section{Theoretical properties}\label{sec:th}

\citet{gill1983large} showed that solutions to self-consistency equations correspond to nonparametric maximum likelihood estimators (NPMLEs). For example, in the case of univariate censored survival data, the Kaplan–Meier estimator solves the associated self-consistency equation and is known to be the NPMLE. However, \cite{pruitt1991strong} showed in $d$-variate survival data settings the NPMLE will be inconsistent. While this might sound contradictory to our proposed estimator, there is an important and subtle distinction. The Pruitt-type estimator we are proposing does not solve the self-consistency equation because the conditional univariate survival functions $W_1$ and $W_2$ do not get updated through iterating the self-consistency equation; we estimate them and leave them unchanged until the solution $S_n(t;W_{n1},W_{n2})$ is obtained.  In this section, we show that when $W_1$ and $W_2$ are estimated using an undersmoothed highly adaptive lasso estimator, the solution of the corresponding self-consistency equation is consistent and asymptotically normal. To identify the survival function using the observed coarsened data, we assume independent censoring.   

We require the following notation to state our theoretical results.  Define
\(R_1(u\mid y_2)=P(Y_1\ge u\mid Y_2=y_2,\delta_2=1)\) and
\(R_2(u\mid y_1)=P(Y_2\ge u\mid Y_1=y_1,\delta_1=1)\). 
For \(t=(t_1,t_2)\), define
\[
a_{1,t}(u,y_2)
=
\left[
\int I(y_2>t_2)I(y_1<u\le t_1)
W_1(t_1,y_1,y_2)\,P_{01}(dy_1\mid y_2)
\right]
\frac{dP_{01,Y_2}}{dP_{Y_2,\delta_2=1}}(y_2),
\]
and
\[
a_{2,t}(u,y_1)
=
\left[
\int I(y_1>t_1)I(y_2<u\le t_2)
W_2(t_2,y_1,y_2)\,P_{10}(dy_2\mid y_1)
\right]
\frac{dP_{10,Y_1}}{dP_{Y_1,\delta_1=1}}(y_1).
\]
Here \(P_{01,Y_2}(B)=P(Y_2\in B,\delta_1=0,\delta_2=1)\),
\(P_{Y_2,\delta_2=1}(B)=P(Y_2\in B,\delta_2=1)\),
\(P_{10,Y_1}(B)=P(Y_1\in B,\delta_1=1,\delta_2=0)\), and
\(P_{Y_1,\delta_1=1}(B)=P(Y_1\in B,\delta_1=1)\).

\begin{assumption} \label{assump:indep}
    Censoring and failure times are independent, that is, $(C_1,C_2) \perp (T_1,T_2)$. 
\end{assumption}
Our theoretical results rely on the following assumption on the class of functions to which the conditional hazards belong. 
\begin{assumption}\label{assump:cadlag}
We assume that the conditional cumulative hazards are absolutely continuous with respect to Lebesgue measure, so that
 $d\Lambda_1(u \mid Y_2=y_2,\delta_2=1)=\lambda_1(u \mid Y_2=y_2,\delta_2=1)\,du$ and 
$d\Lambda_2(u \mid Y_1=y_1,\delta_1=1)=\lambda_2(u \mid Y_1=y_1,\delta_1=1)\,du.$ The conditional hazard density functions $\lambda_1$ and $\lambda_2$ are assumed to belong to a cadlag function class with finite sectional variation norm. The estimated hazard densities additionally satisfy
\[
\|\lambda_{kn}-\lambda_k\|_\infty=o_p(1),
\qquad
\|\lambda_{kn}\|_v^*=O_p(1),
\qquad k=1,2.
\]
\end{assumption}

\begin{assumption}\label{ass:pos}
There exist dominating measures $\nu_1$ and $\nu_2$, constants
$0<c<C<\infty$, and measurable supports $\mathcal Y_1,\mathcal Y_2$
such that
$P(Y_2\in dy_2,\delta_2=1)
=
p_2(y_2)\nu_2(dy_2),$ and 
$P(Y_1\in dy_1,\delta_1=1)
=
p_1(y_1)\nu_1(dy_1),$ where 
$c\le p_2(y_2)\le C
\quad \nu_2\text{-a.e. on }\mathcal Y_2,$ and 
$c\le p_1(y_1)\le C
\quad \nu_1\text{-a.e. on }\mathcal Y_1.$
In addition, the conditional at-risk probabilities satisfy
\[
R_1(u\mid y_2)
=
P(Y_1\ge u\mid Y_2=y_2,\delta_2=1)
\ge c,
\qquad
(u,y_2)\in[0,\tau]\times\mathcal Y_2,
\]
and
\[
R_2(u\mid y_1)
=
P(Y_2\ge u\mid Y_1=y_1,\delta_1=1)
\ge c,
\qquad
(u,y_1)\in[0,\tau]\times\mathcal Y_1.
\]
The same bounds are assumed to hold for the corresponding estimated
quantities with probability tending to one.
\end{assumption}

\begin{assumption} \label{ass:secondorder}
Let \(a_{1n,t}\) and \(a_{2n,t}\) denote the estimated versions of
\(a_{1,t}\) and \(a_{2,t}\), obtained by replacing \(\Lambda_1,\Lambda_2\)
with \(\Lambda_{1n},\Lambda_{2n}\). Also let $R_{1n}(u\mid y_2)$ and $R_{2n}(u\mid y_1)$  denote the estimated versions of $R_1(u\mid y_2)$ and $R_2(u\mid y_1)$ defined in Assumption \ref{ass:pos}. Assume, for $k=1,2$, $\sup_{t\in\mathcal T}\|a_{kn,t}\|_\infty=O_p(1)$, $\|R_{kn}(u\mid y_{3-k})-R_k(u\mid y_{3-k})\|_{L^2(\mu)}
\|d\{\Lambda_{kn}-\Lambda_k\}(u\mid \yl{y_{3-k}})\|_{L^2(\mu)}
=
o_p(n^{-1/2})$,
\[
\sup_{t\in[0,\tau]^2}
\left|
\int
\{a_{1,tn}(u,y_2)-a_{1,t}(u,y_2)\}
d\{\Lambda_{1n}-\Lambda_1\}(u\mid y_2)
P(Y_2\in dy_2,\delta_2=1)
\right|
=o_p(n^{-1/2}),
\]
and
\[
\sup_{t\in[0,\tau]^2}
\left|
\int
\{a_{2,tn}(u,y_1)-a_{2,t}(u,y_1)\}
d\{\Lambda_{2n}-\Lambda_2\}(u\mid y_1)
P(Y_1\in dy_1,\delta_1=1)
\right|
=o_p(n^{-1/2}).
\]
\end{assumption}

Assumption~\ref{assump:cadlag} imposes a structural regularity condition on the target functions by requiring bounded complexity in terms of sectional variation. This assumption is considerably milder than common local smoothness conditions, such as those based on H{\"o}lder continuity~\citep[e.g.,][]{robins2008higher, robins2017minimax}. Importantly, this global constraint permits the use of the highly adaptive lasso (HAL), which achieves a convergence rate of $n^{-1/3} \log(n)^{p/2}$ without restrictions on the dimension $p$~\citep{van2017generally,van2017uniform,bibaut2019fast}. This rate is typically faster than those derived under standard minimax frameworks with stronger smoothness conditions. Given its flexibility, we believe Assumption~\ref{assump:cadlag} is satisfied in a wide range of realistic settings involving conditional hazard models. The additional requirement that
$\|\lambda_{kn}\|_v^*=O_p(1)$ $(k=1,2)$ 
controls the complexity of the estimated hazards, rather than only that of their population limits. Together with uniform consistency of $\lambda_{kn}$ and the positivity conditions in Assumption~\ref{ass:pos}, this bound implies that the corresponding product-integral estimators satisfy
$\|W_{kn}-W_k\|_\infty=o_p(1)$ and $
\|W_{kn}\|_v^*=O_p(1)$. 
Consequently, the estimated conditional survival functions can be localized, with arbitrarily high probability, to fixed bounded-sectional-variation classes. These classes are $P_0$-Donsker, and the same property is inherited by the classes obtained by multiplying their elements by the censoring-pattern and threshold indicators used below. Thus, no separate Donsker assumption on $W_{kn}$\yl{, or on the score classes $\{D^*_{\Upsilon_j,t}: t\in\mathcal T\}$ of Theorem \ref{th:w1w2}, is required; see Lemma \ref{lem:donsker} in the Supplementary Material}.

Assumption \ref{ass:secondorder} ensures that the second-order bias term is asymptotically negligible in the derivation of the uniform asymptotic linearity of the plug-in HAL hazard estimators. Assuming that the hazards are absolutely continuous (i.e., Assumption \ref{assump:cadlag} holds) and $d\Lambda_1(u\mid y_2)
=
\lambda_1(u\mid y_2)\,du,$
 and
$d\Lambda_{1n}(u\mid y_2)
=
\lambda_{1n}(u\mid y_2)\,du$.
Then a sufficient condition is
\[
\sup_t
\left\|a_{1n,t}-a_{1,t}\right\|_{L_2(\mu)}
\,
\left\|\lambda_{1n}-\lambda_1\right\|_{L_2(\mu)}
=
o_p(n^{-1/2}), 
\]
and $\|R_{1n}-R_1\|_{L^2(\mu)}
\|\lambda_{1n}-\lambda_1\|_{L^2(\mu)}
=
o_p(n^{-1/2})$ where the \(L_2(\mu)\) norm is taken with respect to
$\mu(du,dy_2)=du\,P(Y_2\in dy_2,\delta_2=1).$

\begin{theorem}[Asymptotic linearity of the plug-in HAL hazard estimators] \label{th:w1w2}
Let \(\Lambda_{1n}\) and \(\Lambda_{2n}\) be HAL estimators of
\(\Lambda_1\) and \(\Lambda_2\), and let \(\Upsilon_{1n}\) and
\(\Upsilon_{2n}\) be the plug-in estimators obtained by replacing only
\(\Lambda_1\) and \(\Lambda_2\) by \(\Lambda_{1n}\) and \(\Lambda_{2n}\),
respectively, while \(P_{01}\) and \(P_{10}\) are treated as fixed in (\ref{eq:Ups1}) and (\ref{eq:Ups2}). 
\begin{enumerate}
    \item[(a)] Under Assumptions \ref{assump:indep}-\ref{ass:pos}, the functional
$\Lambda_j \mapsto \Upsilon_j(\Lambda_j;P_0,t)$, for $j=1,2$,  
is pathwise differentiable in the conditional hazard model. The canonical gradients in model space $\mathcal{M}^+$ are  
\[
D^*_{\Upsilon_{1},t}(O)
=
-\delta_2\int_0^{t_1}
\frac{a_{1,t}(u,Y_2)}{R_1(u\mid Y_2)}
\,dM_1(u\mid Y_2),
\qquad
D^*_{\Upsilon_{2},t}(O)
=
-\delta_1\int_0^{t_2}
\frac{a_{2,t}(u,Y_1)}{R_2(u\mid Y_1)}
\,dM_2(u\mid Y_1),
\]
with
\(dM_1(u\mid Y_2)=dN_1(u)-I(Y_1\ge u)d\Lambda_1(u\mid Y_2)\) and
\(dM_2(u\mid Y_1)=dN_2(u)-I(Y_2\ge u)d\Lambda_2(u\mid Y_1)\).
\item[(b)] Assume that $\sup_{t\in[0,\tau]^2}
\left| P_n D^*_{\Upsilon_{j n},t} \right| = o_p(n^{-1/2}),$
and that the second-order remainder terms satisfy Assumption \ref{ass:secondorder}.
Then, uniformly over $t\in[0,\tau]^2$,
\[
 n^{1/2}
\left\{
\Upsilon_{j n}(t)
-
\Upsilon_j(d\Lambda_j,P_0;t)
\right\}
=
\mathbb G_n D^*_{\Upsilon_j,t}
+
o_p(1),
\qquad j=1,2.
\]
Equivalently,
$\sup_{t\in[0,\tau]^2}
\left|
n^{1/2}
\left\{
\Upsilon_{j n}(t)
-
\Upsilon_j(d\Lambda_j,P_0;t)
\right\}
-
\mathbb G_n D^*_{\Upsilon_j,t}
\right|
=
o_p(1).$ 
Consequently,
\[
n^{1/2}
\left\{
\Upsilon_{j n}
-
\Upsilon_j(d\Lambda_j,P_0)
\right\}
\rightsquigarrow
\mathbb G D^*_{\Upsilon_j}
\quad
\text{in } \ell^\infty([0,\tau]^2),
\qquad j=1,2.
\]
\end{enumerate}
\end{theorem}

The influence functions given in Theorem \ref{th:w1w2} are, in fact, efficient influence functions in a larger statistical model that ignores the variational dependence between the two conditional hazards. The proposed targeting procedure in Section~\ref{sec:target} is implemented on a finite grid of time points. Lemma~\ref{lem:grid-uniform} in Section \ref{sec:lemmas} of the Supplementary Material establishes that, under suitable regularity and grid-width conditions, targeting on this grid is sufficient to ensure the uniform score condition $\sup_{t\in[0,\tau]^2}
\left| P_n D^*_{\Upsilon_{j n},t} \right| = o_p(n^{-1/2})$
required by Theorem~\ref{th:w1w2}(b).

\begin{corollary}[Collapse of the score kernel]\label{coro:collapse}
Under Assumptions \ref{assump:indep} and \ref{ass:pos}, for all $u\le t_1$,
\begin{equation}\label{eq:collapse}
\frac{a_{1,t}(u,y_2)}{R_1(u\mid y_2)}
=
\Ind\{u\le t_1\}\,\Ind\{y_2>t_2\}\;
W_1(t_1,u^-,y_2)\;\kappa_1(u,y_2),
\qquad
\kappa_1(u,y_2)
=
\frac{\bar G(0,y_2^-)}{\bar G(u^-,y_2^-)}-1,
\end{equation}
and symmetrically for $k=2$ with $\kappa_2(u,y_1)=\bar G(y_1^-,0)/\bar G(y_1^-,u^-)-1$. Consequently the canonical gradients admit the clever-covariate representation
\begin{equation}\label{eq:closedD}
D^*_{\Upsilon_k,t}
=
A_k\big(H^{(k)}_{t}\big),
\qquad
H^{(1)}_{t}(u,y_2)
=
-\,\Ind\{u\le t_1\}\,\Ind\{y_2>t_2\}\;
W_1(t_1,u^-,y_2)\;\kappa_1(u,y_2),
\end{equation}
with $H^{(2)}_t$ defined symmetrically.
\end{corollary}

\begin{proof}[sketch]
Under Assumption \ref{assump:indep}, writing $S_1(u\mid y_2)=P(T_1>u\mid T_2=y_2)$, the relevant sub-distributions factor as
$P(Y_1\in du,\,Y_2\in dy_2,\,\delta_1=0,\delta_2=1)
= S_1(u\mid y_2)\,P(T_2\in dy_2)\,P(C_1\in du, C_2\ge y_2)$,
$P(Y_1\ge u,\,Y_2\in dy_2,\,\delta_2=1)= S_1(u^-\mid y_2)\,P(T_2\in dy_2)\,\bar G(u^-,y_2^-)$, and
$P(Y_2\in dy_2,\delta_2=1)=P(T_2\in dy_2)\,\bar G(0,y_2^-)$.
Substituting these into the definitions of $a_{1,t}$ and $R_1$, the failure-time factors cancel and the censoring factors combine into $\kappa_1$; the indicators in \eqref{eq:collapse} restore the integration range of the gradient in Theorem \ref{th:w1w2}. Details are given in the Supplementary Material.
\end{proof}

The next theorem establishes the consistency and weak convergence of the proposed estimator. A key challenge is that the estimator is defined implicitly as the solution to a self-consistency equation, rather than through an explicit formula. To address this issue, we follow an approach analogous to that of \cite{van1996efficient} who studied the asymptotic properties of Pruitt’s estimator, and generalize it to our setting where the functions $W_1$ and $W_2$ are estimated using plug-in highly adaptive lasso estimators. Specifically, we invoke the implicit function theorem stated in Section \ref{sec:lemmas} of the Supplementary Material, which transfers the asymptotic properties of the empirical estimating equation to the corresponding solution that defines the estimator.  Let
$\mathcal Y_{00}=\operatorname{supp}(P_{00})\subseteq\mathcal T$
denote the support of \(Y=(Y_1,Y_2)\) among doubly censored observations, for which \(\delta_1=\delta_2=0\). To apply this result, we define the linear operator
$I-A:\ell^\infty(\mathcal T)\longrightarrow\ell^\infty(\mathcal T)$
by
\[
(I-A)h(t)
=
h(t)
-
\int_{\mathcal Y_{00}}
\left\{
\frac{h(t\vee y)S(y)-h(y)S(t\vee y)}
     {S^2(y)}
\right\}
\,dP_{00}(y),
\qquad t\in\mathcal T,
\]
where \(t\vee y=(t_1\vee y_1,t_2\vee y_2)\). We then show that \(I-A\) is an isomorphism on \(\ell^\infty(\mathcal T)\); that is, \(I-A\) is a bounded linear bijection with a bounded inverse. Specifically, this guarantees that the inverse operator $(I-A)^{-1}$ exists, is unique, and is continuous (Lemma \ref{lem:ift} in the Supplementary Material). To clarify why this operator is central, we first rewrite the self-consistency equation in the form 
\[
S(t_1,t_2)=\Psi(t_1,t_2)+\int_{0}^{\tau_1}\int_{0}^{\tau_2} \frac{S(t_1 \vee y_1,t_2 \vee y_2)}{S(y_1,y_2)}\, dP_{00}(y).
\]
where 
\begin{align*}
\Psi(t_1,t_2)={}&\int_{t_1} \int _{t_2} dP_{11}(y_1,y_2)+\int_{0} \int _{t_2} W_{1}(t_1,y_1,y_2)\, dP_{01}(y_1,y_2)\\
&+\int_{t_1} \int _{0} W_{2}(t_2,y_1,y_2)\, dP_{10}(y_1,y_2),
\end{align*}
 and
$S(t_1,t_2)$ is a fixed point of the integral equation. The implicit function theorem requires an equation of the form $U(S,\Psi)=0$ where $U(S,\Psi)(t)
=
\Psi(t_1,t_2)-S(t_1,t_2)
+
\int_{0}^{\tau_1}\int_{0}^{\tau_2} \frac{S(t_1 \vee y_1,t_2 \vee y_2)}{S(y_1,y_2)}\, dP_{00}(y).$ Expanding around $(S,\Psi)$, we have
$0=U(S,\Psi)+d_1U(S,\Psi)(S_n-S)+d_2U(S,\Psi)(\Psi_n-\Psi)$ which implies  $d_1U(S,\Psi)(S_n-S)=-d_2U(S,\Psi)(\Psi_n-\Psi)$ where $d_1U(S,\Psi)$ and $d_2U(S,\Psi)$ denote the Fréchet derivative of $U$ with respect to $S$ and $\Psi$, respectively. To characterize $d_1U(S,\Psi)$, first, perturb $S$ by $h$ as $S_\epsilon = S+\epsilon h$. Then differentiating $U(S_\epsilon,\Psi)$ at $\epsilon=0$ gives $d_1U(S,\Psi)h=-h+A(h)$ which can be represented as $d_1U(S,\Psi)=-(I-A)$ (see Section \ref{sec:dervu} for the detailed derivation). Hence, under the existence of the bounded inverse of $(I-A)$, we can write $S_n-S=(I-A)^{-1}\, d_2U(S,\Psi)(\Psi_n-\Psi)$ which is the key step toward proving the results in Theorem \ref{th:consweak}. 

\begin{assumption}[Existence, positivity, and regularity of the roots]
\label{ass:roots}
Let
\[
\mathcal T=[0,\tau_1]\times[0,\tau_2],
\qquad
\bar P_{11}(t)
=
P(Y_1\ge t_1,Y_2\ge t_2,\Delta_1=\Delta_2=1).
\]
Assume that, for some \(c>0\),
\[
\inf_{t\in\mathcal T}\bar P_{11}(t)\ge c,
\qquad
\inf_{y\in\mathcal Y_{00}}S(y)\ge c.
\]
With probability tending to one, the empirical modified
self-consistency equation admits at least one proper bivariate survival
function as a solution. Moreover, all such solutions belong to a fixed
class \(\mathcal S\) satisfying
\[
\sup_{s\in\mathcal S}\|s\|_{v}^{*}<\infty,
\qquad
\inf_{s\in\mathcal S}\inf_{y\in\mathcal Y_{00}}s(y)>0.
\]
\end{assumption}

\begin{theorem} \label{th:consweak}
    Suppose the conditions and conclusions of Theorem \ref{th:w1w2} hold  for 
$k=1,2$. Let $W_{nk}$ be the proposed estimator of $W_{k}$, for $k=1,2$, defined in (\ref{eq:estw1}) and (\ref{eq:estw2}). Let  \(R_1(u\mid y_2)=P(Y_1\ge u\mid Y_2=y_2,\delta_2=1)\) and \(R_2(u\mid y_1)
=P(Y_2\ge u\mid Y_1=y_1,\delta_1=1)\).  Then, assuming that 
\[
\inf_{(u,y_2)\in[0,\tau_1]\times\mathcal Y_2}R_1(u\mid y_2)\ge c,\qquad
\inf_{(u,y_1)\in[0,\tau_2]\times\mathcal Y_1}R_2(u\mid y_1)\ge c,\qquad
\inf_{(y_1,y_2)\in\mathcal Y_{00}}S(y_1,y_2)\ge c,
\]
and $\inf_{t\in\mathcal T}
P(Y_1\ge t_1,Y_2\ge t_2,\delta_1=\delta_2=1)
\ge c>0$, and Assumptions \ref{ass:roots}-\ref{ass:stability}, the bivariate survival estimator $S_n(t;W_{n1},W_{n2})$ proposed as the solution to the self-consistency equation (\ref{eq:msc})   is uniformly consistent estimator of $S(t;W_{1},W_{2})$ and the normalized difference $n^{1/2} (S_n-S)$ converges weakly  in  \(\ell^\infty(\mathcal T),\
\mathcal T=[0,\tau_1]\times[0,\tau_2],\) to a tight mean-zero Gaussian process. 
\end{theorem}

\section{Simulation studies}\label{sec:sims}

We compare the performance of our approach with Pruitt Kernel and naive Pruitt HAL. The former is the original Pruitt approach where the conditional distributions $W_1$ and $W_2$ are estimated by kernel smoothers; the latter is similar but estimates the conditional hazards using the highly adaptive lasso and holds them fixed. The proposed approach -- \emph{Pruitt Targeted HAL} -- takes the same HAL initial fit and updates it by the targeting step of Section \ref{sec:target}, so that the targeting path drives the empirical scores of the canonical gradients in Theorem \ref{th:w1w2} toward zero at the targeting grid.

For \(n\in\{100,400,800\}\), we generate \(B=200\) replicates per scenario, with all three estimators fit on the same replicates (seed-paired). Independent right censoring is imposed by \(C_1,C_2\sim\mathrm{Unif}(0,2)\), independent of \((T_1,T_2)\). The observed data are \(Y_j=T_j\wedge C_j\), \(\delta_j=\Ind\{T_j\le C_j\}\), \(j=1,2\).
All estimators are evaluated on the grid \(\mathcal G=\{0.05,0.10,\ldots,0.95\}^2\) (361 points); the targeting grid is the \(9\times 9\) lattice \(\{0.1,\ldots,0.9\}^2\). The hazards are piecewise constant on \(J=30\) equal time bins. All failure times lie in $[0,1]^2$, and Pruitt HAL and Pruitt Targeted HAL use the conditional survival functions normalized to $[0,1]$, that is, given failure by time $1$, so that no mass is left beyond $1$ (Section~\ref{s:stopping} of the Supplementary Material); Pruitt Kernel does not. The censoring survival function \(\bar G\) in the clever covariates is estimated by the Pruitt estimator applied to the censoring times (implemented in \texttt{biSurv}), with bandwidth \(n^{-1/5}\) and truncated below at \(0.01\).

The targeting procedure reached the prescribed step limit before criterion \eqref{eq:stop} was met in nearly all fits; the estimate maximizing the likelihood along the visited path was retained. Nevertheless, targeting reduced the median root-mean-square empirical score by more than 95\% in every scenario--sample-size combination. Implementation details and attained score diagnostics are reported in Section \ref{s:impl} of the Supplementary Material.

We report, at each grid point, the oracle coverage of 95\% confidence
intervals, absolute bias, empirical standard deviation, the ratio
$|\mathrm{Bias}|/\mathrm{SD}$, and empirical mean square error. The
tables summarize these quantities over all 361 evaluation points.
Ratios, percentages and ranges quoted in the text are computed from unrounded values.

We consider five simulation scenarios in total. Here we present two
representative settings: independent failure times and asymmetric,
heavy-tailed dependence. Scenarios 3--5, which examine symmetric
heavy-tailed dependence, nonlinear dependence without covariate
adjustment, and the corresponding covariate-adjusted setting, are
described and reported in Section~\ref{sm:sims} of the
Supplementary Material.
\begin{enumerate}
    \item {\bf Scenario 1 (independent failure times):} Sample \(T_1, T_2 \sim \mathrm{Unif}(0,1)\) independently. This serves as a baseline scenario with no dependence structure and uniform margins.
    \item {\bf Scenario 2 (dependent and skewed):} Sample \((Z_1,Z_2)\) from \yl{the bivariate skew-\(t\) distribution of \citet{azzalini2003distributions}} with location \((0,0)\), scale \(\Omega=\bigl(\begin{smallmatrix}1&0.3\\[2pt]0.3&1\end{smallmatrix}\bigr)\), skewness \(\alpha=(5,-3)\), and degrees of freedom \(\nu=3\) \yl{(the parameterization of the \textsf{R} package \texttt{sn}; the variates are generated from the conditioning representation of that distribution, a bivariate skew-normal vector divided by \((W/\nu)^{1/2}\) with \(W\sim\chi^2_\nu\))}. Map to \([0,1]^2\) via the empirical probability integral transform (rank transform\yl{, \(T_k=\mathrm{rank}(Z_k)/(n+1)\)}) and add a small Gaussian jitter (\yl{\(N(0,0.01^2)\),} clipped to \([0,1]\)); this yields asymmetric, heavy-tailed dependence with uniform margins.
    \item {\bf Scenario 3 (heavy--tailed):} Sample \((Z_1,Z_2)\) from a bivariate \(t\) with \(\nu=2\) degrees of freedom and correlation parameter \(\rho=0.5\), and map each margin to \([0,1]\) by its own \(t_2\) distribution function; this yields symmetric, heavy-tailed dependence with uniform margins.
    \item {\bf Scenario 4 (nonlinear dependence, no covariate):} With \(X\sim N(0,1)\), draw \(T_1^{\mathrm b}\sim\mathrm{Unif}(0.1,0.9)\) and set \(T_2^{\mathrm b}=\Phi(X)\,T_1^{\mathrm b}+\{1-\Phi(X)\}(1-T_1^{\mathrm b})\); add correlated Gaussian noise \((e_1,e_2)\sim N\{0,\,0.05\bigl(\begin{smallmatrix}1&0.8\\[2pt]0.8&1\end{smallmatrix}\bigr)\}\) to both coordinates and clip to \([0,1]\). The dependence switches sign with \(X\); the covariate is \emph{not} made available to the estimators.
    \item {\bf Scenario 5 (nonlinear dependence, with covariate):} As Scenario 4, with \(X\) supplied to the highly adaptive lasso fits.
\end{enumerate}

\paragraph{\yl{Truths and regularity of the simulation laws.}}
\yl{For every scenario the target \(S_0\) on the evaluation grid is the population survival function of the generator: in closed form for Scenarios 1 and 3 (a product of uniform survival functions; the bivariate \(t_2\) copula with uniform margins), and for Scenarios 2, 4 and 5 by a single Monte Carlo draw of \(2\times 10^6\) pairs from the generator (in blocks of 250{,}000), evaluated as an empirical survival function; where both are available they agree to within \(10^{-3}\). The same \(S_0\) is used at every \(n\). Two features of the generators deserve disclosure. First, the rank transform of Scenario 2 makes the finite-sample law depend on \(n\): within a replicate the margins sit on the grid \(\{j/(n+1)\}\) (plus jitter), so they are uniform only up to \(1/(n+1)\), and the \(n\) pairs are exchangeable rather than independent; the truth \(S_0\) is the \(n\to\infty\) limit of this law, the skew-\(t\) copula with uniform margins and the jitter. For this reason Scenario 2 enters the oracle comparison but not the jackknife assessment at the end of this section. Second, the clipping to \([0,1]\) in Scenarios 4 and 5 places atoms at the boundaries (\(P(T_1\in\{0,1\})=0.12\), \(P(T_2\in\{0,1\})=0.055\); about \(15\%\) of pairs have a coordinate on the boundary), and the clipped jitter of Scenario 2 adds atoms of mass at most \(0.004\) at each boundary. These atoms violate the absolute continuity of the hazards in Assumption \ref{assump:cadlag}; the scenarios are retained deliberately as stress tests. All failure and censoring times are rounded to four decimals.}

\begin{table}
\centering
\caption{Scenario 1 with independent
uniform failure times.}\label{tab:s1}
\begin{tabular}{lcccccc} 
\toprule
Estimator & $n$ & Cov & Avg $|$Bias$|$ & Emp.\ SD & Avg $|$Bias$|$/SD & MSE \\
\midrule
Pruitt HAL   & 100 & 0.954 & 0.0033 & 0.0366 & 0.101 & 0.001493 \\
             & 400 & 0.949 & 0.0015 & 0.0181 & 0.093 & 0.000362 \\
             & 800 & 0.948 & 0.0008 & 0.0138 & 0.065 & 0.000210 \\
\addlinespace[2pt]\cmidrule(lr){1-7}
Pruitt Kernel& 100 & 0.953 & 0.0030 & 0.0387 & 0.079 & 0.001646 \\
bandwidth=$n^{-1/5}$& 400 & 0.951 & 0.0016 & 0.0193 & 0.086 & 0.000406 \\
             & 800 & 0.949 & 0.0006 & 0.0145 & 0.046 & 0.000231 \\
\addlinespace[2pt]\cmidrule(lr){1-7}
Pruitt Kernel& 100 & 0.953 &0.0027& 0.0374& 0.077 &0.001563 \\
bandwidth=$2n^{-1/5}$& 400 &0.950 &0.0016 &0.0186 &0.087 &0.000384 \\
             & 800 & 0.949 &0.0006& 0.0141& 0.047& 0.000221 \\
\addlinespace[2pt]\cmidrule(lr){1-7}
Pruitt Targeted HAL
             & 100 & 0.951 & 0.0029 & 0.0403 & 0.073 & 0.001761 \\
             & 400 & 0.951 & 0.0012 & 0.0195 & 0.070 & 0.000411 \\
             & 800 & 0.948 & 0.0007 & 0.0145 & 0.054 & 0.000231 \\
\bottomrule
\end{tabular}
\begin{tabnote}
Cov, empirical coverage of the oracle 95\% confidence interval;
Avg.\ $|\mathrm{Bias}|$, average absolute bias;
Emp.\ SD, empirical standard deviation;
Avg.\ $|\mathrm{Bias}|/\mathrm{SD}$, average ratio of absolute bias to
empirical standard deviation;
MSE, mean square error. All summaries are averages over the 361
evaluation points.
\end{tabnote}
\end{table}

Table~\ref{tab:s1} summarizes the average performance under independent
uniform failure times. Coverage is close to the nominal 95\% level for
all three estimators and all sample sizes, ranging from 0.948 to 0.954.
The average absolute biases are small, at most about a tenth of the SD,
and decrease with $n$. Pruitt HAL has the smallest empirical standard deviation and
mean square error at each sample size. Targeting slightly reduces the
average absolute bias relative to the initial Pruitt HAL fit, but this
reduction is accompanied by a modest increase in variability. Thus, in
this simple setting, the targeted and initial estimators have broadly
similar performance.

\begin{table}
\centering
\caption{Scenario 2 with asymmetric,
heavy-tailed dependence.}\label{tab:s2}
\begin{tabular}{lcccccc}
\toprule
Estimator & $n$ & Cov & Avg $|$Bias$|$ & Emp.\ SD & Avg $|$Bias$|$/SD & MSE \\
\midrule
Pruitt HAL   & 100 & 0.943 & 0.0039 & 0.0249 & 0.182 & 0.000668 \\
             & 400 & 0.946 & 0.0014 & 0.0118 & 0.137 & 0.000146 \\
             & 800 & 0.944 & 0.0012 & 0.0085 & 0.157 & 0.000076 \\
\addlinespace[2pt]\cmidrule(lr){1-7}
Pruitt Kernel& 100 & 0.937 & 0.0078 & 0.0257 & 0.320 & 0.000766 \\
bandwidth=$n^{-1/5}$             & 400 & 0.925 & 0.0040 & 0.0121 & 0.341 & 0.000175 \\
             & 800 & 0.912 & 0.0035 & 0.0087 & 0.417 & 0.000097 \\
\addlinespace[2pt]\cmidrule(lr){1-7}
Pruitt Kernel& 100 & 0.908 & 0.0118 &0.0246 &0.498 &0.000826 \\
bandwidth=$2n^{-1/5}$& 400 & 0.848 & 0.0081 &0.0117& 0.713 &0.000250 \\
             & 800 & 0.791 & 0.0075 &0.0084 &0.924 &0.000162 \\
\addlinespace[2pt]\cmidrule(lr){1-7}
Pruitt Targeted HAL
             & 100 & 0.946 & 0.0025 & 0.0275 & 0.110 & 0.000797 \\
             & 400 & 0.947 & 0.0016 & 0.0124 & 0.138 & 0.000161 \\
             & 800 & 0.945 & 0.0012 & 0.0088 & 0.158 & 0.000082 \\
\bottomrule
\end{tabular}
\begin{tabnote}
Cov, empirical coverage; Avg., average; Emp., empirical; SD, standard
deviation; MSE, mean square error. All summaries are averages over the
361 evaluation points.
\end{tabnote}
\end{table}

Table~\ref{tab:s2} summarizes the average performance under asymmetric,
heavy-tailed dependence. The kernel estimator exhibits increasing
undercoverage as the sample size grows: when the bandwidth is set to $n^{-1/5}$, its coverage decreases from
0.937 at $n=100$ to 0.912 at $n=800$, while its bias-to-standard-deviation
ratio increases from 0.320 to 0.417. The coverage is considerably worse when the bandwidth is set to $2n^{-1/5}$.  This pattern indicates that its bias
decreases more slowly than its sampling variability. In contrast, both
highly adaptive lasso-based estimators maintain coverage close to the nominal level, with
values between 0.943 and 0.947. At $n=100$, targeting reduces the average absolute bias from 0.0039 to
0.0025, a reduction of approximately 36\%, and reduces the
bias-to-standard-deviation ratio from 0.182 to 0.110. This improvement
is accompanied by a larger empirical standard deviation, so Pruitt HAL
retains the smaller mean square error. At $n=400$ and $n=800$, the
initial and targeted highly adaptive lasso estimators perform similarly. Overall, the
targeting step provides its clearest bias reduction at the smallest
sample size, whereas the initial Pruitt HAL estimator has slightly
smaller mean square error throughout.
We assess the bandwidth sensitivity of the Pruitt Kernel approach in Scenarios 1 and 2 in  Section \ref{s:bw} of the Supplementary Material (see  Tables \ref{tab:bw-indep} and \ref{tab:bw-skew}).

Results for Scenarios 3--5 are reported in Supplementary Tables \ref{tab:s3}--\ref{tab:s5}. Across all five scenarios, Pruitt HAL is well calibrated (coverage 0.942--0.954), and targeting changes coverage by at most 0.004.
Targeting reduces absolute bias most at \(n=100\) (14--36\%), with smaller absolute gains, or none, at larger sample sizes, while increasing empirical standard deviation by approximately 2--11\%.
Thus, Pruitt HAL generally has lower mean square error, whereas Pruitt Targeted HAL often has lower absolute bias and bias-to-standard-deviation ratio.
Pruitt Kernel is competitive under independence but retains smoothing bias under dependence; its coverage declines with sample size, reaching 0.912 at \(n=800\) under asymmetric, heavy-tailed dependence.
A sensitivity analysis comparing targeting at \(J=30\) and \(J=60\) leaves the conclusions on calibration unchanged: coverage differs by at most 0.003 between the two resolutions in all 15 scenario--size cells, and bias differences are at most of order \(10^{-3}\), with no consistent benefit from refinement.
The full \(2\times2\) table (stopping rule \(\times\) resolution) is provided in the Supplementary Material.

Section~\ref{s:cens} of the Supplementary Material compares our estimators with the reduced-data NPMLE of \cite{van1996efficient}. Across 12 settings, the latter, supplied with true censoring times, had 16–60\% higher grid-averaged MSE than Pruitt HAL, while Pruitt Targeted HAL had comparable empirical standard deviation. Although not an NPMLE, our approach achieves competitive performance without requiring selection of a discretization width or imputation of unobserved censoring times.

\runinhead{Inference based on the $V$-fold jackknife}
We assess the feasible inference procedure of Section \ref{sec:jack} -- the $V$-fold jackknife interval \eqref{eq:ci} with $V=20$, centred at the full-sample estimate with the $t_{19}$ critical value -- on the same $B=200$ replicates as the oracle tables above, for the independent uniform and heavy--tailed scenarios. For every replicate, each of the $20$ leave-one-fold-out estimates reruns the \emph{entire} pipeline on the fold complement: the Pruitt censoring estimator, the cross-validated \texttt{cv.glmnet} initial fit, the targeting path, and the solution of \eqref{eq:msc} (and, for the kernel arm, the full kernel fit), so the jackknife sees every source of data-adaptivity. We report, averaged over the 361-point grid: the oracle coverage (from the tables above), the jackknife coverage of \eqref{eq:ci} against the Monte-Carlo truth, the average CI half-width, and the ratio of the median jackknife SE to the oracle (Monte Carlo) SD.

\begin{table}[h]
\centering
\caption{$V=20$ jackknife inference (361 points, $B=200$). SE ratio $=$ median jackknife SE over oracle SD; values near 1 indicate correctly calibrated standard errors.}
{\footnotesize
\begin{tabular}{llccccc}
\toprule
Scenario & Estimator & $n$ & Oracle cov & Jackknife cov & Avg half-width & SE ratio \\
\midrule
Independent uniform & Pruitt HAL          & 100 & 0.954 & 0.930 & 0.081 & 1.05 \\
                    & Pruitt Kernel       & 100 & 0.953 & 0.923 & 0.083 & 1.02 \\
                    & Pruitt Targeted HAL & 100 & 0.951 & 0.934 & 0.091 & 1.06 \\
\addlinespace[2pt]
                    & Pruitt HAL          & 400 & 0.949 & 0.947 & 0.040 & 1.05 \\
                    & Pruitt Kernel       & 400 & 0.951 & 0.942 & 0.042 & 1.03 \\
                    & Pruitt Targeted HAL & 400 & 0.951 & 0.944 & 0.043 & 1.04 \\
\addlinespace[2pt]
                    & Pruitt HAL          & 800 & 0.948 & 0.946 & 0.028 & 0.97 \\
                    & Pruitt Kernel       & 800 & 0.949 & 0.943 & 0.030 & 0.97 \\
                    & Pruitt Targeted HAL & 800 & 0.948 & 0.943 & 0.030 & 0.98 \\
\addlinespace[2pt]\cmidrule(lr){1-7}
Heavy--tailed       & Pruitt HAL          & 100 & 0.950 & 0.923 & 0.089 & 0.97 \\
                    & Pruitt Kernel       & 100 & 0.949 & 0.912 & 0.089 & 0.96 \\
                    & Pruitt Targeted HAL & 100 & 0.951 & 0.935 & 0.095 & 0.99 \\
\addlinespace[2pt]
                    & Pruitt HAL          & 400 & 0.948 & 0.951 & 0.045 & 1.02 \\
                    & Pruitt Kernel       & 400 & 0.942 & 0.938 & 0.045 & 1.00 \\
                    & Pruitt Targeted HAL & 400 & 0.948 & 0.954 & 0.046 & 1.02 \\
\addlinespace[2pt]
                    & Pruitt HAL          & 800 & 0.946 & 0.949 & 0.032 & 1.00 \\
                    & Pruitt Kernel       & 800 & 0.937 & 0.931 & 0.032 & 0.99 \\
                    & Pruitt Targeted HAL & 800 & 0.946 & 0.949 & 0.032 & 1.00 \\
\bottomrule
\end{tabular}
}
\end{table}

The jackknife standard errors are well calibrated on average over the grid in every cell, under independence and under heavy-tailed dependence alike: the SE ratio ranges over $0.96$--$1.06$ at $n=100$, $1.00$--$1.05$ at $n=400$ and $0.97$--$1.00$ at $n=800$, each with a Monte Carlo standard error of about $0.025$. At $n=100$ the intervals show the mild undercoverage characteristic of $V$-fold variance estimation in small samples ($0.912$--$0.935$, the kernel arm lowest); by $n\ge 400$ the HAL-based estimators are within one point of nominal in both scenarios ($0.943$--$0.954$), indistinguishable from $0.95$ under heavy-tailed dependence. The kernel arm is the least well covered \yl{in all but one cell}, and at $n=800$ under heavy-tailed dependence its jackknife coverage ($0.931$) simply tracks its already-degraded oracle coverage ($0.937$) at an SE ratio of $0.99$: that deficit is a property of the estimator rather than of the variance procedure. \yl{At $n=100$ the targeted estimator has the highest jackknife coverage in both scenarios, clearly so only under heavy-tailed dependence ($0.934$ and $0.935$, against $0.930$ and $0.923$ for the initial fit and $0.923$ and $0.912$ for the kernel). At $n\ge 400$ the two HAL-based estimators are within about $0.3$ points of each other in every cell ($0.943$--$0.954$), and the sign of the difference changes between the two scenarios, so no ordering between them is claimed; the kernel arm has the lowest coverage in every cell except independent failure times at $n=800$, where it ties the targeted estimator at $0.943$.}

\section{Data analysis: diabetic retinopathy}
\label{sec:real-data}
\graphicspath{{paper/figures/}{figures/}{Bivariate_RealData_Analysis_Results_08142026/}{old_figures_06122026/Bivariate_RealData_Analysis_Results/}}

We illustrate our procedure on the \emph{Diabetic Retinopathy Study (DRS)} data distributed with the \texttt{survival} package in \textsf{R} (\texttt{data(diabetic)}). Each of the 197 patients contributed two eyes: one randomized to laser treatment and the other to no treatment. The event of interest is visual loss (visual acuity $<5/200$ at two consecutive visits). Study visits were 3 months apart, so the published times subtract a built--in lag of about 6.5 months \citep{diabetic1976preliminary}. Censoring arises from death, drop--out, or study end \citep{huster1989modelling}.

We denote the untreated and treated eye failure times by $T_1$ and $T_2$
and rescale both to $[0,1]$. Follow--up is patient--level: both eyes share the same administrative censoring time and drop--out/death time, so
$C_1=C_2=C$. We assume $C$ is independent of $(T_1,T_2)$. We compared Pruitt Kernel, Pruitt HAL and Pruitt Targeted HAL using the
settings of Section~\ref{sec:sims}. We estimated $\bar G$ with the bivariate
Pruitt estimator, truncating estimated survival probabilities below at
$0.01$. We retained conditional survival beyond the end of follow-up
($\tau=1$), where the Kaplan--Meier estimates were approximately two thirds
for treated eyes and two fifths for untreated eyes. Targeting reduced the
root-mean-square score across the 81 target points by over 99\% for each
hazard. The maximum studentized score remained above the stopping threshold
at the step limit, so we used the fit with the highest likelihood along
the path.

\begin{figure}
\centering
\includegraphics[width=\textwidth]{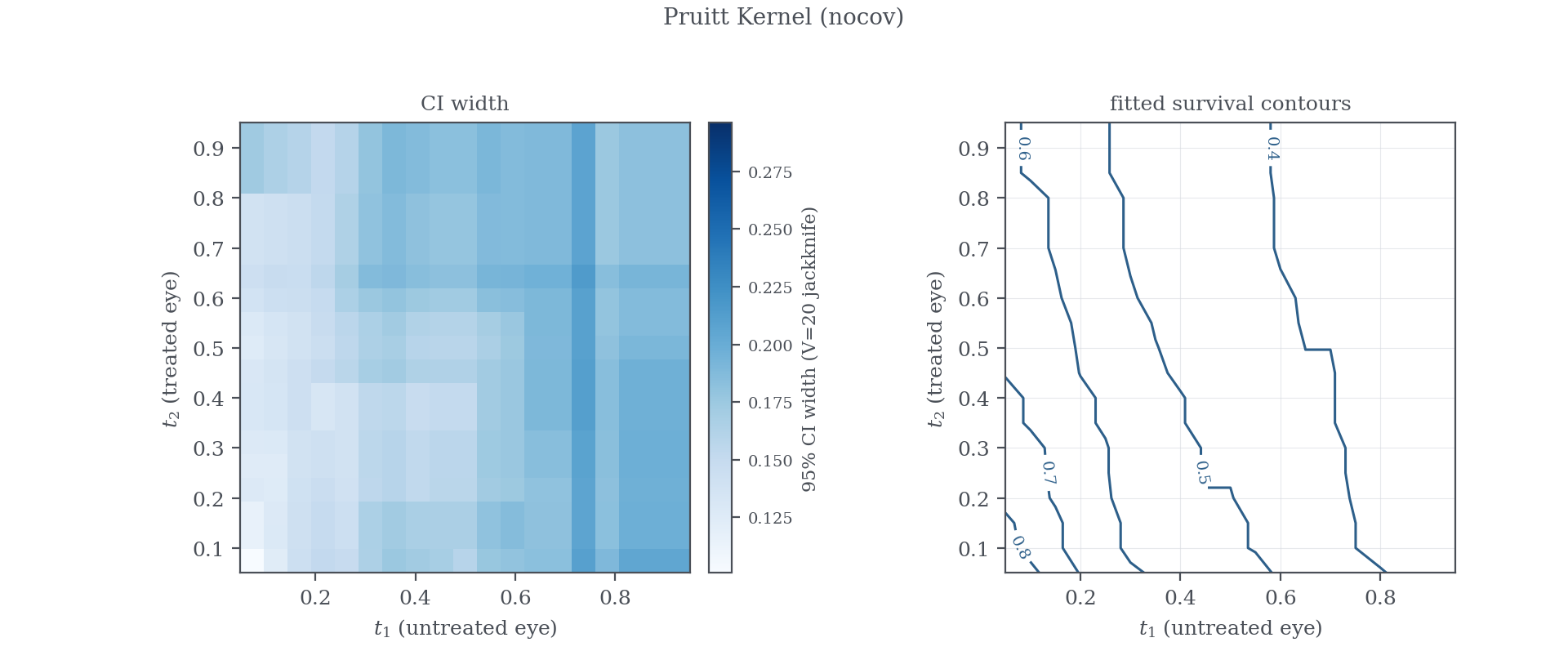}
\caption{Pruitt Kernel: $V=20$ jackknife 95\% CI width (left) and fitted survival contours (right).}
\label{fig:pruitt-kernel}
\end{figure}

\begin{figure}
\centering
\includegraphics[width=\textwidth]{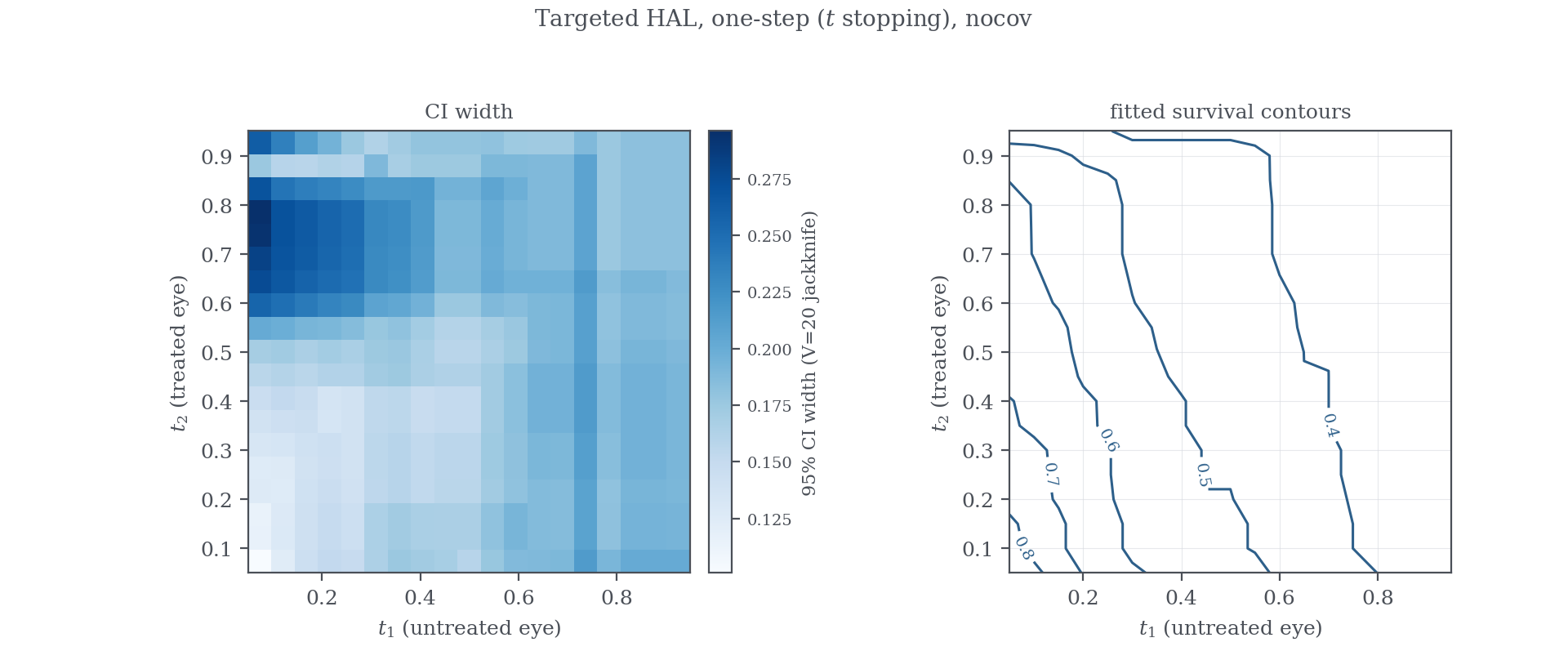}
\caption{Pruitt Targeted HAL: $V=20$ jackknife 95\% CI width (left) and fitted survival contours (right).}
\label{fig:tda-nocov}
\end{figure}

\begin{figure}
\ylon
\centering
\includegraphics[width=\textwidth]{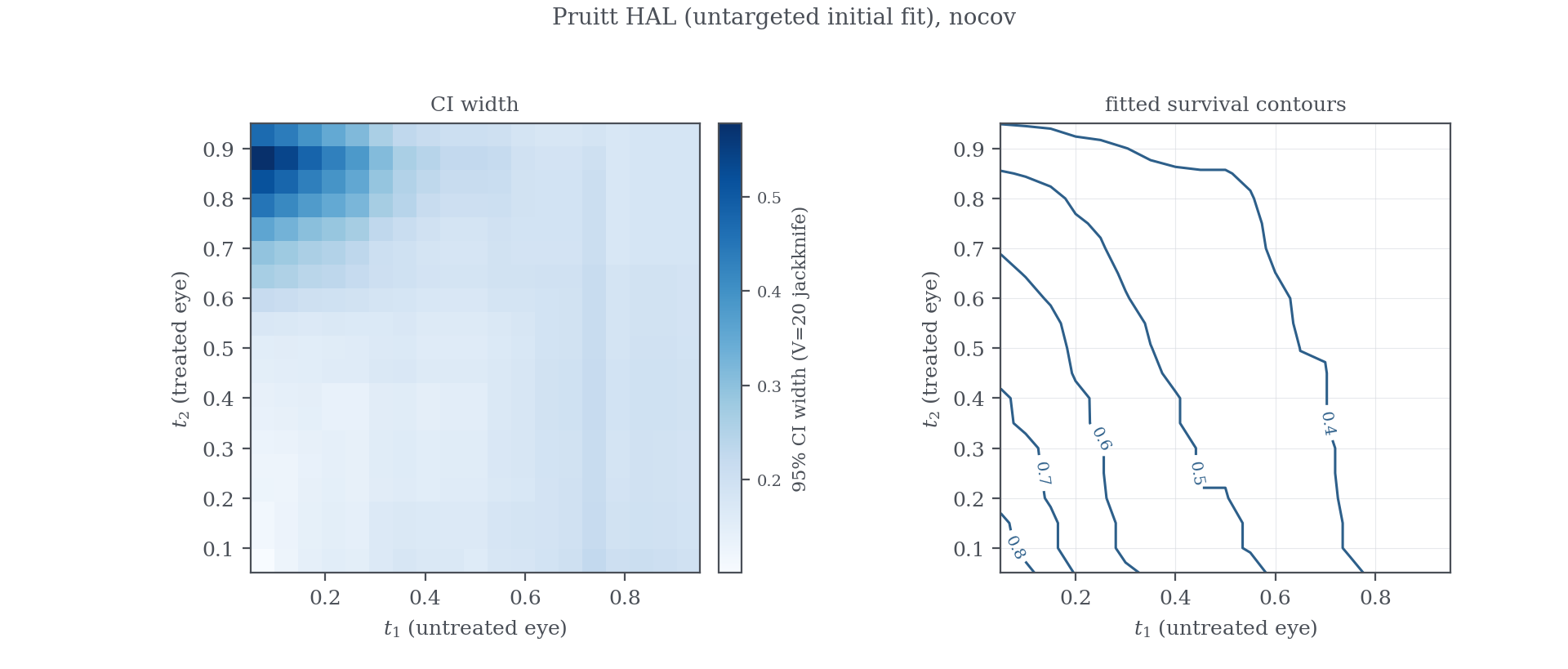}
\caption{\yl{Pruitt HAL (untargeted initial fit): $V=20$ jackknife 95\% CI width (left) and fitted survival contours (right).}}
\label{fig:hal-nocov}
\end{figure}

For each method, Figures~\ref{fig:pruitt-kernel}--\ref{fig:hal-nocov} display (left) a heat map of the \emph{95\% confidence-interval (CI) width} across the interior evaluation grid based on the $V=20$ jackknife variance estimator of \eqref{eq:jackest}--\eqref{eq:ci}, and (right) contour lines of the fitted joint survival surface $S(t_1,t_2)$. The CI-width panels share a common colour scale across the three methods and the age-adjusted fit of the Supplementary Material\yl{, set by the largest width, which occurs for the targeted fit in the late-treatment band. Throughout this section, ``$\pm$'' denotes the 95\% half-width $t_{19,0.975}\,\widehat{SE}$ of the $V=20$ jackknife interval \eqref{eq:ci}, not a standard error}.

\begin{table}
\ylon
\centering
\caption{\yl{DRS data: treated-eye marginal survival $S(0,0.86)$ with its $V=20$ jackknife standard error (SE) and 95\% half-width ($t_{19,0.975}\cdot\widehat{SE}$); median 95\% CI width over the interior evaluation grid ($0<t_1,t_2<1$); and maximal CI width over the points of that grid in the late-treatment band $t_2\in[0.7,0.95]$ (``late band'').}}
\label{tab:drs-tail}
{\footnotesize
\begin{tabular}{lccccc}
\toprule
Estimator & $S(0,0.86)$ & SE & Half-width & Median width & Max width, late band \\
\midrule
Pruitt Kernel         & 0.654 & 0.048 & 0.100 & 0.178 & 0.207 \\
Pruitt HAL          & 0.670 & 0.041 & 0.087 & 0.180 & 0.264 \\
Pruitt Targeted HAL   & 0.680 & 0.038 & 0.079 & 0.181 & 0.297 \\
\midrule
Kaplan--Meier (treated eye) & 0.671 & & & & \\
\bottomrule
\end{tabular}
}
\end{table}

Interval widths are comparable across methods over most of the grid:
the median 95\% CI width on the interior evaluation grid is $0.178$
for Pruitt Kernel, $0.180$ for Pruitt HAL, and $0.181$ for Pruitt
Targeted HAL (Table \ref{tab:drs-tail}).
In the late-treatment band $t_2\in[0.7,0.95]$ of the interior evaluation grid the maximal CI width is $0.207$ for Pruitt Kernel, $0.264$ for Pruitt HAL and $0.297$ for Pruitt Targeted HAL; up to $t_2=0.85$ all three reach the same maximum, $0.207$, and both HAL maxima lie at $t_2=0.95$, past the last observed treated-eye failure ($0.844$; Section~\ref{sec:realsupp}).

\subsection*{Comparative findings}
Across methods, the iso-survival contours are monotone (survival decreases as either time coordinate increases), and the key comparisons are as follows.

\begin{enumerate}
\item \textbf{Initial versus targeted HAL.} Over most of the unit square the targeted surface coincides with the initial HAL fit: the median absolute movement across the interior evaluation grid is about $0.0005$, consistent with the small initial score residuals above. The update concentrates past the last treated-eye failure ($0.844$): from $t_2=0.87$ on it lowers the treated-eye marginal survival of the initial fit by up to $0.035$, to $0.63$, while the Kaplan--Meier estimate stays at $0.67$, because it raises the fitted hazard in the bin $(0.867,0.9]$ for pairs no longer at risk there, whose hazard values the working likelihood does not constrain. The $V=20$ jackknife quantifies this region
(Table \ref{tab:drs-tail}): the treated-eye marginal at $t=0.86$
is $0.67\pm0.09$ under the initial fit and $0.68\pm0.08$ under
the targeted fit, and at $t=0.95$ it is $0.66\pm0.15$ and $0.63\pm0.17$. In this region the targeted estimate is higher by at most $0.01$ up to $t=0.86$, and lower and more
variable from $t=0.87$ to $0.95$; the initial estimate lies
within the targeted interval. %
\item \textbf{Kernel versus HAL.} The kernel fit differs little from the HAL-based fits; its largest difference from Pruitt HAL over the interior evaluation grid, $0.013$, lies at $(t_1,t_2)=(0.05,0.85)$, just past the last treated-eye failure, where its fixed-bandwidth smoothing has the least data (Section~\ref{sec:realsupp}), and the simulation results of Section \ref{sec:sims} (Scenarios 2 and 3) caution against over-interpreting the kernel surface in such regions.
\end{enumerate}

All three estimators indicated longer times to visual loss in treated eyes. On the rescaled time axis, the estimated 20th percentile of time to visual loss was $0.13$ for untreated eyes and $0.34$ for treated eyes under both HAL-based estimators ($0.32$ for Pruitt Kernel). Targeting changed the estimated joint survival function by an average absolute value of $0.0024$ over the interior evaluation grid. The largest change was a decrease of $0.043$ at $(t_1,t_2)=(0.30,0.90)$, beyond the last observed treated-eye failure, where the fitted hazard is extrapolated. Additional analyses are presented in Section~\ref{sec:realsupp} of the Supplementary Material.

\section{Concluding remarks}

We proposed a nonparametric estimator of the bivariate survival function under bivariate right censoring that combines three ingredients: a modified self-consistency equation in which the half-line conditional survival functions are estimated externally, highly adaptive lasso working models for the two conditional hazards, and a one-step targeted update along a multivariate universal least favourable submodel with closed-form clever covariates and a studentized stopping rule. The targeting step provably aims at the score condition required for asymptotic linearity of the plug-in terms, and in simulations, with the normalization of Section~\ref{sec:sims}, it removes a meaningful fraction of the initial regularization bias in small samples while never disturbing calibration. 

An important direction is to relax independence between the failure-time and censoring vectors to conditional independence given observed covariates. This would require covariate-dependent conditional survival and censoring models, together with appropriate positivity and convergence conditions. Marginal survival could then be obtained by averaging the conditional joint survival function over the covariate distribution. Extension to higher-dimensional joint survival functions (\(d>2\)) is another important direction. The increasing number of censoring patterns introduces additional conditional distributions and raises challenges concerning compatibility, statistical accuracy, and computational scalability.

Another direction is nonparametric estimation of causal effects on bivariate survival outcomes. Incorporating treatment and baseline covariates into the proposed framework could support estimation of treatment-specific joint survival functions and their contrasts under appropriate assumptions for confounding and censoring. Establishing valid inference for these contrasts would extend the framework’s applicability to randomized trials and observational studies.

\section*{Declaration of the use of generative AI and AI-assisted technologies}

During the preparation of this work the authors used OpenAI Codex to adapt the
\LaTeX\ source to the \textit{Biometrika} template. After using this service the
authors reviewed and edited the content as necessary and take full responsibility
for the content of the publication.

\section*{Supplementary material}

The Supplementary Material includes details of the targeting step, technical lemmas and proofs, an additional
covariate-adjusted simulation scenario, and supplementary analyses of the
Diabetic Retinopathy Study.

\clearpage

\setcounter{section}{0}
\renewcommand{\thesection}{S\arabic{section}}

\setcounter{equation}{0}
\renewcommand{\theequation}{S\arabic{equation}}

\setcounter{table}{0}
\renewcommand{\thetable}{S\arabic{table}}

\setcounter{figure}{0}
\renewcommand{\thefigure}{S\arabic{figure}}

\setcounter{lemma}{0}
\renewcommand{\thelemma}{S\arabic{lemma}}

\setcounter{assumption}{0}
\renewcommand{\theassumption}{S\arabic{assumption}}

\section{Details of the targeted learning approach} \label{s:tmle}
\subsection{The initial highly adaptive lasso fit}\label{sec:initial}

For $k=1,2$, the conditional hazard $\Lambda_k$ is fit on stratum $k$: the $n_k$ subjects with $\delta_{3-k}=1$, whose conditioning coordinate is an observed failure time. We adopt a discrete-time working model. The interval $[0,\tau]$ is partitioned into $J$ equal bins $\{(\tau_{j-1},\tau_j]\}_{j=1}^{J}$, each stratum-$k$ subject is expanded into one person--period record per bin during which it remains at risk -- with its event indicator attached to the bin containing the observed time -- and the hazard is modeled as piecewise constant within bins,
\[
\lambda_k(u\mid z)=\exp\{\phi_k(u,z)^\top\beta_k\},
\qquad u\in(\tau_{j-1},\tau_j],
\qquad
z=
\begin{cases}
(y_2,\delta_2=1), & k=1,\\
(y_1,\delta_1=1), & k=2.
\end{cases}
\]
Here $\phi_k$ is a highly adaptive lasso dictionary of first-order (hinge) spline basis functions $(x-c)_+$ in the bin time $u$ and in the conditioning time $y_{3-k}$ (and in the baseline covariate $X$, when one is included), comprising the main terms and their two-way tensor products; knots $c$ are placed at empirical quantiles of the observed values, with the number of knots growing at the rate $n^{1/3}$. Under the person--period expansion the discrete-time likelihood coincides with a Poisson likelihood, so $\beta_k$ is estimated by $\ell_1$-penalized Poisson regression, with the penalty selected by $V$-fold cross-validation along the fitted \texttt{cv.glmnet} path (\texttt{lambda.min}). The fitted cumulative hazard $\Lambda_{kn}$ is the running sum of the fitted per-bin increments -- exactly piecewise linear in $u$ -- and the initial estimators $W_{1n}$ and $W_{2n}$ are its plug-ins through \eqref{eq:estw1}--\eqref{eq:estw2}. Cross-validation tunes this fit for the conditional hazards themselves, not for the survival functional built from them; the targeting step of the next subsection corrects the resulting regularization bias.

\subsection{The targeted learning approach}\label{app:target}

The cross-validated HAL fits $\Lambda_{1n}$ and $\Lambda_{2n}$ are tuned to estimate the conditional hazards themselves, not the survival functional built from them, and the plug-in estimator therefore inherits regularization bias. Theorem \ref{th:w1w2}(b) makes the requirement precise: asymptotic linearity of the plug-in terms $\Upsilon_{1n}$ and $\Upsilon_{2n}$ requires the fitted hazards to approximately solve the score equations of the corresponding canonical gradients, $\sup_{t}|\mathbb P_n D^*_{\Upsilon_{jn},t}|=o_p(n^{-1/2})$. We target this condition by updating the initial fits with a targeted maximum likelihood step. Two features distinguish our construction. First, the canonical gradients of Theorem \ref{th:w1w2} admit closed-form \emph{clever-covariate} representations: no auxiliary censoring model, no ridge projection onto estimated score spans, and no numerical inversion is needed to evaluate or to solve them. Second, the update travels along a \emph{multivariate universal least favorable submodel} \citep{van2016one,van2018targeted}, so that a single targeting pass -- a one-step TMLE -- solves the entire system of score equations simultaneously.

\subsection{Universal least favourable submodel}\label{sec:ulfm}

Suppose we have a one dimensional target parameter, a local least favorable model is defined as a one dimensional parametric submodel of $\mathcal{M}$ parametrized to go through $P$ at the origin. Let $\mathcal{H}$ denote a set whose closure of the linear span generates the full tangent space.  Let denote the set of such submodels  as $\mathcal{S}(P)=\{P_{\epsilon,h}:\epsilon, h\in \mathcal{H}\}$ where $P_{\epsilon=0,h}=P$. Let $\Psi(P_{\epsilon=0})$ denote a pathwise differentiable statistical parameter with a canonical gradient $D^*(P)$. For a regular and asymptotically linear estimator, the  Cram\'er--Rao lower bound corresponding to each submodel is 
\begin{align*}
CR(h \mid P)&=
\frac{
\left(
\left.\frac{d}{d\varepsilon}\Psi(P_{\varepsilon,h})\right|_{\varepsilon=0}
\right)^2
}{
-\,P\,\left.\frac{d^2}{d\varepsilon^2}\log\frac{dP_{\varepsilon,h}}{dP}\right|_{\varepsilon=0}
}\\
&=\frac{\big(PD^*(P)S_h\big)^2}{P S_h^2},
\end{align*}
where $S_h$ denote the score of $\{P_{\varepsilon,h}:\varepsilon\}$ at $\varepsilon=0$. Using the Cauchy-Schwarz inequality one can show that $CR(h \mid P)$ is maximized when $h$ is chosen such that the corresponding score at $\epsilon=0$ is equal to the canonical gradient of the parameter (i.e., $S_h = D^*(P)$). The resulting  submodel is a path of maximal change in target parameter per unit of information. To emphasize that this optimality property holds only locally at $\epsilon=0$, we refer to this submodel as a local least favorable model (LFM) and denote the submodel as $\{P_\epsilon^{lfm}: \epsilon \in R\}$. It is easy to see that $\left.\frac{d}{d\epsilon}\log dP_\epsilon^{\mathrm{lfm}}/dP_0\right|_{\epsilon=0}
=
D^*(P)(O).$
That is, the score of the submodel at $\epsilon=0$ coincides with the EIF vector. Moreover, along this submodel, $\left.\frac{d}{d\epsilon} P_n L(P_\epsilon^{\mathrm{lfm}})\right|_{\epsilon=0}
= P_n D^*(P).$ This equality suggests that a one dimensional maximum likelihood estimation that solves $\left.\frac{d}{d\epsilon} P_n L(P_\epsilon^{\mathrm{lfm}})\right|_{\epsilon=0}
=0$ indeed solves the efficient influence function (i.e., $P_n D^*(P)=0$). The targeted maximum likelihood estimator leverages this property to reduce the bias of an initial estimator by iteratively maximizing the corresponding parametric likelihood  along a path of maximal change in target parameter. However, because it is built on a local property, the iteration may not follow the desired direction when the initial estimator is far from the relevant part of the true probability distribution. To overcome this issue, \cite{van2016one} proposed one-dimensional universal least favorable submodel (ULFM) whose score equals the efficient influence curve at each of its parameter values, not just at 0. That is, for each  $\epsilon$, $\frac{d}{d\epsilon}\log dP_\epsilon^{\mathrm{ulfm}}/dP_0
=
D^*(P_\epsilon).$ They also showed that the targeted learning along a ULFM converges in one iteration thereby referring to this procedure as a one-step targeted learning. 

Let $\mu$ be a dominating measure and write $p_\varepsilon = \frac{dP_\varepsilon}{d\mu}$ and 
$p_0 = \frac{dP_0}{d\mu}$. Then we can define a ULFM for a scalar target parameter as
\begin{align*}
    p_\epsilon = p_0 \exp\left\{\int_0^\epsilon D^*(P_x) dx\right\}.
\end{align*}
In this case, $\frac{\partial P_n L(p_\epsilon)}{\partial \epsilon} = P_n D^*(P_\epsilon)$.  \citet[Section~8]{van2016one} generalize the ULFM for scalar parameters to multidimensional and curve-valued target parameters \citep[see also][Ch.~5]{van2018targeted} as
\begin{align} \label{eq:ulfm}
   p_\epsilon = p_0 \exp\left\{\int_0^\epsilon \frac{ [P_n D^*(P_x)]^{\T} D^*(P_x) }{\|P_n D^*(P_x)\|}dx\right\}.
\end{align}
We can show that $\frac{\partial P_n L(p_\epsilon)}{\partial \epsilon} = \|P_n D^*(P_\epsilon)\|$ where $\|\cdot\|$ denotes the Euclidean norm (or, more generally, the Hilbert-space norm associated with the target parameter). That is, the derivative of the empirical log-likelihood along this path equals the norm of the empirical mean of the canonical gradient. The choice of the integrand in (\ref{eq:ulfm}) is the one that induces the largest local change in the likelihood. The empirical log-likelihood is
$P_n L(P^{\rm lfm}_\epsilon)$. A Taylor expansion around $\epsilon=0$ gives $P_n L(P^{\rm lfm}_\epsilon)
\approx
P_n L(P) + \epsilon^{\T} P_n D^*(P)$. We only allow small updates $\|\varepsilon\|\le dx$, so maximizing the empirical log-likelihood locally reduces to maximizing its linear approximation $\epsilon^{\T} P_n D^*(P)$ (i.e., 
$\max_{\|\epsilon\|\le dx} \;\epsilon^{\T} P_n D^*(P)$). By Cauchy–Schwarz,
$\epsilon^{\T} P_n D^*(P)
\le
\|\epsilon\|\,\|P_n D^*(P)\|
\le
dx\,\|P_n D^*(P)\|$. Equality holds when
$\epsilon \propto P_n D^*(P)$. So the maximizer is
\[
\epsilon_n^*(P,dx)
=
dx\frac{P_n D^*(P)}{\|P_n D^*(P)\|},
\]
which motivates the definition of the ULFM in (\ref{eq:ulfm}). This is the direction that reduces its norm as fast as possible (recall $\frac{\partial P_n L(p_\epsilon)}{\partial \epsilon} = \|P_n D^*(P_\epsilon)\|$).

The parametric submodel (\ref{eq:ulfm}) can also be used in settings where the target parameter is a curve such as univariate \citep{cai2020one} or multivariate survival probabilities. In this case one can define a grid of targeting points and define a multidimensional target parameter as  the target estimand evaluated at each grid point. Using the ULFM approach we can  construct a one-dimensional parametric submodel  that can be used to solve the canonical gradient equations at all grid points simultaneously. 

\subsection{Score representation used for targeting}\label{s:clever}

Let \(dM_1(u\mid Y_2)=dN_1(u)-I(Y_1\ge u)d\Lambda_1(u\mid Y_2)\) and
\(dM_2(u\mid Y_1)=dN_2(u)-I(Y_2\ge u)d\Lambda_2(u\mid Y_1)\). For $k=1,2$, define the score operator of the conditional-hazard factor as
\[
A_1(h)(O)=\delta_2\int h(u,Y_2)\,dM_1(u\mid Y_2),
\qquad
A_2(h)(O)=\delta_1\int h(u,Y_1)\,dM_2(u\mid Y_1),
\]
so that the tangent space of the $k$th hazard factor is the closure of $\{A_k(h):h\}$. In Corollary \ref{coro:collapse} we show that, under independent censoring, the canonical gradients of (\ref{eq:Ups1}) and (\ref{eq:Ups2}) can be represented as 
\begin{equation}\label{eq:closedD2}
D^*_{\Upsilon_k,t}
=
A_k\big(H^{(k)}_{t}\big),
\qquad \text{for } k=1,2,
\end{equation}
where $H^{(1)}_{t}(u,y_2)
=
-\,\Ind\{u\le t_1\}\,\Ind\{y_2>t_2\}\;
W_1(t_1,u^-,y_2)\;\kappa_1(u,y_2),$ and $H^{(2)}_{t}(u,y_1)
=
-\,\Ind\{u\le t_2\}\,\Ind\{y_1>t_1\}\;
W_2(t_2,y_1,u^-)\;\kappa_2(u,y_1),$ with 
$\kappa_1(u,y_2)
=
\bar G(0,y_2^-)/\bar G(u^-,y_2^-)-1$ and $\kappa_2(u,y_1)=\bar G(y_1^-,0)/\bar G(y_1^-,u^-)-1$.

\subsection{The one-step targeted maximum likelihood estimator}\label{s:onestep}

Both the initial fit and the targeting update remain within the discrete-time working model. On a partition $\{\tau_j\}_{j=0}^{J}$ of $[0,\tau]$, subject $i$ in stratum $k$ (the $n_k$ subjects with $\delta_{3-k}=1$) has conditional hazard
\[
\lambda^{(k)}_i(u)=\exp\{\eta^{(k)}_i(j)\},
\qquad u\in(\tau_{j-1},\tau_j],
\]
piecewise constant within time bins; the initial $\eta^{(k)}$ is the cross-validated $\ell_1$-penalized HAL discrete-time Poisson fit of Section \ref{sec:initial}. At grid point $t^{(\ell)}$ the empirical score $d_{k,\ell}=\mathbb P_n D^*_{\Upsilon_k,t^{(\ell)}} = \mathbb P_n A_k(H^{(k)}_{t^{(\ell)}})$ is evaluated exactly under the working model (the cumulative hazards are exactly piecewise linear, so all integrals are finite sums); collect $\bm d_k=(d_{k,1},\ldots,d_{k,m})^\top$.

Specializing \eqref{eq:ulfm} to the score system of hazard $k$, the multidimensional ULFM tilts the log-hazard in the direction of the score-weighted clever covariate:
\begin{equation}\label{eq:direction}
\eta^{(k)}
\;\longleftarrow\;
\eta^{(k)}
+
dx\;
\sum_{\ell=1}^{m}
\frac{d_{k,\ell}}{\lVert \bm d_k\rVert}\,
H^{(k)}_{t^{(\ell)}},
\end{equation}
which is the update \eqref{eq:update} of the main text with $dx$ in place of $\epsilon$, where before every step all quantities on the right-hand side -- the scores $d_{k,\ell}$, the survival factors $W_k$ inside each $H^{(k)}_{t^{(\ell)}}$, and the martingale residuals -- are recomputed from the \emph{current} $\eta^{(k)}$. Tilting $\eta^{(k)}$ by $\sum_\ell w_\ell H^{(k)}_{t^{(\ell)}}$ produces the submodel score $\sum_\ell w_\ell D^*_{\Upsilon_k,t^{(\ell)}}$, so \eqref{eq:direction} is exactly the multidimensional ULFM with its abstract direction replaced by the closed-form clever covariates, and the ascent identity of Section \ref{sec:ulfm} -- $\frac{\partial}{\partial\epsilon}\mathbb P_n L(p_\epsilon)=\lVert\mathbb P_n D^*(P_\epsilon)\rVert$ -- holds along the path: the empirical log-likelihood increases at a rate equal to the norm of the remaining score vector. \yl{In practice the path is traversed in small discrete steps and stopped by the rule of Section \ref{s:stopping}; the step size, the step budget, the space in which the fluctuation is carried out, and the other implementation choices are collected in Section \ref{s:impl}.} The two hazards are targeted separately, and the targeted $\eta^{(1)},\eta^{(2)}$ induce the targeted conditional survivals $W_{1n}^*, W_{2n}^*$.

\subsection{Stopping: a studentized score criterion}\label{s:stopping}

The path is run until a studentized score criterion is met or a step budget is exhausted. Write $D^*_{i,\ell}=D^*_{\Upsilon_k,t^{(\ell)}}(O_i)$ for subject $i$'s score contribution at grid point $\ell$, so $d_{k,\ell}=\frac1n\sum_i D^*_{i,\ell}$, and let
\begin{equation}\label{eq:tstat}
\sigma_\ell=\Big(\tfrac1n\sum_{i=1}^n\big(D^*_{i,\ell}\big)^2\Big)^{1/2},
\qquad
t_\ell=\frac{ n^{1/2}\,d_{k,\ell}}{\sigma_\ell}.
\end{equation}
Here $\sigma_\ell$ is the \emph{uncentered} second moment of the score contributions \citep{rytgaard2024onestep}; near the stopping region the score mean is negligible, so $\sigma_\ell$ coincides with the centered standard deviation and $t_\ell$ acts as a studentized score statistic for the hypothesis that the $\ell$th score equation is solved. Following \citet{rytgaard2024onestep},
the path stops when
\begin{equation}\label{eq:stoprule}
\max_{\ell:\,n_{\mathrm{eff}}(\ell)\ge 10}|t_\ell|\;\le\; \frac{1}{\log n},
\qquad
n_{\mathrm{eff}}(\ell)=\#\{i: D^*_{i,\ell}\neq 0\},
\end{equation}
where the mask $n_{\mathrm{eff}}(\ell)\ge 10$ excludes grid points supported by only a handful of subjects, whose $t_\ell$ is noise divided by noise. \yl{Rule \eqref{eq:stoprule} is the criterion of \citet{rytgaard2024onestep}: their Lemma 1 shows that a universal least favourable path along which the log-likelihood is bounded attains it, and their argument applies to \eqref{eq:direction} with their constant replaced by $1/\min_\ell\sigma_\ell$ over the retained grid points, which is one role of the mask $n_{\mathrm{eff}}(\ell)\ge 10$. They also propose directions weighted by the variance or covariance of the scores; we use the unweighted direction \eqref{eq:direction}.} Per coordinate, \eqref{eq:stoprule} requires \begin{align} \label{eq:stop}
|d_{k,\ell}|\le\sigma_\ell/( n^{1/2}\log n)=o_p(n^{-1/2}),
\end{align}
with $\sigma_l=O_p(1)$: the score-equation rate condition of Theorem \ref{th:w1w2}(b), referenced to each coordinate's own sampling variability rather than to a fixed absolute scale. In finite samples the criterion may not be attained within the step budget (near-degenerate corner grid points can hold the maximum above the threshold); in that case the returned fit is the likelihood arg-max along the visited path, and the attained score norms are recorded (Section~\ref{s:impl} summarizes them). Rule \eqref{eq:stoprule} is criterion \eqref{eq:stop} of the main text, with $\sigma_\ell$ written for $\sigma_{k,\ell}$. In this supplement the resulting procedure is called the one-step TMLE with $t$ stopping.

The final estimator of the bivariate survival function -- \emph{Pruitt Targeted HAL}  -- is the solution $S_n$ of the modified self-consistency equation \eqref{eq:msc} with $W_{1n}, W_{2n}$ replaced by the targeted conditional survivals $W^*_{1n}, W^*_{2n}$. The fitted hazards are finite and are defined on $[0,\tau]$ only, so $W_{kn}(\tau,y_1,y_2)$ is in general positive and \eqref{eq:msc} leaves this share of the mass of a singly censored pair beyond $\tau$; $S_n(\tau,t_2)$ and $S_n(t_1,\tau)$ then need not vanish. If the failure times are known to lie in $[0,\tau]^2$, $W_{kn}(t_k,y_1,y_2)$ may be replaced in \eqref{eq:msc} by the fitted conditional survival function given failure by $\tau$, $\{W_{kn}(t_k,y_1,y_2)-W_{kn}(\tau,y_1,y_2)\}/\{1-W_{kn}(\tau,y_1,y_2)\}$, and $W^*_{kn}$ likewise; all of the mass then lies in $[0,\tau]^2$, and $S_n(\tau,t_2)=S_n(t_1,\tau)=0$. Pruitt HAL and Pruitt Targeted HAL use this normalized version in the simulation studies of Section~\ref{sec:sims} of the main text and of Sections~\ref{sm:sims} and~\ref{s:jres}, where the condition holds, but not in the data analysis of Section~\ref{sec:real-data} of the main text and of Section~\ref{sec:realsupp}.

\subsection{Implementation of the targeting path}\label{s:impl}
The continuous path \eqref{eq:direction} is traversed in discrete steps. Writing $H=\sum_{\ell}(d_{k,\ell}/\lVert\bm d_k\rVert)\,H^{(k)}_{t^{(\ell)}}$ for the current direction, each step updates $\eta^{(k)}\leftarrow\eta^{(k)}+(dx_{\max}/\lVert H\rVert_\infty)\,H$, where $dx_{\max}=0.05$ is the largest change of the log-hazard, in sup norm over the lattice cells, allowed in a single step; all quantities entering $H$ are recomputed from the current fit before every step. Along the continuous path the log-likelihood cannot decrease, so a decrease after a proposed step is a discretization effect: the step is then halved (at most eight times), the path ends after three consecutive non-improving steps, and the fit returned is the likelihood arg-max along the visited path. The stopping rule \eqref{eq:stoprule} is checked before every step, within a budget of $4000$ steps. %
The attained score norms are recorded for every fit: the median root-mean-square of the $81$ empirical scores falls by more than $95\%$ in every scenario--size cell (in individual fits by at least $80\%$), and the endpoint values quantify the residual of the score condition of Theorem \ref{th:w1w2}(b) directly. The rule enforces the rate of Theorem \ref{th:w1w2}(b) on the $9\times 9$ targeting grid; its extension to the supremum over $t\in[0,\tau]^2$ is an approximation whose quality is governed by the grid resolution. Finally, the update acts on the log-hazard values $\eta^{(k)}$ themselves, one value per subject and time bin, and not on the coefficients $\beta_k$ of the HAL basis of Section \ref{sec:initial}; the clever covariates therefore need not be expressible in the basis selected by the initial fit, and the targeted hazard is not constrained by the $\ell_1$ penalty of the initial lasso problem, which is how the update can remove regularization bias that the initial fit cannot express. The sensitivity of the results to the resolution of the working model is examined in Section \ref{s:jres}.

\section{The V-fold jackknife} \label{sm:vfold}
Consider an  asymptotically linear estimator with   an influence function $\varphi$ and a remainder term $R$. Specifically, 
we have

\[
\hat\Psi(P_n) - \Psi(P_0) = \frac{1}{V} \sum_{v=1}^V P^1_{n,v} \, \varphi + R(P_n, P_0),
\]
and
\[
\hat\Psi(P_{n,-v}) - \Psi(P_0) = \frac{1}{V-1} \sum_{\substack{v'=1 \\ v' \neq v}}^V P^1_{n,v'} \, \varphi + R(P_{n,-v}, P_0).
\]
Let $IC_{Jack}(v) = V\hat \Psi(P_n)-(V-1)\hat\Psi(P_{n,-v}) $ denote a jackknife influence curve including data in the $v$th fold. Then we have, 
\[
IC_{Jack}(v)- \Psi(P_0)  = P^1_{n,v} \, \varphi + R(P_{n,-v}, P_0) + V \{R(P_n, P_0)-R(P_{n,-v}, P_0)\}.
\]
Let $\bar{IC}_{Jack} = \frac{1}{V} \sum_{v=1}^V IC_{Jack}(v)$.  We define the V-fold jackknife variance estimator  of $\sigma^2=Var (\varphi(O))$ as
    $\hat \sigma_{Jack}^2=(V-1)^{-1}\sum_v(IC_{Jack}(v)-\bar{IC}_{Jack})^2.$
In this formulation, $Var (\hat\Psi(P_n)) = \frac{1}{V^2} \sum_v (\frac{1}{n/v})^2 \frac{n}{v} \sigma^2 = \frac{\sigma^2}{n}$. Also, $Var(P^1_{n,v} \, \varphi) = (\frac{1}{n/V})^2 \sum_{v=1}^{n/V} \sigma^2 = \frac{V}{n} \sigma^2$. Lemma \ref{lemm:jve} shows that the V-fold jackknife variance estimator $\hat \sigma_{Jack}^2$ estimates $\frac{V}{n} \sigma^2$. Hence, $\frac{n}{V}\hat \sigma_{Jack}^2$ will estimate $\sigma^2$. 

Using Lemma \ref{thm:jack} in the Supplementary Material, restated from \cite{li2026v} for completeness, we can show that 
\[
\frac{V^{1/2}\,(\bar{IC}_{Jack}- \Psi(P_0))}{\hat \sigma_{Jack}}
\ \rightsquigarrow\ t_{V-1},
\]
where $t_{V-1}$ denotes a $t$-distribution with $(V-1)$ degrees of freedom. The intuition is: if the remainder terms are negligible, then $IC_{Jack}(v)-\Psi(P_0)=P^1_{n,v}\varphi$ for each $v$, so each fold mean is asymptotically normal and studentization across the $V$ independent fold means yields the $t_{V-1}$ limit. The lemma assumes that $\max_{1\le v\le V}\big|R(P_{n,-v},P_0)\big| = o_p(n^{-1/2})$, a standard second-order remainder condition used to establish asymptotic linearity of an estimator. 

Importantly, by Lemma 2 of \cite{li2026v}, the difference $\bar{IC}_{Jack} - \hat\Psi(P_n)$, which is minus the jackknife bias estimate, is $o_p(\widehat{SE})$, where $\widehat{SE} = \hat \sigma_{Jack}/V^{1/2}$. As an immediate consequence, we can centre the confidence interval at the full-sample estimator $\hat\Psi(P_n)$ \citep[Corollary 1]{li2026v}. Hence a $(1-\alpha)$-level confidence interval for $\Psi(P_0)$ is
    $\hat\Psi(P_n) \pm t_{V-1,\,1-\alpha/2}\, \widehat{SE},$ where $  \widehat{SE} = \hat \sigma_{Jack}/V^{1/2}$, which is equivalent to (\ref{eq:ci}) in our setting.
This result yields pointwise confidence intervals for the bivariate survival function. Moreover, as discussed in \cite{li2026v}, the pointwise result extends to a multivariate t-type limit for any finite collection of time points. 

\begin{remark}
    One can also construct simultaneous confidence intervals for the estimated bivariate survival function by extending the jackknife procedure to vector-valued parameters. See Theorem 4 of \cite{li2026v}. 
\end{remark}

\section{Required lemmas and assumptions} \label{sec:lemmas}

\begin{lemma}[Lemma 1 in \cite{li2026v}] \label{lemm:jve}
\label{lem:Sequiv}
Fix $V\ge 2$ and let $|I_v|=n/V\to\infty$. Denote $W_v=P^1_{n,v}\varphi$,
$\bar W=V^{-1}\sum_{v=1}^V W_v$, and
\[
\hat \sigma_W^2=\frac{1}{V-1}\sum_{v=1}^V (W_v-\bar W)^2,
\qquad
\hat \sigma_{Jack}^2=(V-1)^{-1}\sum_v(IC_{Jack}(v)-\bar{IC}_{Jack})^2.
\]
Assume that $\max_{1\le v\le V}\big|R(P_{n,-v},P_0)\big| = o_p(n^{-1/2})$, 
\textcolor{black}{$\E_{P_0}\{\varphi(O)\}=0$}, and that \textcolor{black}{$0<\sigma^2=\Var(\varphi(O))<\infty$}.  Then
\[
\frac{n}{V}\hat \sigma_W^2 \CiD \sigma^2\frac{\chi^2_{V-1}}{V-1}.
\]
 Moreover, $\hat \sigma_{Jack}^2 = \hat \sigma_W^2 + o_p(n^{-1})$, which implies $\hat \sigma_{Jack}^2 = \hat \sigma_W^2\{1+o_p(1)\}$. 
\end{lemma}

\begin{lemma}[Theorem 1 in \cite{li2026v}]\label{thm:jack}
    {\color{black} Fix $V\ge2$ and assume the folds are exactly balanced with $|I_v|=n/V\to\infty$. Let $W_v=P^1_{n,v}\varphi$ and $S_W^2=(V-1)^{-1}\sum_{v=1}^V (W_v-\bar W)^2$. Suppose $\E_{P_0}[\varphi]=0$, $0<\sigma^2=\E_{P_0}[\varphi^2]<\infty$, $R(P_{n},P_0)=o_p(n^{-1/2})$, and $\max_{1\le v\le V} |R(P_{n,-v}, P_0)| = o_p(n^{-1/2})$. Then}  
    \[
\frac{{V}^{1/2}\,(\bar{IC}_{Jack}-\Psi(P_0))}{\hat \sigma_{Jack}}
\ \CiD \  t_{V-1}.
\]
\end{lemma}

\begin{lemma}[Bivariate Helly--Bray bound]\label{lemm:hb2}
Let \(\mathcal T=[0,\tau_1]\times[0,\tau_2]\), and suppose that
\(H\in\ell^\infty(\mathcal T)\) is in the uniform closure of the
functions having finite sectional variation norm. Thus, there exist
functions \(H_m\) such that
\[
\|H-H_m\|_\infty\to0,
\qquad
\|H_m\|_v^*=M(m)<\infty.
\]
If \(F\) has finite sectional variation, then
\[
\left|\int_{\mathcal T}H\,dF\right|
\le
\|H-H_m\|_\infty\|F\|_v^*
+
C_{\mathcal T}\|F\|_\infty\|H_m\|_v^*,
\]
where \(C_{\mathcal T}<\infty\) is the constant arising from the
bivariate integration-by-parts formula.
\end{lemma}

{\ylon
\begin{lemma}[Donsker property of the score classes]\label{lem:donsker}
Under Assumptions \ref{assump:indep}--\ref{ass:pos}, the classes
\[
\mathcal D_j=\{D^*_{\Upsilon_j,t}: t\in\mathcal T\},\qquad j=1,2,
\]
are contained in a ball $\{f:\|f\|_v^*\le M\}$ of finite sectional variation norm in the space of cadlag functions of the observed data, and are therefore $P_0$-Donsker. The same conclusion holds for the classes obtained by replacing $(\Lambda_j,W_j)$ with estimates $(\Lambda_{jn},W_{jn})$ whose hazards lie, with probability tending to one, in a fixed ball $\{\|\lambda\|_v^*\le M'\}$ (Assumption \ref{assump:cadlag}), and hence for the difference classes $\{D^*_{\Upsilon_{jn},t}-D^*_{\Upsilon_j,t}: t\in\mathcal T\}$.
\end{lemma}

\begin{proof}[sketch]
Take $j=1$. By Corollary \ref{coro:collapse},
\[
D^*_{\Upsilon_1,t}(O)
=
\delta_2\Big[\delta_1\,\Ind\{Y_1\le t_1\}\,H^{(1)}_t(Y_1,Y_2)
-\int_0^{Y_1\wedge t_1}H^{(1)}_t(u,Y_2)\,\lambda_1(u\mid Y_2)\,du\Big],
\]
with $H^{(1)}_t(u,y_2)=-\Ind\{u\le t_1\}\Ind\{y_2>t_2\}\,W_1(t_1,u^-,y_2)\,\kappa_1(u,y_2)$.
Each factor is bounded and of finite sectional variation as a function of $(u,y_2)$, uniformly in $t$: the indicators are indicators of rectangles; $W_1(t_1,u^-,y_2)=\exp\{-\int_{u}^{t_1\vee u}\lambda_1(v\mid y_2)\,dv\}$ is a bounded, monotone-in-$u$ functional of a hazard with $\|\lambda_1\|_v^*<\infty$ (Assumption \ref{assump:cadlag}), so its sectional variation is bounded by a constant depending only on $\|\lambda_1\|_v^*$ and $\tau$; and $\kappa_1(u,y_2)=\bar G(0,y_2^-)/\bar G(u^-,y_2^-)-1$ is a ratio of bivariate survival functions (monotone, hence of finite sectional variation) whose denominator is bounded away from zero on $[0,\tau]\times\mathcal Y_2$ by the at-risk bound $R_1\ge c$ of Assumption \ref{ass:pos}. Products and quotients (with denominators bounded away from zero) of bounded functions of finite sectional variation have finite sectional variation, and so does $y_1\mapsto\int_0^{y_1\wedge t_1}H^{(1)}_t(u,y_2)\lambda_1(u\mid y_2)\,du$. The point $t$ enters only through the thresholds of the indicators and as the upper limit of the product integral, and the resulting bound on $\|D^*_{\Upsilon_1,t}\|_v^*$ does not depend on $t$. The class $\{f:\|f\|_v^*\le M\}$ of cadlag functions with sectional variation norm bounded by $M$ is $P_0$-Donsker \citep{gill1995inefficient,van2017generally}, which proves the first claim; the second follows by the same computation with the constants of Assumption \ref{assump:cadlag} in place of $\|\lambda_1\|_v^*$, and differences of elements of two Donsker classes form a Donsker class. The case $j=2$ is symmetric.
\end{proof}
}

\begin{lemma}[Implicit function theorem]\label{lem:ift} Assume
\begin{enumerate}
    \item \( U \) is a continuously Fréchet differentiable functional from an open subset \( \Xi \) of $\{\ell^\infty(\mathcal T)\}^2$ into $\ell^\infty(\mathcal T)$, with \((S, \Psi) \in \Xi\). The continuity of the derivative is defined with respect to the operator norm: if \(\|x_n - x\|_\infty \to 0\), then 
    \[
    \sup_{\|h\| \leq 1} \|dU(x_n)(h) - dU(x)(h)\|_\infty \to 0.
    \]
    
    \item The partial derivative \(d_1U(S, \Psi) : (D([0, \tau]), \|\cdot\|_\infty) \to (D([0, \tau]), \|\cdot\|_\infty)\) is invertible, and its inverse is continuous (i.e., it is an isomorphism).
\end{enumerate}
Then there are open neighborhoods \( K_0 \) of \( \Psi \) and \( L_0 \) of \( S \) in \((D([0, \tau]), \|\cdot\|_\infty)\) such that for each \( \Psi' \in K_0 \), there is a unique \( S' \in L_0 \) such that \( U(S', \Psi') = 0 \). Moreover, if we define \( \Theta \) by \( S' = \Theta(\Psi') \), then for \( K \) and \( L \) small enough, \( \Theta(\cdot) \) is a continuously Fréchet differentiable mapping from \( K \) into \( L \). Its derivative is 
\[ d\Theta(\Psi) = - [d_1U\{\Theta(\Psi), \Psi\}]^{-1} \circ d_2U\{\Theta(\Psi), \Psi\}. \]
\end{lemma}

\begin{lemma}[Integration by Parts, Lemma 6.1 of \protect\citet{vanderlaanthesis} ]
\label{lem:ibp}
Let  \(F\) and \(H\) be cadlag functions with finite sectional
variation norm on   \([0,\tau]^2\). Then, we have
\[
\begin{aligned}
\int_0^s \int_0^t F(u,v)\,H(du,dv)
&=
\int_0^s \int_0^t H\big([u,s]\times[v,t]\big)\,F(du,dv)
\\
&\quad
+
\int_0^s H\big([u,s]\times(0,t]\big)\,F(du,0)
\\
&\quad
+
\int_0^t H\big((0,s]\times[v,t]\big)\,F(0,dv)
\\
&\quad
+
F(0,0)H\big((0,s]\times(0,t]\big).
\end{aligned}
\]
\end{lemma}

\begin{assumption} \label{as:frechet}
Let \(\mathcal T=[0,\tau_1]\times[0,\tau_2]\) denote the time region on which
the bivariate survival function is estimated. Assume that there exists a constant
\(c>0\) such that
\[
    \inf_{y\in \mathcal Y_{00}} S(y_1,y_2) \ge c,
\]
where \(\mathcal Y_{00}\subseteq \mathcal T\) denotes the support of the doubly censored
subdistribution \(P_{00}\). Moreover, the map \(U\) is considered on the sup-norm
neighborhood
\[
    \mathcal N_c(S)
    =
    \left\{
        \widetilde S\in \ell^\infty(\mathcal T):
        \|\widetilde S-S\|_\infty < c/2
    \right\}.
\]
\end{assumption}

Under Assumption \ref{as:frechet}, there exists a sup-norm neighborhood of \(S\) such that
every \(S'\) in this neighborhood satisfies
    $\inf_{y\in\mathcal Y_{00}} S'(y_1,y_2)\ge c/2$. 
Hence the inverse map \(S'\mapsto 1/S'\) is well-defined and Fr\'echet
differentiable on this neighbourhood which is needed in Lemma \ref{lem:ift}.

\begin{assumption}[Uniform stability of the population equation]
\label{ass:stability}
Assume that $S_0\in\mathcal S$. For each $s\in\mathcal S$,
define
\[
(A_s h)(t)
=
\int_{\mathcal Y_{00}}
\left\{
\frac{h(t\vee y)}{S_0(y)}
-
\frac{s(t\vee y)h(y)}{s(y)S_0(y)}
\right\}
\,dP_{00}(y).
\]
Assume that $I-A_s$ is a bounded linear bijection on
$\ell^\infty(\mathcal T)$ for every $s\in\mathcal S$ and
that, for some constant $C<\infty$,
\[
\sup_{s\in\mathcal S}
\bigl\|(I-A_s)^{-1}\bigr\|_{\mathrm{op}}
\le C.
\]
\end{assumption}

\begin{lemma}[Grid-to-continuum control of the targeted scores]\label{lem:grid-uniform}
For each $j=1,2$, suppose the following conditions hold.
\begin{enumerate}
\item[(i)] For a deterministic sequence $r_{jn}>0$, the final hazard obeys $\|\widehat\lambda_j-\lambda_{0j}\|_{L^2(\mu_j)}=O_p(r_{jn})$. With $\widehat H_{j,t}$ denoting the closed-form clever covariate, assume, uniformly for $0<h\le h_0$,
\begin{align*}
\sup_{\|t-s\|_\infty\le h}\|\widehat H_{j,t}-\widehat H_{j,s}\|_{L^2(\mu_j)}&=O_p(h^{1/2}),\\
\sup_{\|t-s\|_\infty\le h}\|\widehat D_{j,t}-\widehat D_{j,s}\|_{L^2(\Pz)}&=O_p(h^{1/2}).
\end{align*}
Here $\mu_j$ is the dominating measure for the corresponding conditional hazard, and its at-risk factor $R_j$ is at most one. These moduli hold, for example, under uniformly bounded true and fitted hazards and clever-covariate factors, bounded time horizon, and $O(h)$ probability/mass for threshold strips in the conditioning coordinate, provided the relevant event and compensator measures have bounded densities relative to the measures used in these bounds.
\item[(ii)] We have $h_n\to0$,
\[
\sqrt n\,h_n^{1/2}r_{jn}\to0,
\qquad
\max_{s\in\T_n}|\Pn\widehat D_{j,s}|=o_p(n^{-1/2}).
\]
\end{enumerate}
Then, for $j=1,2$,
\[
\sup_{t\in\T}|\Pn D^*_{\Upsilon_{jn},t}|=o_p(n^{-1/2}).
\]
Thus the uniform empirical score condition in Theorem~1(b) follows from the stated finite-grid conditions.
\end{lemma}
\begin{proof}
Fix $j$ and suppress its subscript. For every $t\in\ \mathcal{T}$, choose a nearest grid point $\pi_n(t)\in\mathcal{T}_n$, so that $\|t-\pi_n(t)\|_\infty\le h_n$. The triangle inequality gives
\begin{equation}\label{eq:decomp}
\sup_{t\in\mathcal{T}}|\Pn\widehat D_t|\le\max_{s\in\mathcal{T}_n}|\Pn\widehat D_s|+\sup_{\|t-s\|_\infty\le h_n}|\Pn(\widehat D_t-\widehat D_s)|.
\end{equation}
Decompose the last term into its population and centered empirical parts. Conditional on the fitted functions (equivalently, treating them as fixed arguments of $\Pz$), the true compensator identity for the observed-failure stratum gives
\begin{equation}\label{eq:comp}
\Pz\widehat D_t=\int\widehat H_t(u,y)R(u\mid y)\{\lambda_0(u\mid y)-\widehat\lambda(u\mid y)\}\,d\mu(u,y).
\end{equation}
Here the sign convention for $\widehat H_t$ agrees with the closed-form score $A_j(\widehat H_{j,t})$. By Cauchy--Schwarz, $0\le R\le1$, and (i),
\begin{align}
\sup_{\|t-s\|_\infty\le h_n}|\Pz(\widehat D_t-\widehat D_s)|
&\le \sup_{\|t-s\|_\infty\le h_n}\|\widehat H_t-\widehat H_s\|_{L^2(\mu)}\|\widehat\lambda-\lambda_0\|_{L^2(\mu)}\notag\\
&=O_p(h_n^{1/2}r_n)=o_p(n^{-1/2}).\label{eq:pop}
\end{align}
For the empirical part, set $G=\sqrt n(\Pn-\Pz)$ and
\[
\Delta_n=\sup_{\|t-s\|_\infty\le h_n}\|\widehat D_t-\widehat D_s\|_{L^2(\Pz)}=O_p(h_n^{1/2})=o_p(1).
\]
Fix $\varepsilon>0$ and take the deterministic Donsker class $\mathcal F_\varepsilon$ from Lemma \(\ref{lem:donsker}\). On the event that the entire fitted score class lies in $\mathcal F_\varepsilon$ and $\Delta_n\le\delta$,
\[
\sup_{\|t-s\|_\infty\le h_n}|G(\widehat D_t-\widehat D_s)|\le
\sup_{\substack{f,g\in\mathcal F_\varepsilon\\\|f-g\|_{L^2(\Pz)}\le\delta}}|G(f-g)|.
\]
For each fixed $\varepsilon$, asymptotic $L^2(\Pz)$-equicontinuity of the empirical process on the deterministic Donsker class makes the right-hand side negligible in the iterated limit $n\to\infty$ followed by $\delta\downarrow0$. The localization failure probability is asymptotically at most $\varepsilon$, while $\Pr(\Delta_n>\delta)\to0$. Finally let $\varepsilon\downarrow0$. Consequently,
\begin{equation}\label{eq:emp}
\sup_{\|t-s\|_\infty\le h_n}|(\Pn-\Pz)(\widehat D_t-\widehat D_s)|=o_p(n^{-1/2}).
\end{equation}
Combining \eqref{eq:decomp}, \eqref{eq:pop}, \eqref{eq:emp}, and the attained grid-score condition in (ii) yields the claim. The argument applies separately to $j=1,2$.
\end{proof}
\begin{remark}[Threshold strips and the implemented grid]
For $\|t-s\|_\infty\le h$, let
\[
 I_1=(\min\{s_1,t_1\},\max\{s_1,t_1\}],\qquad
 I_2=(\min\{s_2,t_2\},\max\{s_2,t_2\}].
\]
These are the half-open intervals between the respective coordinates, each of length at most $h$. For $\widehat H_{1,t}(u,y)$, outside the strips $u\in I_1$ and $y\in I_2$, the indicators $\mathbf1\{u\le t_1\}$ and $\mathbf1\{y>t_2\}$ agree with their counterparts at $s$. On the region where their common product is one, the remaining difference is in the survival factor; for bounded nonnegative fitted hazards,
\[
 |\widehat W_1(t_1,u^-,y)-\widehat W_1(s_1,u^-,y)|
 \le |t_1-s_1|\,\|\widehat\lambda_1\|_\infty
 \le h\|\widehat\lambda_1\|_\infty.
\]
If $\widehat\kappa_1$ and the survival factors are bounded, this implies
\[
 |\widehat H_{1,t}(u,y)-\widehat H_{1,s}(u,y)|
 \le C\{\mathbf1(u\in I_1)+\mathbf1(y\in I_2)+h\}.
\]
When both strips have $O(h)$ $\mu_1$-mass, squaring and integrating yields the $O_p(\sqrt h)$ kernel modulus in (ii); the corresponding score modulus also requires the event and compensator measure bounds stated there. The argument for $j=2$ is symmetric. Boundedness of $\widehat\kappa_j$ suffices for the population increment, whereas the same-sample Donsker localization must cover the entire fitted score, including $\widehat\kappa_j$ and the final targeting update. A fixed $9\times9$ grid does not have $h_n\to0$; masking points or exhausting a step budget does not imply (iii). The lemma applies to grids whose \emph{controlled} points have vanishing covering radius and whose score tolerance is attained.
\end{remark}

\section{Proofs of the theoretical results}\label{sec:proofs}

\subsection{Proof of Theorem \ref{th:w1w2}}

Let  $W_{1}(P)(t_1,y_1,y_2) = P(T_1>t_1 \mid T_1>y_1, T_2=y_2)$, $dP_{01}(y_1,y_2) = P_0( T_1>y_1,  T_2=y_2,C_1=y_1,C_2>y_2)dy_1dy_2$, and 
\begin{align}
   \Upsilon(P,P_0,t_1,t_2)= \int_{0} \int _{t_2} W_{1}(P)(t_1,y_1,y_2) dP_{01}(y_1,y_2). \label{eq:parm}
\end{align}
The conditional probability $W_{1}(P)(t_1,y_1,y_2)$ can be represented as a function of the conditional hazard $d\Lambda(t\mid T_1>y_1, T_2=y_2)$, 
\begin{align*}
    W_{1}(P)(t_1,y_1,y_2) &= \frac{P(T_1> \max(t_1,y_1) \mid Y_2=y_2,\delta_2=1)}{P(T_1> y_1 \mid Y_2=y_2,\delta_2=1)}\\
                         & = \prod_{u\in(y_1,\max(t_1,y_1)]} \{1- d\Lambda_1(u \mid Y_2=y_2,\delta_2=1)\}.
\end{align*}

For clarity, we represent the conditional probability in terms of the relevant parts of the likelihood; that is $W_{1}(P)(t_1,y_1,y_2)\equiv W_{1}(d\Lambda_1)(t_1,y_1,y_2)$. Similarly, we can write $\Upsilon(P,P_0,t_1,t_2)=\Upsilon(d\Lambda_1,P_0,t_1,t_2)$. Hence the corresponding plug-in estimator is  $\Upsilon(d\Lambda_{1n},P_0,t_1,t_2)$. 

\textbf{First order linearization.} 
The pathwise derivative of
\[
\Upsilon_1(d\Lambda_1;t_1,t_2)
=
\int_0^\infty \int_{t_2}^\infty
W_1(d\Lambda_1)(t_1,y_1,y_2)\,
P_{01}(dy_1,dy_2)
\]
along the multiplicative hazard submodel
\[
d\Lambda_{1,\varepsilon}(u\mid y_2)
=
e^{\varepsilon h(u,y_2)}
\,d\Lambda_1(u\mid y_2)
\]
is obtained as follows. For simplicity of notation we denote $W_1(d\Lambda_{1,\varepsilon})(t_1,y_1,y_2) \equiv W_{1,\varepsilon}(t_1,y_1,y_2)$. 
For fixed $(y_1,y_2)$,
\[
W_{1,\varepsilon}(t_1,y_1,y_2)
=
\prod_{u\in (y_1,\max(t_1,y_1)]}
\Bigl\{1-d\Lambda_{1,\varepsilon}(u\mid y_2)\Bigr\}.
\]

Using the derivative formula for product integrals,
\[
\left.
\frac{d}{d\varepsilon}
W_{1,\varepsilon}(t_1,y_1,y_2)
\right|_{\varepsilon=0}
=
-
\int_{(y_1,\max(t_1,y_1)]}
W_{1}(d\Lambda_1)(t_1,y_1,y_2)\,
h(u,y_2)\,
d\Lambda_1(u\mid y_2).
\]

Therefore,
\begin{multline*}
\left.
\frac{d}{d\varepsilon}
\Upsilon_1(\Lambda_{1,\varepsilon};t_1,t_2)
\right|_{\varepsilon=0}\\
=
-
\int_0^\infty
\int_{t_2}^\infty
\int_{(y_1,\max(t_1,y_1)]}
W_{1}(d\Lambda_1)(t_1,y_1,y_2)\,
h(u,y_2)\,
d\Lambda_1(u\mid y_2)\,
P_{01}(dy_1,dy_2).
\end{multline*}

Define
\[
K_t(u,y_1,y_2)
=
I(y_2> t_2)\,
I\!\left\{y_1<u\le \max(t_1,y_1)\right\}
W_{1}(d\Lambda_1)(t_1,y_1,y_2).
\]

Let $\left.\frac{d}{d\varepsilon}
\Upsilon_1(\Lambda_{1,\varepsilon};t_1,t_2)
\right|_{\varepsilon=0} \equiv \dot{\Upsilon}_{1,t}(h)$. Then the pathwise derivative can be written as
\begin{align*}
    \dot{\Upsilon}_{1,t}(h)
&=
-
\int
K_t(u,y_1,y_2)\,
h(u,y_2)\,
d\Lambda_1(u\mid y_2)\,
P_{01}(dy_1,dy_2)\\
&=-\int K_t(u,y_1,y_2)\,
h(u,y_2) P_{01}(dy_1\mid y_2)\,
d\Lambda_1(u\mid y_2) P_{01,Y_2}(dy_2),
\end{align*}
where $P_{01}(dy_1\mid y_2)
=
P(Y_1\in dy_1\mid Y_2=y_2,\delta_1=0,\delta_2=1)$, $P_{01,Y_2}(dy_2)= P\{Y_2\in dy_2,\delta_1=0,\delta_2=1\}$ such that $P_{01}(dy_1\mid y_2)P_{01,Y_2}(dy_2)
= P_{01}(dy_1,dy_2)$.

To identify the efficient influence function  component, we equate the pathwise derivative with the inner product against the hazard score. Under the multiplicative hazard submodel
$d\Lambda_{1,\varepsilon}(u\mid y_2)
=
e^{\varepsilon h(u,y_2)}
\,d\Lambda_1(u\mid y_2),$
the observed-data score is
\[
A_1(h)(O)
=
\delta_2
\int h(u,Y_2)
\Bigl\{
dN_1(u)
-
I(Y_1\ge u)\,d\Lambda_1(u\mid Y_2)
\Bigr\}.
\]

Therefore, the $\Lambda_1$-component of the efficient influence function is the function
$D^*_{\Upsilon_1,t}$ satisfying
\begin{align} \label{eq:pathderv}
E\!\left\{
D^*_{\Upsilon_1,t}(O)\,
A_1(h)(O)
\right\}
=
\dot{\Upsilon}_{1,t}(h)
\end{align}
for every score direction $h$. Now guess that the efficient influence function component has the same martingale form:
\[
D^*_{\Upsilon_1,t}(O)
=
\delta_2
\int H_t(u,Y_2)\,dM_1(u\mid Y_2).
\]

Then
\begin{align*}
    E\!\left\{
D^*_{\Upsilon_1,t}(O)A_1(h)(O)
\right\}
&=
E\left[
\delta_2
\int
H_t(u,Y_2)h(u,Y_2)
I(Y_1\ge u)\,
d\Lambda_1(u\mid Y_2)
\right]\\
&=\int
H_t(u,y_2)h(u,y_2)
R_1(u\mid y_2)\,
d\Lambda_1(u\mid y_2)\,
P(dy_2,\delta_2=1),
\end{align*}
where
$R_1(u\mid y_2)
=
P(Y_1\ge u\mid Y_2=y_2,\delta_2=1)$. Define
\[
a_t(u,y_2)
=
\int
K_t(u,y_1,y_2)\,
P_{01}(dy_1\mid y_2)
\frac{P(dy_2,\delta_1=0,\delta_2=1)}{P(dy_2,\delta_2=1)}.
\]
 Then
\[
\dot{\Upsilon}_{1,t}(h)
=
-
\int
a_t(u,y_2)h(u,y_2)\,
d\Lambda_1(u\mid y_2)\,
P(dy_2,\delta_2=1).
\]

The equality (\ref{eq:pathderv}) is satisfied for every direction \(h\), when
\[
H_t(u,y_2)R_1(u\mid y_2)
=
-a_t(u,y_2).
\]

Therefore,
\[
H_t(u,y_2)
=
-\frac{a_t(u,y_2)}{R_1(u\mid y_2)}.
\]

Thus,
\[
D^*_{\Upsilon_1,t}(O)
=
-\delta_2
\int
\frac{a_t(u,Y_2)}
{R_1(u\mid Y_2)}
\,dM_1(u\mid Y_2).
\]

This is the desired representer.

\textbf{The second order remainder terms.} Let \(\Lambda_{1n}\) and \(\Lambda_{2n}\) be HAL estimators of
\(\Lambda_1\) and \(\Lambda_2\), and let \(\Upsilon_{1n}\) and
\(\Upsilon_{2n}\) be the plug-in estimators obtained by replacing only
\(\Lambda_1\) and \(\Lambda_2\) by \(\Lambda_{1n}\) and \(\Lambda_{2n}\),
respectively, while \(P_{01}\) and \(P_{10}\) are treated as fixed in (\ref{eq:Ups1}) and (\ref{eq:Ups2}). Define
\[
D^*_{\Upsilon_{1n},R_{1n},t}(O)
=
-\delta_2
\int
\frac{a_{1n,t}(u,Y_2)}{R_{1n}(u\mid Y_2)}
\,dM_{1n}(u\mid Y_2),
\]
where
$dM_{1n}(u\mid Y_2)
=
dN_1(u)-I(Y_1\ge u)\,d\Lambda_{1n}(u\mid Y_2).$ Our goal is to show that the plug-in highly adaptive lasso estimator satisfies:
\begin{align*}
    \Upsilon_{1n}(t)-\Upsilon_1(t)
&=
-P_0D^*_{\Upsilon_{1n},R_{1n},t}
+
\operatorname{Rem}_{1n}(t),\\
&=(P_n-P_0)D^*_{\Upsilon_{1n},R_{1n},t}-P_nD^*_{\Upsilon_{1n},R_{1n},t}
+
\operatorname{Rem}_{1n}(t)\\
&=(P_n-P_0)D^*_{\Upsilon_{1},R_{1},t}-P_nD^*_{\Upsilon_{1n},R_{1n},t}+(P_n-P_0)(D^*_{\Upsilon_{1n},R_{1n},t}-D^*_{\Upsilon_{1},R_{1},t})
+
\operatorname{Rem}_{1n}(t)\\
&=(P_n-P_0)D^*_{\Upsilon_{1},R_{1},t}-P_nD^*_{\Upsilon_{1n},R_{1n},t}+\operatorname{Rem}_{2n}(t)
+
\operatorname{Rem}_{1n}(t),
\end{align*}
where $\operatorname{Rem}_{1n}(t)$ is a second-order remainder term and $\operatorname{Rem}_{2n}(t)$ an empirical-process term; we show below that both are $o_p(n^{-1/2})$ uniformly in $t$. 

\bigskip

\textbf{Rem$_{1n}(t)$:} For \(y_1<t_1\), Duhamel’s identity gives
\[
\begin{aligned}
&W_{1n}(t_1,y_1,y_2)-W_1(t_1,y_1,y_2)\\
&\qquad=
-\int_{(y_1,t_1]}
W_{1n}(u-,y_1,y_2)\,W_1(t_1,u,y_2)\,
d\{\Lambda_{1n}-\Lambda_1\}(u\mid y_2).
\end{aligned}
\]
Adding and subtracting \(W_1(u,y_1,y_2)\) in Duhamel’s integrand gives
\[
\begin{aligned}
&W_{1n}(t_1,y_1,y_2)-W_1(t_1,y_1,y_2)\\
&=-\int_{(y_1,t_1]}
W_1(t_1,y_1,y_2)\,
d\{\Lambda_{1n}-\Lambda_1\}(u\mid y_2)\\
&\quad-\int_{(y_1,t_1]}
\bigl\{W_{1n}(u-,y_1,y_2)-W_1(u,y_1,y_2)\bigr\}
W_1(t_1,u,y_2)\,
d\{\Lambda_{1n}-\Lambda_1\}(u\mid y_2).
\end{aligned}
\]Now, keeping \(P_{01}\) fixed,
\[
\Upsilon_{1n}(t)-\Upsilon_1(t)
=
\int I(y_2>t_2)
\bigl\{W_{1n}(t_1,y_1,y_2)-W_1(t_1,y_1,y_2)\bigr\}
P_{01}(dy_1,dy_2).
\]Substituting the preceding identity and interchanging the integrals, using
\[
P_{01}(dy_1,dy_2)
=
P_{01}(dy_1\mid y_2)
\frac{dP_{01,Y_2}}{dP_{Y_2,\delta_2=1}}(y_2)
P(Y_2\in dy_2,\delta_2=1),
\]yields
\[
\begin{aligned}
\Upsilon_{1n}(t)-\Upsilon_1(t)
&=
-\int\!\int_{(0,t_1]}
a_{1,t}(u,y_2)\,
d\{\Lambda_{1n}-\Lambda_1\}(u\mid y_2)\,
P(Y_2\in dy_2,\delta_2=1)
+\operatorname{Rem}_{3n}(t),
\end{aligned}
\]
where 
\[
a_{1,t}(u,y_2)
=
\left[
\int I(y_2>t_2)I(y_1<u\le t_1)
W_1(t_1,y_1,y_2)\,P_{01}(dy_1\mid y_2)
\right]
\frac{dP_{01,Y_2}}{dP_{Y_2,\delta_2=1}}(y_2),
\]and the exact remainder is
\[
\begin{aligned}
\operatorname{Rem}_{3n}(t)
={}&-\int I(y_2>t_2)I(y_1<t_1)
\int_{(y_1,t_1]}
\bigl\{W_{1n}(u-,y_1,y_2)-W_1(u,y_1,y_2)\bigr\}\\
&\qquad\qquad\times W_1(t_1,u,y_2)\,
d\{\Lambda_{1n}-\Lambda_1\}(u\mid y_2)\,
P_{01}(dy_1,dy_2).
\end{aligned}
\]
Assume that
$d\Lambda_1(u\mid y_2)=\lambda_1(u\mid y_2)\,du$
and
$d\Lambda_{1n}(u\mid y_2)=\lambda_{1n}(u\mid y_2)\,du$.
If
\[
\|\lambda_{1n}-\lambda_1\|_{L^2(\mu)}
=o_p(n^{-1/4}),
\]
then, under the stated bounded-time and regularity conditions,
\[
\sup_{t\in\mathcal T}|\operatorname{Rem}_{3n}(t)|
=o_p(n^{-1/2}).
\] Hence, 
\begin{align} \label{eq:Upsilondif}
    \Upsilon_{1n}(t)-\Upsilon_1(t)=
-\int\!\int_{(0,t_1]}
a_{1,t}(u,y_2)\,
d\{\Lambda_{1n}-\Lambda_1\}(u\mid y_2)\,
P(Y_2\in dy_2,\delta_2=1)+o_p(n^{-1/2}).
\end{align}

Using
\[
dM_{1n}(u\mid Y_2)
=
dM_1(u\mid Y_2)
+
I(Y_1\ge u)\,d\{\Lambda_1-\Lambda_{1n}\}(u\mid Y_2),
\]
together with
$E_0\{dM_1(u\mid Y_2)\mid Y_2,\delta_2=1\}=0$
and
$E_0\{I(Y_1\ge u)\mid Y_2=y_2,\delta_2=1\}
=
R_1(u\mid y_2),$
we obtain
\[
\begin{aligned}
P_0D^*_{\Upsilon_{1n},R_{1n},t}
&=
-E_0\left[
\delta_2
\int
\frac{a_{1n,t}(u,Y_2)}{R_{1n}(u\mid Y_2)}
I(Y_1\ge u)
\,d\{\Lambda_1-\Lambda_{1n}\}(u\mid Y_2)
\right]
\\
&=
\int
a_{1n,t}(u,y_2)
\frac{R_1(u\mid y_2)}{R_{1n}(u\mid y_2)}
\,d\{\Lambda_{1n}-\Lambda_1\}(u\mid y_2)
\,P_0(Y_2\in dy_2,\delta_2=1).
\end{aligned}
\]

Consequently, using (\ref{eq:Upsilondif}), the remainder in
\[
\Upsilon_{1n}(t)-\Upsilon_1(t)
=
-P_0D^*_{\Upsilon_{1n},R_{1n},t}
+
\operatorname{Rem}_{1n}(t)
\]
is
\[
\begin{aligned}
\operatorname{Rem}_{1n}(t)
&=
\int
\left\{
a_{1n,t}(u,y_2)
\frac{R_1(u\mid y_2)}{R_{1n}(u\mid y_2)}
-
a_{1,t}(u,y_2)
\right\}
\\
&\hspace{2cm}\times
d\{\Lambda_{1n}-\Lambda_1\}(u\mid y_2)
\,P_0(Y_2\in dy_2,\delta_2=1)+o_p(n^{-1/2})
\\
&=
\int
\left\{
a_{1n,t}(u,y_2)
-
 a_{1,t}(u,y_2)
\right\}
\\
&\hspace{2cm}\times
d\{\Lambda_{1n}-\Lambda_1\}(u\mid y_2)
\,P_0(Y_2\in dy_2,\delta_2=1)
\\
&\quad+
\int
a_{1n,t}(u,y_2)
\frac{R_1(u\mid y_2)-R_{1n}(u\mid y_2)}
     {R_{1n}(u\mid y_2)}
\\
&\hspace{2cm}\times
d\{\Lambda_{1n}-\Lambda_1\}(u\mid y_2)
\,P_0(Y_2\in dy_2,\delta_2=1)+o_p(n^{-1/2}).
\end{aligned}
\]
The first term is the nonlinear hazard remainder, and the
second arises from estimating $R_1$.

Assume that the true and estimated cumulative hazards
are absolutely continuous, with
\[
d\Lambda_1(u\mid y_2)=\lambda_1(u\mid y_2)\,du,
\qquad
d\Lambda_{1n}(u\mid y_2)=\lambda_{1n}(u\mid y_2)\,du.
\]

Suppose that, with probability tending to one,
\[
\inf_{u,y_2}R_{1n}(u\mid y_2)\ge c>0,
\]
and that $\sup_{t\in\mathcal T}\|a_{1n,t}\|_\infty=O_p(1)$ (Assumptions \ref{ass:pos} and \ref{ass:secondorder}).
By the Cauchy--Schwarz inequality,
\[
\begin{aligned}
\sup_{t\in\mathcal T}|\operatorname{Rem}_{1n}(t)|
&\le
\left[
\sup_{t\in\mathcal T}
\left\|
a_{1n,t}-a_{1,t}
\right\|_{L^2(\mu)}
\right.
\\
&\qquad\left.
+
\frac{\sup_{t\in\mathcal T}\|a_{1n,t}\|_\infty}{c}
\|R_{1n}-R_1\|_{L^2(\mu)}
\right]
\|\lambda_{1n}-\lambda_1\|_{L^2(\mu)}.
\end{aligned}
\]
Therefore, sufficient conditions for
$\sup_{t\in\mathcal T}|\operatorname{Rem}_{1n}(t)|
=o_p(n^{-1/2})$ are
\[
\sup_{t\in\mathcal T}
\left\|
a_{1n,t}-a_{1,t}
\right\|_{L^2(\mu)}
\|\lambda_{1n}-\lambda_1\|_{L^2(\mu)}
=
o_p(n^{-1/2})
\]
and
\[
\|R_{1n}-R_1\|_{L^2(\mu)}
\|\lambda_{1n}-\lambda_1\|_{L^2(\mu)}
=
o_p(n^{-1/2}),
\]
where the \(L_2(\mu)\) norm is taken with respect to
$\mu(du,dy_2)=du\,P(Y_2\in dy_2,\delta_2=1).$

\textbf{Rem$_{2n}(t)$:} By definition, we have
\begin{align*}
    \operatorname{Rem}_{2n}(t)=(P_n-P_0)(D^*_{\Upsilon_{1n},t}-D^*_{\Upsilon_{1},t}),
\end{align*}
where
\[
D^*_{\Upsilon_1,t}(O)
=
-\delta_2
\int
\frac{a_t(u,Y_2)}
{R_1(u\mid Y_2)}
\,dM_1(u\mid Y_2),
\]
and $R_1(u\mid y_2)
=
P(Y_1\ge u\mid Y_2=y_2,\delta_2=1)$. Under Assumptions \ref{assump:cadlag} and \ref{ass:pos}, we have
\[
\sup_{t\in[0,\tau]^2}\|D^*_{\Upsilon_{1n},t}-D^*_{\Upsilon_1,t}\|_{L^2(P_0)}=o_p(1).
\]
Since this class is $P_0$-Donsker \yl{(Lemma \ref{lem:donsker})}, stochastic equicontinuity of the empirical
process implies
\[
\sup_t
\left| \operatorname{Rem}_{2n}(t)\right|=o_p(n^{-1/2}).
\]

Moreover, under the score condition of Theorem \ref{th:w1w2}(b), namely $\sup_{t\in[0,\tau]^2}
\left| P_n D^*_{\Upsilon_{j n},t} \right| = o_p(n^{-1/2}),$ uniformly over $t\in[0,\tau]^2$,
\[
n^{1/2}
\left\{
\Upsilon_{j n}(t)
-
\Upsilon_j(d\Lambda_j,P_0;t)
\right\}
=
\mathbb G_n D^*_{\Upsilon_j,t}
+
o_p(1),
\qquad j=1,2.
\]
Consequently,
\[
n^{1/2}
\left\{
\Upsilon_{j n}
-
\Upsilon_j(d\Lambda_j,P_0)
\right\}
\rightsquigarrow
\mathbb G D^*_{\Upsilon_j}
\quad
\text{in } \ell^\infty([0,\tau]^2),
\qquad j=1,2.
\]

\subsection{Proof of Theorem \ref{th:consweak}}
\runinhead{Preliminaries and required tools}
Define the survival functions on the half-lines corresponding to the singly censored observations as 
\begin{align}
    W_{1}(t_1,y_1,y_2) &= P(T_1>t_1 \mid T_1>y_1, T_2=y_2)\\
    W_{2}(t_2,y_1,y_2) &= P(T_2>t_2 \mid T_2>y_2, T_1=y_1).    
\end{align}
Then, the self-consistency equation for the bivariate survival function can be written as
\begin{align*}
    S(t) = \int_{t_1} \int _{t_2} dP_{11}(y_1,y_2)
    &+\int_{0} \int _{t_2} W_{1}(t_1,y_1,y_2) dP_{01}(y_1,y_2) \\
    &+\int_{t_1} \int _{0} W_{2}(t_2,y_1,y_2) dP_{10}(y_1,y_2)\\
    &+\int_{0} \int _{0} \frac{S(t_1 \vee y_1,t_2 \vee y_2)}{S(y_1,y_2)} dP_{00}(y_1,y_2).
\end{align*}
Let $\Psi(t)=\int_{t_1} \int _{t_2} dP_{11}(y_1,y_2)+\int_{0} \int _{t_2} W_{1}(t_1,y_1,y_2) dP_{01}(y_1,y_2) +\int_{t_1} \int _{0} W_{2}(t_2,y_1,y_2) dP_{10}(y_1,y_2)$ denote the part of the self-consistency equation that does not involve the bivariate survival function. We can then define $S$ as a solution of $U(S,\Psi)=0$, where
\begin{align*}
    U(S,\Psi) = \Psi(t)+\int_{0} \int _{0} \frac{S(t_1 \vee y_1,t_2 \vee y_2)}{S(y_1,y_2)} dP_{00}(y_1,y_2) - S(t).
\end{align*}
Let $W_{1n}(t_1,y_1,y_2)$ and $W_{2n}(t_2,y_1,y_2)$ denote the highly adaptive lasso estimates of $W_{1}(t_1,y_1,y_2)$ and $W_{2}(t_2,y_1,y_2)$. Also let $P_{11n}$, $dP_{01n}$ and $dP_{10n}$ denote the empirical distributions. We define an estimator $S_n$ as a solution to
\begin{align*}
    S_n(t) &= \Psi_n(t)
+\int_{0} \int _{0} \frac{S_n(t_1 \vee y_1,t_2 \vee y_2)}{S_n(y_1,y_2)} dP_{00n}(y_1,y_2)\\
&=\tilde \Psi_n(t)
+\int_{0} \int _{0} \frac{S_n(t_1 \vee y_1,t_2 \vee y_2)}{S_n(y_1,y_2)} dP_{00}(y_1,y_2),
\end{align*}
where $\tilde \Psi_n(t) =  \Psi_n(t)+\int_{0} \int _{0} \frac{S_n(t_1 \vee y_1,t_2 \vee y_2)}{S_n(y_1,y_2)} d(P_{00n}-P_{00})(y_1,y_2)$.  Accordingly, we can then define $S_n$ as a solution of $U(S_n,\tilde\Psi_n)=0$.   This representation enables us to use the implicit function theorem for Banach spaces (Hildebrandt and Graves, 1927, Flett, 1980, p. 205) to study the asymptotic behaviour of $S_n$. 

\runinhead{Weak convergence of $\sqrt n (\Psi_n-\Psi)$}
Define the signed empirical subdistribution measures
\[
G_{ab}^n
=
n^{1/2}(P_{ab,n}-P_{ab}),
\qquad
(a,b)\in\{0,1\}^2.
\]

We can represent $n^{1/2} (\Psi_n-\Psi)$ as
\begin{align}
    n^{1/2} \{\Psi_n(t)-\Psi(t)\} =& \nonumber\\
    & G_{11}^n\bigl([t_1,\infty)\times[t_2,\infty)\bigr) \label{1}\\
    &+\int_{0}^\infty \int _{t_2}^\infty W_{1}(t_1,y_1,y_2) dG^n_{01}(y_1,y_2) \label{2}\\
    &+\int_{t_1}^\infty \int _{0}^\infty W_{2}(t_2,y_1,y_2) dG^n_{10}(y_1,y_2)\label{3}\\
    &+n^{1/2}\int_{0}^\infty \int _{t_2}^\infty (W_{1n}-W_{1})(t_1,y_1,y_2) dP_{01}(y_1,y_2) \label{4}\\
    &+n^{1/2}\int_{t_1}^\infty \int _{0}^\infty ( W_{2n}-W_{2})(t_2,y_1,y_2) dP_{10}(y_1,y_2) \label{5}\\
    &+\int_{0}^\infty \int _{t_2}^\infty (W_{1n}-W_{1})(t_1,y_1,y_2) dG^n_{01}(y_1,y_2)\label{7}\\
    &+\int_{t_1}^\infty \int _{0}^\infty ( W_{2n}-W_{2})(t_2,y_1,y_2) dG^n_{10}(y_1,y_2). \label{8}
\end{align}

Handling stochastic integrals with respect to \(dG_{01}\) is challenging because \(G_{01}=n^{1/2}(P_{01n}-P_{01})\) is an empirical-process measure whose total variation norm is unbounded. In particular, \(\|G_{01}\|_v=O_p( n^{1/2})\), so direct bounds based on total variation are not useful. We therefore use integration by parts to transfer the integration from \(dG_{01}\) to the finite-sectional-variation functions \(W_1\) and \(W_2\) (Assumption \ref{assump:cadlag}). This allows the resulting terms to be controlled through rectangle increments of the empirical process rather than through the total variation norm of \(G_{01}\).

\textbf{ Terms (\ref{2}) and (\ref{3}): }Applying Lemma \ref{lem:ibp} gives
\[
\begin{aligned}
\int_0^\infty \int_{t_2}^\infty
W_1(t_1,y_1,y_2)\,G^n_{01}(dy_1,dy_2)
&=
\int_0^\infty \int_{t_2}^{\infty}
G^n_{01}\big([y_1,\infty)\times[y_2,\infty]\big)\,
W_1(t_1,dy_1,dy_2)
\\
&\quad
+
\int_0^\infty
G^n_{01}\big([y_1,\infty)\times(t_2,\infty]\big)\,
W_1(t_1,dy_1,t_2)
\\
&\quad
+
\int_{t_2}^\infty
G^n_{01}\big((0,\infty)\times[y_2,\infty]\big)\,
W_1(t_1,0,dy_2)
\\
&\quad
+
W_1(t_1,0,t_2)\,
G^n_{01}\big((0,\infty)\times(t_2,\infty]\big).
\end{aligned}
\]
The symbol $\times$ means Cartesian product; for example, \([y_1,\infty)\times[y_2,\infty]
=
\{(u,v):u\ge y_1,\ v\ge y_2\}\).  Let \(\mathcal L_1\) denote the linear map defined by the right-hand side of the integration-by-parts representation. For any signed set function \(G\),
\[
    \|\mathcal L_1(G)\|_\infty
    \le
    C \|G\|_\infty
    \sup_{t_1}\|W_1(t_1,\cdot,\cdot)\|_v^* .
\]
Since \(\sup_{t_1}\|W_1(t_1,\cdot,\cdot)\|_v^*<\infty\), \(\mathcal L_1\) is a bounded linear operator. Therefore, if
\(G^n_{01}\rightsquigarrow \mathbb G_{01}\) in \(\ell^\infty([0,\infty]^2)\), then
\[
    \mathcal L_1(G^n_{01})
    \rightsquigarrow
    \mathcal L_1(\mathbb G_{01})
\]
by the continuous mapping theorem. The same argument, with the coordinates interchanged, defines a bounded linear operator \(\mathcal L_2\) such that the term (\ref{3}) equals \(\mathcal L_2(G_{10}^n)\). Hence, each of the terms (\ref{2}) and (\ref{3}) converge weakly to a Gaussian process.  Now we will show that they jointly converge to a Gaussian process as well. 

Let $\mathcal R$ denote the collection of rectangles appearing in the
preceding integration-by-parts representations. Because the two
subdistribution processes are generated by the same empirical process,
and because the corresponding finite union of rectangle-indicator
classes is $P_0$-Donsker,
\[
(G_{01}^n,G_{10}^n)
\rightsquigarrow
(\mathbb G_{01},\mathbb G_{10})
\]
jointly in
$\ell^\infty(\mathcal R)\times\ell^\infty(\mathcal R)$.
The two limiting processes need not be independent.

Let $\mathcal L_1$ and $\mathcal L_2$ denote the bounded linear maps
defined by the integration-by-parts representations for terms
(\ref{2}) and (\ref{3}), respectively. The product map
\[
(G_1,G_2)\longmapsto
\{\mathcal L_1(G_1),\mathcal L_2(G_2)\}
\]
is continuous. Therefore, by the continuous mapping theorem,
\[
\{\mathcal L_1(G_{01}^n),\mathcal L_2(G_{10}^n)\}
\rightsquigarrow
\{\mathcal L_1(\mathbb G_{01}),
  \mathcal L_2(\mathbb G_{10})\}
\]
jointly in
$\ell^\infty(\mathcal T)\times\ell^\infty(\mathcal T)$.
The limiting vector is jointly Gaussian because it is a bounded
linear transformation of the common limiting empirical process. Therefore
\[\mathcal L_1(G_{01}^n)+\mathcal L_2(G_{10}^n)
\rightsquigarrow
\mathcal L_1(\mathbb G_{01})
+\mathcal L_2(\mathbb G_{10}).\]

\textbf{ Terms (\ref{4}) and (\ref{5}): }
Following Theorem \ref{th:w1w2},  the term
\begin{align*}
    \mathcal{W}_{1n}(t_1,t_2)
    =
    n^{1/2}
    \int_0^\infty \int_{t_2}^\infty
    \{W_{1n}-W_1\}(t_1,y_1,y_2)\,
    P_{01}(dy_1,dy_2).\\
    \mathcal{W}_{2n}(t_1,t_2)
    =
    n^{1/2}
    \int_{t_1}^\infty \int_0^{\infty}
    \{W_{2n}-W_2\}(t_2,y_1,y_2)\,
    P_{10}(dy_1,dy_2),
\end{align*}
    converge to Gaussian processes plus  asymptotically  negligible terms.

\textbf{ Terms (\ref{7}) and (\ref{8}): } 

Let
    $G^n_{01}=n^{1/2}(P_{01n}-P_{01}).$
We use an integration-by-parts and Helly--Bray argument to show that
    $\int (W_{1n}-W_1)\,dG^n_{01}=o_p(1).$

Assume that
\[
    \|W_{1n}-W_1\|_\infty=o_p(1),
    \qquad
    \|W_{1n}\|_v^*=O_p(1),
    \qquad
    \|W_1\|_v^*<\infty.
\]
Then
    $\|W_{1n}-W_1\|_v^*
    \le
    \|W_{1n}\|_v^*+\|W_1\|_v^*
    =
    O_p(1).$
Thus \(W_{1n}-W_1\) converges uniformly to zero while having uniformly bounded
sectional variation. Importantly, since \(G_{01}^n\rightsquigarrow G_{01}\) and \(W_{1n}-W_1=o_P(1)\) uniformly, Slutsky’s theorem gives
\[
(G_{01}^n,W_{1n}-W_1)\rightsquigarrow(G_{01},0).
\]By the Skorohod almost-sure representation theorem, we may work with versions on a common probability space, having the same laws, such that
\[
\|G_{01}^n-G_{01}\|_\infty\to0,
\qquad
\|W_{1n}-W_1\|_\infty\to0
\]almost surely. This convergence result is the key to showing the asymptotic behavior of terms (\ref{7}) and (\ref{8}) as stated below. 

By the bivariate integration-by-parts formula,
\[
    \int (W_{1n}-W_1)\,dG^n_{01}
\]
can be written as a finite sum of terms in which \(G^n_{01}\), evaluated on rectangles, is integrated with
respect to the signed measure induced by \(W_{1n}-W_1\), together with boundary
terms. Hence it suffices to show that each such term is \(o_p(1)\). Specifically, 
\begin{align*}
\MoveEqLeft
\int_{0}^{\infty}\int_{t_2}^{\infty}
\{W_{1n}-W_1\}(t_1,y_1,y_2)\,G_{01}^{n}(dy_1,dy_2)\\
&=
\int_{0}^{\infty}\int_{t_2}^{\infty}
G_{01}^{n}\bigl([y_1,\infty)\times[y_2,\infty]\bigr)
\{W_{1n}-W_1\}(t_1,dy_1,dy_2)
\\
&\quad+
\int_{0}^{\infty}
G_{01}^{n}\bigl([y_1,\infty)\times(t_2,\infty]\bigr)
\{W_{1n}-W_1\}(t_1,dy_1,t_2)
\\
&\quad+
\int_{t_2}^{\infty}
G_{01}^{n}\bigl((0,\infty)\times[y_2,\infty]\bigr)
\{W_{1n}-W_1\}(t_1,0,dy_2)
\\
&\quad+
\{W_{1n}-W_1\}(t_1,0,t_2)\,
G_{01}^{n}\bigl((0,\infty)\times(t_2,\infty]\bigr).
\end{align*}

By tightness of \(G_{01}^n\), every subsequence has a further subsequence along
which the integration-by-parts representation converges in the Helly--Bray sense.
Equivalently, along such a subsequence, we may write schematically
\[
    \int G^n_{01}\,d(W_{1n}-W_1)
    =
    \int (G^n_{01}-G_{01})\,d(W_{1n}-W_1)
    +
    \int G_{01}\,d(W_{1n}-W_1),
\]
where \(G_{01}\) is a tight Gaussian limit.

The first term is controlled by
\[
\left\|
\int (G^n_{01}-G_{01})\,d(W_{1n}-W_1)
\right\|_\infty
\le
C\|G^n_{01}-G_{01}\|_\infty
\|W_{1n}-W_1\|_v^*
=
o_p(1).
\]
The second term is \(o_p(1)\) by Helly--Bray. Specifically, by Lemma \ref{lemm:hb2}, for an approximation $G_{01,m}$ with $\|G_{01,m}\|_v^*\le M(m)$,
\[
\left\|
\int G_{01}\,d(W_{1n}-W_1)
\right\|_\infty
\le
\|G_{01}-G_{01,m}\|_\infty
\|W_{1n}-W_1\|_v^*
+
C_{\mathcal T}\|W_{1n}-W_1\|_\infty M(m).
\]
Because $\|W_{1n}-W_1\|_v^*=O_p(1)$ and $
\|W_{1n}-W_1\|_\infty=o_p(1)$,
for fixed \(m\) we have
$C_{\mathcal T}\|W_{1n}-W_1\|_\infty M(m)=o_p(1).$
Then choose \(m\) large enough so that \(\|G_{01}-G_{01,m}\|_\infty\) is small. More formally, choose \(m=m_n\to\infty\) slowly enough so that
\[
\|G_{01}-G_{01,m_n}\|_\infty
\|W_{1n}-W_1\|_v^*
=o_p(1),
\]
and
$\|W_{1n}-W_1\|_\infty M(m_n)=o_p(1).$
Therefore,
\[
\left\|
\int G_{01}\,d(W_{1n}-W_1)
\right\|_\infty
=o_p(1).
\]

\ae {Why is it reasonable to assume that there is a rate for $m_n$ that satisfies the conditions needed?}

\runinhead{Consistency of $\tilde\Psi_n$}\label{sec:constildepsi}
Let
\[
\mathcal S_n
=
\left\{
s:\ s\text{ is a bivariate survival function satisfying }
s(t)=\Psi_n(t)+\int\frac{s(t\vee y)}{s(y)}\,dP_{00,n}(y)
\right\}.
\]

For each \(s\in\mathcal S_n\), define
\[
\tilde\Psi_{n,s}(t)
=
\Psi_n(t)
+
\int_0^{\tau_1}\int_0^{\tau_2}
\frac{s(t_1\vee y_1,t_2\vee y_2)}{s(y_1,y_2)}
\,d(P^n_{00}-P_{00})(y_1,y_2).
\]
Let $\bar P_{11}$ denote the upper-tail subdistribution and
\[
\bar P_{11,n}(t)
=\frac1n\sum_{i=1}^n
I(Y_{1i}\ge t_1,Y_{2i}\ge t_2,\delta_{1i}=\delta_{2i}=1),
\]
its empirical estimator.  Hence
\[
\begin{aligned}
\{\tilde\Psi_{n,s}(t)-\Psi(t)\}
&=
\{\Psi_n(t)-\Psi(t)\} \\
&\quad+
\int_0^{\tau_1}\int_0^{\tau_2}
\frac{s(t_1\vee y_1,t_2\vee y_2)}{s(y_1,y_2)}
\,d(P^n_{00}-P_{00})(y_1,y_2).
\end{aligned}
\]
Since every survival-function solution \(s\) satisfies
    $s(t)\ge \bar {P}_{11,n}(t)$, and since \(\bar {P}_{11,n}\) converges uniformly to \(\bar {P}_{11}\) with
    $\inf_{t\in[0,\tau]}\bar {P}_{11}(t)>0,$ 
there exist \(\epsilon>0\) and \(n_0\) such that, for all \(n\ge n_0\),
    $\inf_{t\in[0,\tau]} s(t)\ge \epsilon$. Moreover, on functions bounded away from zero, taking reciprocals preserves bounded sectional variation. Thus,
\[
\left\|\frac{1}{s}\right\|_v^*
\le C\bigl(c,\|s\|_v^*\bigr).
\]
Therefore, with probability tending to one 
\[
\sup_{s\in\mathcal S_n}\sup_{t}\left\|\frac{s(t_1\vee y_1,t_2\vee y_2)}{s(y_1,y_2)}\right\|_v^*<\infty.
\]
Integration by parts therefore gives
\[
\sup_t
\left|
\int \frac{s(t_1\vee y_1,t_2\vee y_2)}{s(y_1,y_2)}\,d(P_{00,n}-P_{00})
\right|
\leq
C
\sup_t\left\|\frac{s(t_1\vee y_1,t_2\vee y_2)}{s(y_1,y_2)}\right\|_v^*
\|P_{00,n}-P_{00}\|_\infty.
\]The right-hand side converges to zero by Glivenko–Cantelli. Hence,
\[
\sup_{s\in\mathcal S_n}\|\widetilde\Psi_{n,s}-\Psi\|_\infty
\leq
\|\Psi_n-\Psi\|_\infty+o_P(1)
\longrightarrow 0.
\]

\runinhead{Consistency of $S_n(t_1,t_2)$}\label{sec:conssn}
We show that every measurable selection of a proper
survival-function root of the empirical modified
self-consistency equation is uniformly consistent for $S_0$.
Recall, that each solution is defined as
\[
S_n(t)=\tilde \Psi_n(t)+\int\frac{S_n(t\vee y)}{S_n(y)}\,dP_{00}(y),
\]
and the population survival function \(S_0\) satisfies
\[
S_0(t)=\Psi_0(t)+\int\frac{S_0(t\vee y)}{S_0(y)}\,dP_{00}(y).
\]
Subtracting the latter equation from the former gives
\[
\begin{aligned}
(S_n-S_0)(t)&=(\tilde \Psi_n-\Psi_0)(t)+\int\left\{\frac{S_n(t\vee y)}{S_n(y)}-\frac{S_0(t\vee y)}{S_0(y)}\right\}
\,dP_{00}(y) \\
&=\{\tilde \Psi_n-\Psi_0\}(t)+\int\frac{(S_n-S_0)(t\vee y)}{S_0(y)}\,dP_{00}(y) \\
&\qquad
-
\int(S_n-S_0)(y)\frac{S_n(t\vee y)}{S_n(y)S_0(y)}\,dP_{00}(y).
\end{aligned}
\]
Define the  operator $A_{S_n}$ as
\[
\begin{aligned}
A_{S_n}h(t)
&:=
\int
\frac{h(t\vee y)}{S_0(y)}
\,dP_{00}(y) -\int h(y)\frac{S_n(t\vee y)}{S_n(y)S_0(y)}\,dP_{00}(y).
\end{aligned}
\]
Then
\[
(S_n-S_0)(t)
=
\{\tilde\Psi_n-\Psi_0\}(t)
+
A_{S_n}(S_n-S_0)(t),
\]
or, equivalently,
\begin{align} \label{eq:opteq}
    \bigl(I-A_{S_n}\bigr)(S_n-S_0)
=
\tilde\Psi_n-\Psi_0.
\end{align}

By Assumption~\ref{ass:stability}, on the event that
$\varnothing\ne\mathcal S_n\subseteq\mathcal S$,
equation~\eqref{eq:opteq} implies, for every
$S_n\in\mathcal S_n$,
\[
\|S_n-S_0\|_\infty
\le
C\|\widetilde\Psi_{n,S_n}-\Psi_0\|_\infty.
\]
Consequently,
\[
\sup_{S_n\in\mathcal S_n}\|S_n-S_0\|_\infty
\le
C\sup_{s\in\mathcal S_n}
\|\widetilde\Psi_{n,s}-\Psi_0\|_\infty.
\]
The right-hand side is $o_p(1)$ by the uniform
consistency of $\tilde\Psi_{n,s}$ established in the preceding paragraph.
Since the event
$\varnothing\ne\mathcal S_n\subseteq\mathcal S$
has probability tending to one, every measurable
selection of an empirical proper survival-function
root is uniformly consistent for $S_0$.

\runinhead{Weak convergence of $\sqrt n (\tilde\Psi_n-\Psi)$}\label{sec:weakconvtildepsi} By definition,
\[
\tilde\Psi_n(t)
=
\Psi_n(t)
+
\int_0^{\tau_1}\int_0^{\tau_2}
\frac{S_n(t_1\vee y_1,t_2\vee y_2)}{S_n(y_1,y_2)}
\,d(P^n_{00}-P_{00})(y_1,y_2).
\]
Hence
\[
\begin{aligned}
n^{1/2}\{\tilde\Psi_n(t)-\Psi(t)\}
&=
n^{1/2}\{\Psi_n(t)-\Psi(t)\} \\
&\quad+
n^{1/2}
\int_0^{\tau_1}\int_0^{\tau_2}
\frac{S_n(t_1\vee y_1,t_2\vee y_2)}{S_n(y_1,y_2)}
\,d(P^n_{00}-P_{00})(y_1,y_2).
\end{aligned}
\]
Add and subtract the same term with \(S_n\) replaced by \(S\):
\[
\begin{aligned}
&n^{1/2}
\int_0^{\tau_1}\int_0^{\tau_2}
\frac{S_n(t_1\vee y_1,t_2\vee y_2)}{S_n(y_1,y_2)}
\,d(P^n_{00}-P_{00})(y_1,y_2) \\
&=
n^{1/2}
\int_0^{\tau_1}\int_0^{\tau_2}
\frac{S(t_1\vee y_1,t_2\vee y_2)}{S(y_1,y_2)}
\,d(P^n_{00}-P_{00})(y_1,y_2) \\
&\quad+
n^{1/2}
\int_0^{\tau_1}\int_0^{\tau_2}
\left\{
\frac{S_n(t_1\vee y_1,t_2\vee y_2)}{S_n(y_1,y_2)}
-
\frac{S(t_1\vee y_1,t_2\vee y_2)}{S(y_1,y_2)}
\right\}
\,d(P^n_{00}-P_{00})(y_1,y_2).
\end{aligned}
\]
The second term on the right-hand side is \(o_p(1)\), uniformly in
\(t=(t_1,t_2)\). The estimator \(S_n\) is uniformly consistent (as shown above under \emph{Consistency of $S_n(t_1,t_2)$}), \(S_n\) and \(S\) are
bounded away from zero with probability tending to one, and the functions
\[
(y_1,y_2)\mapsto
\frac{S_n(t_1\vee y_1,t_2\vee y_2)}{S_n(y_1,y_2)}
\]
have uniformly bounded sectional variation. Therefore, by the same
integration-by-parts argument and Helly–Bray results used to  study the terms (\ref{7}) and (\ref{8}),
\[
\sup_{t\in\mathcal T}
\left|
n^{1/2}
\int_0^{\tau_1}\int_0^{\tau_2}
\left\{
\frac{S_n(t_1\vee y_1,t_2\vee y_2)}{S_n(y_1,y_2)}
-
\frac{S(t_1\vee y_1,t_2\vee y_2)}{S(y_1,y_2)}
\right\}
\,d(P^n_{00}-P_{00})(y_1,y_2)
\right|
=o_p(1).
\]
Consequently,

\begin{align}
n^{1/2}\{\tilde\Psi_n(t)-\Psi(t)\}
&= \nonumber\\
&\quad n^{1/2}\{\Psi_n(t)-\Psi(t)\} \label{eq:psiterm}\\
&\quad+
n^{1/2}
\int_0^{\tau_1}\int_0^{\tau_2}
\frac{S(t_1\vee y_1,t_2\vee y_2)}{S(y_1,y_2)}
\,d(P^n_{00}-P_{00})(y_1,y_2) \label{eq:p00term} \\
&\quad+o_p(1) \label{eq:neglterm},
\end{align}
uniformly in \(t\in\mathcal T\). Similar to terms (\ref{2}) and (\ref{3}), the term (\ref{eq:p00term}) converges weakly
as an element of \(\ell^\infty(\mathcal T)\).\\

Now we must show that the terms (\ref{eq:psiterm}) and (\ref{eq:p00term}) jointly converge as well. First define 
\[
q_t(y_1,y_2)
=
\frac{S(t_1\vee y_1,t_2\vee y_2)}
     {S(y_1,y_2)}.
\]Let \(\mathcal R_{00}\) be the collection of rectangles appearing in the integration-by-parts formula, and define
$\mathcal L_{00}:\ell^\infty(\mathcal R_{00})
\longrightarrow \ell^\infty(\mathcal T)$ 
as follows
\[
\begin{aligned}
\{\mathcal L_{00}(g)\}(t)
={}&
\int_0^{\tau_1}\int_0^{\tau_2}
g\bigl([y_1,\tau_1]\times[y_2,\tau_2]\bigr)
\,q_t(dy_1,dy_2)
\\
&+
\int_0^{\tau_1}
g\bigl([y_1,\tau_1]\times(0,\tau_2]\bigr)
\,q_t(dy_1,0)
\\
&+
\int_0^{\tau_2}
g\bigl((0,\tau_1]\times[y_2,\tau_2]\bigr)
\,q_t(0,dy_2)
\\
&+
q_t(0,0)\,
g\bigl((0,\tau_1]\times(0,\tau_2]\bigr).
\end{aligned}
\]By the integration-by-parts formula,
\[
\{\mathcal L_{00}(G_{00}^n)\}(t)
=
\int_0^{\tau_1}\int_0^{\tau_2}
q_t(y_1,y_2)\,dG_{00}^n(y_1,y_2),
\]so \(\mathcal L_{00}(G_{00}^n)\) is exactly term (\ref{eq:p00term}).
Furthermore,
\[
\|\mathcal L_{00}(g)\|_\infty
\leq
C\|g\|_{\mathcal R_{00}}
\sup_{t\in\mathcal T}\|q_t\|_v^*,
\]where $\|g\|_{\mathcal R_{00}}
=
\sup_{R\in\mathcal R_{00}}|g(R)|.$
Because the previously established ratio-variation bound gives
\[
\sup_{t\in\mathcal T}\|q_t\|_v^*<\infty,
\]\(\mathcal L_{00}\) is a bounded linear map. Therefore,
\[
G_{00}^n\rightsquigarrow G_{00}
\quad\Longrightarrow\quad
\mathcal L_{00}(G_{00}^n)
\rightsquigarrow
\mathcal L_{00}(G_{00})
\]by the continuous mapping theorem. 

To establish joint convergence, observe that all components are generated by the
same empirical process $\mathbb{G}_n$ of the observed data. For $r,s\in\{0,1\}$, let
\[
\mathcal{F}_{rs}
=
\left\{
o\mapsto
I(\delta_1=r,\delta_2=s)
I\{(y_1,y_2)\in R\}
:
R\in\mathcal{R}_{rs}
\right\},
\]
where $\mathcal{R}_{rs}$ denotes the collection of rectangles indexing
$G_{rs}^n$, including the rectangles appearing in the relevant
integration-by-parts representations. Each $\mathcal{F}_{rs}$ is a VC class
and hence is $P_0$-Donsker. Moreover, by Lemma \ref{lem:donsker}, 
\[
\mathcal{D}_j
=
\left\{
D_{\Upsilon_j,t}^*
:
t\in\mathcal{T}
\right\},
\qquad j=1,2,
\]
is $P_0$-Donsker. Therefore, the finite union
\[
\mathcal{F}
=
\mathcal{F}_{11}
\cup\mathcal{F}_{01}
\cup\mathcal{F}_{10}
\cup\mathcal{F}_{00}
\cup\mathcal{D}_1
\cup\mathcal{D}_2
\]
is $P_0$-Donsker. Because all six components are restrictions of the same
empirical process $\mathbb{G}_n$ to subclasses of $\mathcal{F}$, it follows
that
\[
\left(
G_{11}^n,
G_{01}^n,
G_{10}^n,
G_{00}^n,
\mathbb{G}_n D_{\Upsilon_1}^*,
\mathbb{G}_n D_{\Upsilon_2}^*
\right)
\rightsquigarrow
\left(
G_{11},
G_{01},
G_{10},
G_{00},
G_{D_{\Upsilon_1}^*},
G_{D_{\Upsilon_2}^*}
\right)
\]
jointly in the corresponding product space. Applying the continuous mapping theorem to
\[
\begin{aligned}
&(g_{11},g_{01},g_{10},g_{00},h_1,h_2)
\longmapsto
g_{11}
+\mathcal L_1(g_{01})
+\mathcal L_2(g_{10})
+\mathcal L_{00}(g_{00})
+h_1+h_2,
\end{aligned}
\]
gives the required joint Gaussian-process limit. Therefore,
$n^{1/2}(\tilde\Psi_n-\Psi)$
converges weakly in \(\ell^\infty(\mathcal T)\).

\runinhead{Weak convergence of $n^{1/2}(S_n-S)$}
The derivative of $U$ with respect to its first argument
at $(S_0,\Psi_0)$ is
\[
\begin{aligned}
\dot U_S(S_0,\Psi_0)[h](t)
&=
\int_{\mathcal Y_{00}}
\left\{
\frac{h(t\vee y)}{S_0(y)}
-
\frac{S_0(t\vee y)h(y)}{S_0^2(y)}
\right\}
\,dP_{00}(y)-h(t)\\
&=Ah(t)-h(t)\\
&=-(I-A)h(t),
\end{aligned}
\]
where $A=A_{S_0}$.
Since $S_0\in\mathcal S$, Assumption~\ref{ass:stability},
applied with $s=S_0$, implies that $I-A$ has a bounded
inverse. Therefore,
\[
\{\dot U_S(S_0,\Psi_0)\}^{-1}
=
-(I-A)^{-1}.
\]

Together with the continuous Fr\'echet differentiability
of $U$ on a neighborhood of $(S_0,\Psi_0)$, this verifies
the hypotheses of the implicit function theorem.
Consequently, there exist neighborhoods $K$ of $\Psi_0$
and $L$ of $S_0$, and a continuously Fr\'echet
differentiable map $\Theta:K\to L$, such that
$\Theta(\Psi_0)=S_0$ and every solution of
$U(s,\psi)=0$ with $(s,\psi)\in L\times K$
satisfies $s=\Theta(\psi)$.

Let $S_n$ be any measurable selection of an empirical
proper survival-function root, and write
$\widetilde\Psi_n=\widetilde\Psi_{n,S_n}$.
By the consistency of $S_n$ established above,
\[
\|S_n-S_0\|_\infty=o_p(1).
\]
Moreover, the previously established weak convergence
of $n^{1/2}(\widetilde\Psi_n-\Psi_0)$ implies
\[
\|\widetilde\Psi_n-\Psi_0\|_\infty=o_p(1).
\]
Thus, with probability tending to one,
$(S_n,\widetilde\Psi_n)\in L\times K$.
Since $U(S_n,\widetilde\Psi_n)=0$, it follows that
\[
S_n=\Theta(\widetilde\Psi_n)
\]
on this event.

Because $\dot U_\Psi(S_0,\Psi_0)=I$, the derivative
of $\Theta$ at $\Psi_0$ is
\[
\dot\Theta_{\Psi_0}
=
-\{\dot U_S(S_0,\Psi_0)\}^{-1}
  \dot U_\Psi(S_0,\Psi_0)
=
(I-A)^{-1}.
\]
The functional delta method therefore gives
\[
n^{1/2}(S_n-S_0)
=
(I-A)^{-1}
\left[n^{1/2}(\widetilde\Psi_n-\Psi_0)\right]
+o_p(1)
\]
in $\ell^\infty(\mathcal T)$.
Writing $\mathbb Z$ for the previously established
tight mean-zero Gaussian limit of
$n^{1/2}(\widetilde\Psi_n-\Psi_0)$, we conclude that
\[
n^{1/2}(S_n-S_0)
\rightsquigarrow
(I-A)^{-1}\mathbb Z
\qquad\text{in }\ell^\infty(\mathcal T).
\]
The limit is a tight mean-zero Gaussian process,
since $(I-A)^{-1}$ is a bounded linear operator.

\subsection{Derivative of the self-consistency operator} \label{sec:dervu}
Recall that
\[
U(S,\Psi)(t)
=
\Psi(t)
+
\int
\frac{S(t\vee y)}{S(y)}
\,dP_{00}(y)
-
S(t).
\]
To calculate the derivative of \(U\) with respect to its first argument, consider
the perturbation
\[
S_{\varepsilon}=S+\varepsilon h.
\]
Then
\[
U(S_{\varepsilon},\Psi)(t)
=
\Psi(t)
+
\int
\frac{S(t\vee y)+\varepsilon h(t\vee y)}
     {S(y)+\varepsilon h(y)}
\,dP_{00}(y)
-
S(t)-\varepsilon h(t).
\]
By the quotient rule,
\[
\begin{aligned}
\left.
\frac{d}{d\varepsilon}
\frac{S(t\vee y)+\varepsilon h(t\vee y)}
     {S(y)+\varepsilon h(y)}
\right|_{\varepsilon=0}
&=
\frac{
h(t\vee y)S(y)-S(t\vee y)h(y)
}{S^2(y)}
\\
&=
\frac{h(t\vee y)}{S(y)}
-
\frac{S(t\vee y)h(y)}{S^2(y)}.
\end{aligned}
\]
Because \(\Psi\) is held fixed when differentiating with respect to \(S\), its
derivative is zero, while the derivative of \(-S_{\varepsilon}(t)\) is
\(-h(t)\). It follows that
\[
d_1 U(S,\Psi)[h](t) \equiv \dot U_S(S,\Psi)[h](t)
=
\int
\left\{
\frac{h(t\vee y)}{S(y)}
-
\frac{S(t\vee y)h(y)}{S^2(y)}
\right\}
\,dP_{00}(y)
-
h(t).
\]
Define the linear operator \(A\) by
\[
(Ah)(t)
=
\int
\left\{
\frac{h(t\vee y)}{S(y)}
-
\frac{S(t\vee y)h(y)}{S^2(y)}
\right\}
\,dP_{00}(y).
\]
Therefore,
\[
\dot U_S(S,\Psi)[h]
=
Ah-h
=
-(I-A)h,
\]
and hence
\[
\dot U_S(S,\Psi)=-(I-A).
\]
The positivity condition \(\inf_y S(y)>0\) ensures that the denominators are
bounded away from zero and that the displayed derivative is well defined. 

\section{Additional simulation studies}\label{sm:sims}

As in Section~\ref{sec:sims} of the main text, percentages and ranges
quoted in this section are computed from unrounded values.

\subsection{Scenarios 3 and 4}

\begin{itemize}
\item {\bf Scenario 3 (heavy--tailed):} Sample \((Z_1,Z_2)\) from a bivariate \(t\) with \(\nu=2\) degrees of freedom and correlation parameter \(\rho=0.5\), and map each margin to \([0,1]\) by its own \(t_2\) distribution function; this yields symmetric, heavy--tailed dependence with uniform margins.
\item {\bf Scenario 4 (nonlinear dependence, no covariate):} With \(X\sim N(0,1)\), draw \(T_1^{\mathrm b}\sim\mathrm{Unif}(0.1,0.9)\) and set \(T_2^{\mathrm b}=\Phi(X)\,T_1^{\mathrm b}+\{1-\Phi(X)\}(1-T_1^{\mathrm b})\); add correlated Gaussian noise \((e_1,e_2)\sim N\{0,\,0.05\bigl(\begin{smallmatrix}1&0.8\\[2pt]0.8&1\end{smallmatrix}\bigr)\}\) to both coordinates and clip to \([0,1]\). The dependence switches sign with \(X\); the covariate is \emph{not} made available to the estimators.
\end{itemize}

Table~\ref{tab:s3} summarizes performance under symmetric, heavy-tailed
dependence. The two HAL-based estimators maintain coverage close to the
nominal 95\% level at every sample size. In contrast, the coverage of
Pruitt Kernel decreases from 0.949 at $n=100$ to 0.937 at $n=800$, and
its bias-to-standard-deviation ratio increases from 0.155 to 0.204. At
$n=100$, targeting reduces the average absolute bias from 0.0037 to
0.0025, a reduction of approximately 33\%, and reduces the
bias-to-standard-deviation ratio from 0.104 to 0.063. At the two larger
sample sizes, the initial and targeted HAL estimators have nearly
identical biases and coverage. Pruitt HAL has the smallest empirical
standard deviation and mean square error throughout, whereas targeting
provides its clearest bias reduction at the smallest sample size.

Table~\ref{tab:s4} summarizes performance under nonlinear dependence
when the covariate driving that dependence is not supplied to the
estimators. All three estimators have coverage reasonably close to the
nominal level, although coverage is slightly below 0.95 at the two
larger sample sizes. Pruitt Targeted HAL has the smallest average
absolute bias and bias-to-standard-deviation ratio at every sample size,
narrowly so for the bias at $n=400$ (0.0020 against 0.0021 for Pruitt
Kernel).
At $n=100$, targeting reduces the average absolute bias from 0.0043 to
0.0030 relative to Pruitt HAL, a reduction of approximately 30\%. The
corresponding reductions are more modest at $n=400$ and $n=800$.
Pruitt HAL has the smallest empirical standard deviation and mean square
error throughout. For Pruitt Kernel, the average absolute bias increases
from 0.0021 at $n=400$ to 0.0029 at $n=800$, and its
bias-to-standard-deviation ratio increases from 0.115 to 0.225. Overall,
targeting consistently reduces bias in this nonlinear setting, with a
modest increase in variability relative to the initial HAL estimator.

\subsection{Covariate-adjusted nonlinear scenario}

This subsection reports the fifth simulation scenario of Section~\ref{sec:sims}. Scenario 5  uses the same data-generating process as Scenario 4 -- with \(X\sim N(0,1)\), \(T_1^{\mathrm b}\sim\mathrm{Unif}(0.1,0.9)\), \(T_2^{\mathrm b}=\Phi(X)\,T_1^{\mathrm b}+\{1-\Phi(X)\}(1-T_1^{\mathrm b})\), correlated Gaussian noise added to both coordinates and clipping to \([0,1]\) -- but supplies \(X\) to the HAL conditional-hazard fits as a covariate, exactly as age is supplied in the analysis of Section \ref{sec:real-data}. The kernel estimator has no covariate mechanism, so its rows are identical to those of Scenario 4. The design (\(n\in\{100,400,800\}\), \(B=200\) seed-paired replicates, \(C_1,C_2\sim\mathrm{Unif}(0,2)\), the \(19\times 19\) evaluation grid and the \(9\times 9\) targeting grid, \(J=30\) bins, and the truth obtained by Monte Carlo from the generator) is that of Section \ref{sec:sims}.

\begin{table} 
\centering
\caption{Scenario 3 with heavy-tailed dependence.}\label{tab:s3}
\begin{tabular}{lcccccc}
\toprule
Estimator & $n$ & Cov & Avg $|$Bias$|$ & Emp.\ SD & Avg $|$Bias$|$/SD & MSE \\
\midrule
Pruitt HAL   & 100 & 0.950 & 0.0037 & 0.0436 & 0.104 & 0.002033 \\
             & 400 & 0.948 & 0.0028 & 0.0207 & 0.138 & 0.000460 \\
             & 800 & 0.946 & 0.0016 & 0.0149 & 0.113 & 0.000237 \\
\addlinespace[2pt]\cmidrule(lr){1-7}
Pruitt Kernel& 100 & 0.949 & 0.0059 & 0.0444 & 0.155 & 0.002140 \\
             & 400 & 0.942 & 0.0032 & 0.0213 & 0.173 & 0.000492 \\
             & 800 & 0.937 & 0.0025 & 0.0153 & 0.204 & 0.000256 \\
\addlinespace[2pt]\cmidrule(lr){1-7}
Pruitt Targeted HAL
             & 100 & 0.951 & 0.0025 & 0.0455 & 0.063 & 0.002190 \\
             & 400 & 0.948 & 0.0028 & 0.0212 & 0.131 & 0.000480 \\
             & 800 & 0.946 & 0.0015 & 0.0152 & 0.110 & 0.000243 \\
\bottomrule
\end{tabular}
\begin{tabnote}
Cov, empirical coverage of the oracle 95\% confidence interval;
Avg.\ $|\mathrm{Bias}|$, average absolute bias;
Emp.\ SD, empirical standard deviation;
Avg.\ $|\mathrm{Bias}|/\mathrm{SD}$, average ratio of absolute bias to
empirical standard deviation;
MSE, mean square error. All summaries are averages over the 361
evaluation points.
\end{tabnote}
\end{table}

\begin{table}
\centering
\caption{Scenario 4 with nonlinear dependence, no covariate.}\label{tab:s4}
\begin{tabular}{lcccccc}
\toprule
Estimator & $n$ & Cov & Avg $|$Bias$|$ & Emp.\ SD & Avg $|$Bias$|$/SD & MSE \\
\midrule
Pruitt HAL   & 100 & 0.953 & 0.0043 & 0.0422 & 0.123 & 0.001925 \\
             & 400 & 0.942 & 0.0024 & 0.0207 & 0.136 & 0.000463 \\
             & 800 & 0.943 & 0.0021 & 0.0141 & 0.180 & 0.000218 \\
\addlinespace[2pt]\cmidrule(lr){1-7}
Pruitt Kernel& 100 & 0.952 & 0.0053 & 0.0431 & 0.138 & 0.002022 \\
             & 400 & 0.943 & 0.0021 & 0.0213 & 0.115 & 0.000486 \\
             & 800 & 0.941 & 0.0029 & 0.0145 & 0.225 & 0.000233 \\
\addlinespace[2pt]\cmidrule(lr){1-7}
Pruitt Targeted HAL
             & 100 & 0.952 & 0.0030 & 0.0444 & 0.076 & 0.002092 \\
             & 400 & 0.943 & 0.0020 & 0.0214 & 0.110 & 0.000489 \\
             & 800 & 0.945 & 0.0018 & 0.0145 & 0.153 & 0.000227 \\
\bottomrule
\end{tabular}
\begin{tabnote}
Cov, empirical coverage of the oracle 95\% confidence interval;
Avg.\ $|\mathrm{Bias}|$, average absolute bias;
Emp.\ SD, empirical standard deviation;
Avg.\ $|\mathrm{Bias}|/\mathrm{SD}$, average ratio of absolute bias to
empirical standard deviation;
MSE, mean square error. All summaries are averages over the 361
evaluation points.
\end{tabnote}
\end{table}

\begin{table} 
\centering
\caption{Scenario 5 with nonlinear dependence and covariate adjustment.}\label{tab:s5}
\begin{tabular}{lcccccc}
\toprule
Estimator & $n$ & Cov & Avg $|$Bias$|$ & Emp.\ SD & Avg $|$Bias$|$/SD & MSE \\
\midrule
Pruitt HAL   & 100 & 0.952 & 0.0046 & 0.0417 & 0.137 & 0.001890 \\
             & 400 & 0.942 & 0.0023 & 0.0204 & 0.136 & 0.000450 \\
             & 800 & 0.942 & 0.0020 & 0.0140 & 0.172 & 0.000216 \\
\addlinespace[2pt]\cmidrule(lr){1-7}
Pruitt Kernel& 100 & 0.952 & 0.0053 & 0.0431 & 0.138 & 0.002022 \\
             & 400 & 0.943 & 0.0021 & 0.0213 & 0.115 & 0.000486 \\
             & 800 & 0.941 & 0.0029 & 0.0145 & 0.225 & 0.000233 \\
\addlinespace[2pt]\cmidrule(lr){1-7}
Pruitt Targeted HAL
             & 100 & 0.951 & 0.0033 & 0.0441 & 0.085 & 0.002069 \\
             & 400 & 0.944 & 0.0023 & 0.0212 & 0.127 & 0.000481 \\
             & 800 & 0.944 & 0.0018 & 0.0144 & 0.150 & 0.000225 \\
\bottomrule
\end{tabular}
\begin{tabnote}
Cov, empirical coverage of the oracle 95\% confidence interval;
Avg.\ $|\mathrm{Bias}|$, average absolute bias;
Emp.\ SD, empirical standard deviation;
Avg.\ $|\mathrm{Bias}|/\mathrm{SD}$, average ratio of absolute bias to
empirical standard deviation;
MSE, mean square error. All summaries are averages over the 361
evaluation points.
\end{tabnote}
\end{table}

Table~\ref{tab:s5} summarizes performance when the covariate is supplied
to the HAL-based estimators. Coverage remains reasonably close to the
nominal 95\% level for all three estimators and sample sizes. At
$n=100$, targeting reduces the average absolute bias from 0.0046 to
0.0033, a reduction of approximately 28\%, and reduces the
bias-to-standard-deviation ratio from 0.137 to 0.085. At $n=400$, the
initial and targeted HAL estimators have the same average absolute bias,
whereas at $n=800$ targeting reduces it from 0.0020 to 0.0018. These
bias reductions are accompanied by modest increases in variability, and
Pruitt HAL has the smallest mean square error at every sample size.
Compared with Scenario 4, supplying the covariate produces little
overall change in performance; the one exception is $n=400$, where Pruitt
Kernel has the smallest average absolute bias and bias-to-standard-deviation
ratio (0.0021 and 0.115, against 0.0023 and 0.127 for Pruitt Targeted HAL). The Pruitt Kernel results are unchanged
because that estimator does not incorporate covariates.

{\ylon
\subsection{Bandwidth sensitivity of the Pruitt kernel estimator}\label{s:bw}

The Pruitt kernel estimator of the main text depends on a bandwidth
$\gamma$.  In the implementation used throughout (the function
\texttt{biSurv} of the \textsf{R} package of the same name, with
\texttt{method = "pruitt"}), $\gamma$ is the half-width of a uniform
window.  For a pair with $T_2$ uncensored at $y_2$ and $T_1$ censored at
$y_1$, the conditional survival $P(T_1>t_1\mid T_1>y_1,T_2=y_2)$, written
$W_1$ in the main text, is estimated by the Kaplan--Meier curve of $Y_1$
among the subjects with $|Y_2-y_2|\le\gamma$, $\delta_2=1$ and $Y_1>y_1$,
and the mass $1/n$ of the pair is spread accordingly; the other direction
is symmetric.  If the window contains no doubly uncensored pair with
$Y_1>y_1$, the whole mass is placed at a point beyond the largest
observed time, so the fitted survival is too high; the same point
receives the residual mass of a window Kaplan--Meier curve that does not
reach zero.

The kernel fits of the main text use $\gamma_0=\mathrm{round}(n^{-1/5},3)$,
the same bandwidth as the Pruitt censoring estimator in the clever
covariates of the targeted step (Section~\ref{sec:sims} of the main text), that is
$0.398$, $0.302$ and $0.263$ at $n=100$, $400$ and $800$.  Here we refit the
estimator with $\gamma=c\,\gamma_0$ for
$c\in\{0.001,0.01,0.05,0.1,0.25,0.5,1,1.5,2\}$ on the replicates of the
main text's simulation study ($B=200$, seed-paired; the row $c=1$
reproduces the kernel rows of Section~\ref{sec:sims} of the main text exactly), for
the independent uniform and the skew-heavy scenarios, with the oracle
metrics of the main text averaged over the 361-point evaluation grid.
Tables~\ref{tab:bw-indep} and~\ref{tab:bw-skew} report the results.  The
last column, ``no nbr'', is the mean share of singly censored
observations whose window holds no doubly uncensored pair beyond the
censored coordinate, the case in which \texttt{biSurv} moves the mass
beyond the largest observed time.

\emph{Small bandwidths.}  For $c\le0.01$ the estimator breaks down in the
same way in both scenarios.  At $c=0.001$ the half-width $\gamma$ is at
most $0.0004$, so $87$--$98\%$ of the singly censored observations have no
neighbour and their mass is moved beyond the largest observed time.  The
fitted survival is then too high everywhere (the signed average bias, not
tabulated, is $+0.05$ to $+0.06$ at every $n$), the bias-to-SD ratio is
$1.4$--$4.7$, and coverage falls to $0.16$--$0.68$.  At $c=0.01$ a quarter
to four fifths of the singly censored observations are still without a
neighbour and coverage is $0.64$--$0.78$.  The collapse is a property of
\texttt{biSurv}'s treatment of empty windows, not of the data: it
disappears once fewer than roughly one singly censored observation in
eight has an empty window ($c\ge0.1$ at $n=100$, $c\ge0.05$ at
$n\ge400$).

\emph{Independent uniform.}  Once the windows are populated, the choice of
$\gamma$ hardly matters for calibration: coverage is $0.949$--$0.953$
for every $c\ge0.25$ at every $n$, and $0.942$--$0.950$ at $c=0.1$.  For
$c\ge0.25$ the average absolute bias is flat in $c$ ($0.0027$--$0.0033$ at
$n=100$, $0.0015$--$0.0016$ at $n=400$, $0.0006$ at $n=800$).  The MSE
decreases monotonically in $c$ over the whole range, through the bias
below $c=0.1$ and, above it, through the SD, which falls as the window
widens; it is smallest at $c=2$, the widest bandwidth tried, for every
$n$, and the default $c=1$ is within $6\%$ of that minimum
($4.6$--$5.7\%$).  This is expected: under independence
$P(T_1>t_1\mid T_1>y_1,T_2=y_2)$ does not depend on $y_2$, so widening
the window adds no bias and only pools more pairs, and at $c=2$ the
window already spans most of the unit interval.  The default bandwidth
is therefore adequate in this scenario, and between $c=0.1$ and $c=2$
the choice affects only the variance, not calibration.

\emph{Skew-heavy.}  Under the skew-heavy law the window has a
bias as well as a variance effect, and the two trade off.  Coverage is
within $0.006$ of nominal for $c=0.1$ and $0.25$ at every $n$
($0.945$--$0.950$), and also for $c=0.05$ at $n\ge400$ and $c=0.5$ at
$n=100$.  Above $c=0.25$ the estimator is biased downward.  The bias
grows with $c$ and, for $c\ge1$, shrinks with $n$ more slowly than the
SD: at the default $c=1$ the average absolute bias is $0.0078$, $0.0040$
and $0.0035$ at $n=100$, $400$ and $800$, the bias-to-SD ratio $0.32$,
$0.34$ and $0.42$, and coverage $0.937$, $0.925$ and $0.912$; at $c=2$
coverage is $0.908$, $0.848$ and $0.791$.  The bias concentrates in the
joint tail $t_1,t_2\in[0.7,0.95]$ (not tabulated
here), where coverage at the default $c=1$ is $0.866$, $0.820$ and
$0.735$ against $0.946$--$0.952$ at $c=0.1$.  The MSE-optimal bandwidth
moves down as $n$ grows, from $c=1$ at $n=100$, where $c=0.25$--$0.5$ are
within $3\%$, to $c=0.5$ at $n=400$ and $c=0.25$--$0.5$ at $n=800$,
where the two are within $1\%$; the default exceeds the optimum by
$0\%$, $7\%$ and $13\%$.

\emph{Summary.}  No single multiplier is best for both calibration and
MSE in every cell.  A multiplier of about a quarter of $\gamma_0$ keeps coverage
within $0.003$ of nominal in all six cells (on the full grid; in the
joint tail of the skew-heavy scenario it is $0.935$--$0.945$), at an MSE
cost of $9$--$14\%$ relative to the widest window under independence and
within $4\%$ of the optimum under skewed dependence.  The default
$\gamma_0$ is within $6\%$ of the best MSE under independence but
biased downward under skewed dependence, where its coverage declines
with $n$; the MSE-optimal multiplier differs between the two scenarios
by a factor of two at $n=100$ and of eight at $n=800$.  The
estimator offers no established data-driven rule for this choice
(\texttt{biSurv} takes $\gamma$ as an input, and none is attempted
here).  At its best bandwidth in each cell its MSE is $0.96$--$1.05$
times that of Pruitt Targeted HAL under skewed dependence and
$0.89$--$0.96$ times under independence, while Pruitt Targeted HAL, whose
half-line hazards are tuned by cross-validated lasso and then targeted,
is calibrated in both scenarios at every $n$ (Section~\ref{sec:sims} of the main
text).  The targeted step still uses a kernel censoring estimator with
the same $\gamma_0$ in its clever covariates, but that bandwidth enters
only the targeting correction, not the half-line survivals.  The
dependence of the half-line survivals on a bandwidth that the data do
not select is the limitation of the kernel estimator that the HAL-based
estimators are designed to remove.

\begin{table}[p]
\ylon
\centering
\caption{\yl{Bandwidth sensitivity of the Pruitt kernel estimator, independent uniform scenario (361 points, $B=200$; fresh runs on the replicates of the main text's simulation study).  ``$c$'' is the multiplier in $\gamma=c\,\gamma_0$ with $\gamma_0=\mathrm{round}(n^{-1/5},3)$; the row $c=1$ is the configuration of the main text.  Coverage is oracle coverage of nominal 95\% intervals.  ``No nbr'' is the mean share of singly censored observations for which no doubly uncensored observation lies within $\gamma$ of the uncensored coordinate and beyond the censored one, so that \texttt{biSurv} places their mass beyond the largest observed time.  The smallest MSE for each $n$ is in bold.}}
\label{tab:bw-indep}
{\footnotesize\setlength{\tabcolsep}{4pt}
\begin{tabular}{ccccccccc}
\toprule
$n$ & $c$ & $\gamma$ & Cov & Avg $|$Bias$|$ & Emp.\ SD & Avg $|$Bias$|$/SD & MSE & No nbr \\
\midrule
\multirow[t]{9}{*}{100} & 0.001 & 0.0004 & 0.684 & 0.0555 & 0.0419 & 1.370 & 0.006049 & 0.97 \\
 & 0.01 & 0.0040 & 0.779 & 0.0423 & 0.0427 & 1.044 & 0.004442 & 0.76 \\
 & 0.05 & 0.0199 & 0.913 & 0.0156 & 0.0417 & 0.433 & 0.002220 & 0.30 \\
 & 0.1 & 0.0398 & 0.942 & 0.0061 & 0.0417 & 0.178 & 0.001912 & 0.13 \\
 & 0.25 & 0.0995 & 0.952 & 0.0033 & 0.0406 & 0.084 & 0.001779 & 0.03 \\
 & 0.5 & 0.1990 & 0.952 & 0.0031 & 0.0398 & 0.077 & 0.001716 & 0.01 \\
 & 1 & 0.3980 & 0.953 & 0.0030 & 0.0387 & 0.079 & 0.001646 & 0.00 \\
 & 1.5 & 0.5970 & 0.953 & 0.0029 & 0.0379 & 0.079 & 0.001598 & 0.00 \\
 & 2 & 0.7960 & 0.953 & 0.0027 & 0.0374 & 0.077 & \textbf{0.001563} & 0.00 \\
\midrule
\multirow[t]{9}{*}{400} & 0.001 & 0.0003 & 0.397 & 0.0513 & 0.0209 & 2.539 & 0.004047 & 0.90 \\
 & 0.01 & 0.0030 & 0.717 & 0.0231 & 0.0211 & 1.205 & 0.001274 & 0.45 \\
 & 0.05 & 0.0151 & 0.944 & 0.0027 & 0.0206 & 0.161 & 0.000462 & 0.07 \\
 & 0.1 & 0.0302 & 0.950 & 0.0014 & 0.0204 & 0.073 & 0.000444 & 0.02 \\
 & 0.25 & 0.0755 & 0.951 & 0.0015 & 0.0200 & 0.076 & 0.000429 & 0.00 \\
 & 0.5 & 0.1510 & 0.951 & 0.0016 & 0.0197 & 0.081 & 0.000419 & 0.00 \\
 & 1 & 0.3020 & 0.951 & 0.0016 & 0.0193 & 0.086 & 0.000406 & 0.00 \\
 & 1.5 & 0.4530 & 0.951 & 0.0016 & 0.0189 & 0.086 & 0.000393 & 0.00 \\
 & 2 & 0.6040 & 0.950 & 0.0016 & 0.0186 & 0.087 & \textbf{0.000384} & 0.00 \\
\midrule
\multirow[t]{9}{*}{800} & 0.001 & 0.0003 & 0.285 & 0.0501 & 0.0153 & 3.516 & 0.003666 & 0.87 \\
 & 0.01 & 0.0026 & 0.725 & 0.0148 & 0.0150 & 1.170 & 0.000585 & 0.28 \\
 & 0.05 & 0.0132 & 0.947 & 0.0011 & 0.0151 & 0.101 & 0.000247 & 0.03 \\
 & 0.1 & 0.0263 & 0.949 & 0.0006 & 0.0151 & 0.048 & 0.000244 & 0.01 \\
 & 0.25 & 0.0658 & 0.949 & 0.0006 & 0.0150 & 0.046 & 0.000241 & 0.00 \\
 & 0.5 & 0.1315 & 0.949 & 0.0006 & 0.0148 & 0.045 & 0.000237 & 0.00 \\
 & 1 & 0.2630 & 0.949 & 0.0006 & 0.0145 & 0.046 & 0.000231 & 0.00 \\
 & 1.5 & 0.3945 & 0.949 & 0.0006 & 0.0143 & 0.047 & 0.000226 & 0.00 \\
 & 2 & 0.5260 & 0.949 & 0.0006 & 0.0141 & 0.047 & \textbf{0.000221} & 0.00 \\
\bottomrule
\end{tabular}
}
\end{table}

\begin{table}[p]
\ylon
\centering
\caption{\yl{As Table~\ref{tab:bw-indep}, for the skew-heavy scenario.}}
\label{tab:bw-skew}
{\footnotesize\setlength{\tabcolsep}{4pt}
\begin{tabular}{ccccccccc}
\toprule
$n$ & $c$ & $\gamma$ & Cov & Avg $|$Bias$|$ & Emp.\ SD & Avg $|$Bias$|$/SD & MSE & No nbr \\
\midrule
\multirow[t]{9}{*}{100} & 0.001 & 0.0004 & 0.544 & 0.0567 & 0.0283 & 1.861 & 0.005423 & 0.98 \\
 & 0.01 & 0.0040 & 0.673 & 0.0447 & 0.0294 & 1.425 & 0.003791 & 0.81 \\
 & 0.05 & 0.0199 & 0.911 & 0.0138 & 0.0304 & 0.443 & 0.001268 & 0.31 \\
 & 0.1 & 0.0398 & 0.945 & 0.0037 & 0.0290 & 0.138 & 0.000888 & 0.12 \\
 & 0.25 & 0.0995 & 0.950 & 0.0030 & 0.0274 & 0.117 & 0.000786 & 0.03 \\
 & 0.5 & 0.1990 & 0.948 & 0.0050 & 0.0268 & 0.198 & 0.000774 & 0.01 \\
 & 1 & 0.3980 & 0.937 & 0.0078 & 0.0257 & 0.320 & \textbf{0.000766} & 0.00 \\
 & 1.5 & 0.5970 & 0.920 & 0.0104 & 0.0250 & 0.434 & 0.000800 & 0.00 \\
 & 2 & 0.7960 & 0.908 & 0.0118 & 0.0246 & 0.498 & 0.000826 & 0.00 \\
\midrule
\multirow[t]{9}{*}{400} & 0.001 & 0.0003 & 0.263 & 0.0522 & 0.0141 & 3.416 & 0.004176 & 0.91 \\
 & 0.01 & 0.0030 & 0.635 & 0.0238 & 0.0143 & 1.562 & 0.001109 & 0.46 \\
 & 0.05 & 0.0151 & 0.945 & 0.0019 & 0.0137 & 0.148 & 0.000201 & 0.06 \\
 & 0.1 & 0.0302 & 0.950 & 0.0007 & 0.0133 & 0.059 & 0.000181 & 0.02 \\
 & 0.25 & 0.0755 & 0.948 & 0.0010 & 0.0128 & 0.086 & 0.000170 & 0.00 \\
 & 0.5 & 0.1510 & 0.944 & 0.0018 & 0.0125 & 0.155 & \textbf{0.000164} & 0.00 \\
 & 1 & 0.3020 & 0.925 & 0.0040 & 0.0121 & 0.341 & 0.000175 & 0.00 \\
 & 1.5 & 0.4530 & 0.890 & 0.0063 & 0.0119 & 0.542 & 0.000208 & 0.00 \\
 & 2 & 0.6040 & 0.848 & 0.0081 & 0.0117 & 0.713 & 0.000250 & 0.00 \\
\midrule
\multirow[t]{9}{*}{800} & 0.001 & 0.0003 & 0.156 & 0.0496 & 0.0098 & 4.661 & 0.003700 & 0.87 \\
 & 0.01 & 0.0026 & 0.723 & 0.0127 & 0.0101 & 1.199 & 0.000386 & 0.27 \\
 & 0.05 & 0.0132 & 0.948 & 0.0007 & 0.0094 & 0.077 & 0.000091 & 0.02 \\
 & 0.1 & 0.0263 & 0.949 & 0.0007 & 0.0092 & 0.080 & 0.000088 & 0.01 \\
 & 0.25 & 0.0658 & 0.948 & 0.0010 & 0.0091 & 0.118 & \textbf{0.000086} & 0.00 \\
 & 0.5 & 0.1315 & 0.941 & 0.0016 & 0.0089 & 0.192 & 0.000086 & 0.00 \\
 & 1 & 0.2630 & 0.912 & 0.0035 & 0.0087 & 0.417 & 0.000097 & 0.00 \\
 & 1.5 & 0.3945 & 0.860 & 0.0056 & 0.0085 & 0.676 & 0.000123 & 0.00 \\
 & 2 & 0.5260 & 0.791 & 0.0075 & 0.0084 & 0.924 & 0.000162 & 0.00 \\
\bottomrule
\end{tabular}
}
\end{table}
}

{
\subsection{Comparison with the reduced-data NPMLE under early censoring}\label{s:cens}

We repeated Scenarios~1 and~2 under two models that concentrate censoring
at early times. In both models, $(C_1,C_2)$ was independent of $(T_1,T_2)$,
and each censoring time had survival function
$P(C_j>t)=(1+15t)^{-1/4}$ for $t\geq 0$. The censoring times were
independent in Model~A. Model~B used the skew-$t$ copula of Scenario~2
($\nu=3$, $\Omega_{12}=0.3$, $\alpha=(5,-3)$), constructed using the
population marginal distribution functions. The marginal censoring
probability was 38\% in both models, but singly censored pairs were more
frequent under Model~A (46--47\%) than under Model~B (29--31\%). For
these pairs, the Pruitt estimators use a fitted conditional survival
function to allocate mass along the half-line of possible failure times.
At each $n\in\{100,400,800\}$, we used the same 200 failure-time
replicates as in the main study. We computed the reduced-data NPMLE
(SOR--NPMLE) \citep{van1996efficient} at grid width $h=0.02$, first
using all subjects' true censoring times and then imputing the unobserved
times. In Scenario~2, the reference survival function was the limiting
law of the rank-transformed failure times.

Pruitt HAL had the smallest grid-averaged mean squared error (MSE) in
all 12 settings (Table~\ref{tab:cens-grid}). With all censoring times
observed, the SOR--NPMLE had 24--60\% higher MSE than Pruitt HAL under
Model~A and 16--43\% higher MSE under Model~B. Imputing the unobserved
censoring times changed its grid-averaged MSE by at most 1.4\%. Targeting
increased the grid-averaged MSE of Pruitt HAL by 5--35\%. Even so, Pruitt
Targeted HAL had lower grid-averaged MSE than the SOR--NPMLE at all three
sample sizes under both censoring models in Scenario~2.

Targeting reduced bias most clearly in the joint tail of Scenario~2
under Model~A at $n=100$ (Table~\ref{tab:cens-tail}). There, average
absolute bias was 0.0029 for Pruitt Targeted HAL, 0.0075 for Pruitt HAL,
and 0.0164 for the SOR--NPMLE with observed censoring times.
Corresponding average oracle coverages were 95.1\%, 93.8\%, and 91.1\%.
Across all 12 settings, average oracle coverage of nominal 95\%
pointwise intervals for Pruitt Targeted HAL was within one percentage
point of nominal on both the full grid and the joint tail.

Although Pruitt Targeted HAL is not a nonparametric maximum likelihood
estimator, its finite-sample variability was comparable to that of the
SOR--NPMLE. Across the 12 simulation settings, the ratio of their
grid-averaged empirical standard deviations ranged from $0.93$ to $1.04$
when the SOR--NPMLE used all subjects' true censoring times and a fixed
reduction width of $h=0.02$. The SOR--NPMLE provides a useful benchmark
because \cite{van1996efficient} established its asymptotic efficiency under
conditions that allow observed or discrete censoring times and require
the reduction width to approach zero sufficiently slowly.

Our approach offers several practical advantages. First, it estimates
the conditional hazards by cross-validated HAL and applies a targeted
update to reduce regularization bias, avoiding the bandwidth selection
required by the Pruitt kernel estimator. Second, it uses the observed
follow-up times and censoring indicators directly. The SOR--NPMLE
requires a choice of reduction width and, in our implementation with
continuous censoring times, an additional step to impute unobserved
censoring times from an estimated censoring distribution. Finally, the
accompanying $V$-fold jackknife provides pointwise confidence intervals
without explicit evaluation of the proposed estimator's influence function.

\begin{table}[p]
\centering
\caption{Average pointwise results over the 361-point evaluation grid. Cov is oracle coverage of nominal 95\% intervals, and $|$Bias$|$ is average absolute bias. For the SOR--NPMLE, obs.\ and imp.\ denote observed and imputed censoring times.}
\label{tab:cens-grid}
{\footnotesize\setlength{\tabcolsep}{4pt}
\begin{tabular}{lr rrr rrr}
\toprule
 & & \multicolumn{3}{c}{Model A} & \multicolumn{3}{c}{Model B} \\
\cmidrule(lr){3-5}\cmidrule(lr){6-8}
Estimator & $n$ & Cov & $|$Bias$|$ & MSE & Cov & $|$Bias$|$ & MSE \\
\midrule
\multicolumn{8}{l}{Scenario 1: Independent} \\
Pruitt Kernel & 100 & 0.952 & 0.0021 & 0.002104 & 0.956 & 0.0016 & 0.002077 \\
 & 400 & 0.951 & 0.0009 & 0.000526 & 0.954 & 0.0010 & 0.000528 \\
 & 800 & 0.950 & 0.0012 & 0.000300 & 0.947 & 0.0007 & 0.000285 \\
\addlinespace[2pt]
Pruitt HAL & 100 & 0.953 & \ylb{0.0027} & 0.001829 & 0.956 & 0.0022 & \ylb{0.001877} \\
 & 400 & 0.949 & 0.0012 & 0.000436 & 0.954 & 0.0010 & 0.000470 \\
 & 800 & 0.949 & 0.0012 & 0.000253 & 0.947 & 0.0008 & 0.000254 \\
\addlinespace[2pt]
Pruitt Targeted HAL & 100 & 0.950 & 0.0049 & \ylb{0.002473} & 0.953 & \ylb{0.0026} & \ylb{0.002279} \\
 & 400 & 0.950 & 0.0017 & 0.000553 & 0.953 & 0.0009 & 0.000533 \\
 & 800 & \ylb{0.949} & 0.0010 & 0.000303 & 0.946 & 0.0008 & 0.000286 \\
\addlinespace[2pt]
SOR--NPMLE, $C$ obs. & 100 & 0.948 & 0.0104 & 0.002428 & 0.952 & 0.0077 & 0.002393 \\
 & 400 & 0.948 & 0.0040 & 0.000630 & 0.953 & 0.0025 & 0.000583 \\
 & 800 & 0.949 & 0.0019 & 0.000343 & 0.948 & 0.0007 & 0.000311 \\
\addlinespace[2pt]
SOR--NPMLE, $C$ imp. & 100 & 0.948 & 0.0106 & 0.002430 & 0.953 & 0.0076 & 0.002424 \\
 & 400 & 0.948 & 0.0042 & 0.000629 & 0.952 & 0.0024 & 0.000587 \\
 & 800 & 0.948 & 0.0020 & 0.000346 & 0.948 & 0.0007 & 0.000309 \\
\midrule
\multicolumn{8}{l}{Scenario 2: Skewed} \\
Pruitt Kernel & 100 & 0.925 & 0.0113 & 0.001173 & 0.940 & 0.0067 & 0.001053 \\
 & 400 & 0.922 & 0.0060 & 0.000360 & 0.939 & 0.0038 & 0.000295 \\
 & 800 & 0.902 & 0.0052 & 0.000180 & 0.932 & 0.0029 & 0.000162 \\
\addlinespace[2pt]
Pruitt HAL & 100 & \ylb{0.943} & \ylb{0.0049} & 0.000970 & 0.947 & 0.0036 & 0.000930 \\
 & 400 & \ylb{0.943} & 0.0024 & 0.000284 & \ylb{0.948} & 0.0016 & 0.000262 \\
 & 800 & \ylb{0.945} & 0.0017 & 0.000141 & 0.949 & 0.0013 & 0.000147 \\
\addlinespace[2pt]
Pruitt Targeted HAL & 100 & \ylb{0.947} & \ylb{0.0032} & \ylb{0.001262} & 0.948 & 0.0036 & \ylb{0.001128} \\
 & 400 & 0.946 & \ylb{0.0024} & 0.000317 & \ylb{0.949} & 0.0014 & \ylb{0.000278} \\
 & 800 & 0.947 & 0.0017 & 0.000154 & 0.949 & 0.0013 & 0.000154 \\
\addlinespace[2pt]
SOR--NPMLE, $C$ obs. & 100 & 0.931 & 0.0144 & 0.001554 & 0.937 & 0.0103 & 0.001331 \\
 & 400 & 0.941 & 0.0050 & 0.000388 & 0.948 & 0.0030 & 0.000330 \\
 & 800 & 0.948 & 0.0016 & 0.000176 & 0.949 & 0.0009 & 0.000170 \\
\addlinespace[2pt]
SOR--NPMLE, $C$ imp. & 100 & 0.929 & 0.0150 & 0.001569 & 0.937 & 0.0103 & 0.001318 \\
 & 400 & 0.942 & 0.0048 & 0.000383 & 0.947 & 0.0029 & 0.000332 \\
 & 800 & 0.947 & 0.0017 & 0.000178 & 0.949 & 0.0010 & 0.000169 \\
\bottomrule
\end{tabular}}
\end{table}

\begin{table}[p]
\centering
\caption{Average pointwise results over the 36 joint-tail points with $t_1,t_2\in[0.7,0.95]$. Cov is oracle coverage of nominal 95\% intervals, and $|$Bias$|$ is average absolute bias. For the SOR--NPMLE, obs.\ and imp.\ denote observed and imputed censoring times.}
\label{tab:cens-tail}
{\footnotesize\setlength{\tabcolsep}{4pt}
\begin{tabular}{lr rrr rrr}
\toprule
 & & \multicolumn{3}{c}{Model A} & \multicolumn{3}{c}{Model B} \\
\cmidrule(lr){3-5}\cmidrule(lr){6-8}
Estimator & $n$ & Cov & $|$Bias$|$ & MSE & Cov & $|$Bias$|$ & MSE \\
\midrule
\multicolumn{8}{l}{Scenario 1: Independent} \\
Pruitt Kernel & 100 & 0.954 & 0.0006 & 0.000344 & 0.961 & 0.0007 & 0.000359 \\
 & 400 & 0.957 & 0.0003 & 0.000120 & 0.954 & 0.0004 & 0.000111 \\
 & 800 & 0.954 & 0.0006 & 0.000062 & 0.950 & 0.0002 & 0.000054 \\
\addlinespace[2pt]
Pruitt HAL & 100 & 0.961 & \ylb{0.0041} & 0.000409 & \ylb{0.964} & \ylb{0.0019} & \ylb{0.000389} \\
 & 400 & 0.953 & \ylb{0.0009} & 0.000113 & 0.955 & 0.0006 & 0.000103 \\
 & 800 & 0.952 & \ylb{0.0009} & \ylb{0.000052} & 0.948 & 0.0003 & 0.000049 \\
\addlinespace[2pt]
Pruitt Targeted HAL & 100 & 0.958 & 0.0010 & \ylb{0.000668} & \ylb{0.958} & 0.0013 & \ylb{0.000578} \\
 & 400 & 0.956 & 0.0006 & 0.000178 & 0.953 & 0.0005 & \ylb{0.000132} \\
 & 800 & \ylb{0.955} & \ylb{0.0008} & 0.000079 & 0.946 & 0.0002 & 0.000065 \\
\addlinespace[2pt]
SOR--NPMLE, $C$ obs. & 100 & 0.958 & 0.0028 & 0.000485 & 0.960 & 0.0017 & 0.000483 \\
 & 400 & 0.958 & 0.0013 & 0.000201 & 0.955 & 0.0011 & 0.000154 \\
 & 800 & 0.954 & 0.0014 & 0.000104 & 0.950 & 0.0005 & 0.000078 \\
\addlinespace[2pt]
SOR--NPMLE, $C$ imp. & 100 & 0.957 & 0.0026 & 0.000486 & 0.959 & 0.0017 & 0.000494 \\
 & 400 & 0.955 & 0.0014 & 0.000201 & 0.956 & 0.0010 & 0.000155 \\
 & 800 & 0.953 & 0.0014 & 0.000103 & 0.949 & 0.0005 & 0.000079 \\
\midrule
\multicolumn{8}{l}{Scenario 2: Skewed} \\
Pruitt Kernel & 100 & 0.850 & 0.0171 & 0.000767 & 0.905 & 0.0136 & 0.000678 \\
 & 400 & 0.812 & 0.0124 & 0.000345 & 0.878 & 0.0084 & 0.000235 \\
 & 800 & 0.706 & 0.0106 & 0.000196 & 0.838 & 0.0073 & 0.000138 \\
\addlinespace[2pt]
Pruitt HAL & 100 & \ylb{0.938} & \ylb{0.0075} & \ylb{0.000678} & \ylb{0.940} & \ylb{0.0068} & \ylb{0.000603} \\
 & 400 & \ylb{0.938} & \ylb{0.0027} & 0.000213 & \ylb{0.944} & \ylb{0.0024} & 0.000185 \\
 & 800 & \ylb{0.935} & \ylb{0.0019} & \ylb{0.000096} & \ylb{0.942} & \ylb{0.0019} & 0.000099 \\
\addlinespace[2pt]
Pruitt Targeted HAL & 100 & \ylb{0.951} & \ylb{0.0029} & 0.000847 & 0.950 & \ylb{0.0041} & 0.000753 \\
 & 400 & \ylb{0.944} & \ylb{0.0014} & 0.000236 & \ylb{0.947} & \ylb{0.0021} & 0.000201 \\
 & 800 & \ylb{0.941} & \ylb{0.0016} & 0.000108 & 0.944 & 0.0016 & 0.000107 \\
\addlinespace[2pt]
SOR--NPMLE, $C$ obs. & 100 & 0.911 & 0.0164 & 0.000906 & 0.924 & 0.0135 & 0.000811 \\
 & 400 & 0.939 & 0.0053 & 0.000298 & 0.945 & 0.0036 & 0.000254 \\
 & 800 & 0.943 & 0.0022 & 0.000130 & 0.944 & 0.0017 & 0.000122 \\
\addlinespace[2pt]
SOR--NPMLE, $C$ imp. & 100 & 0.911 & 0.0165 & 0.000899 & 0.924 & 0.0133 & 0.000794 \\
 & 400 & 0.939 & 0.0054 & 0.000292 & 0.944 & 0.0035 & 0.000251 \\
 & 800 & 0.942 & 0.0022 & 0.000130 & 0.944 & 0.0018 & 0.000122 \\
\bottomrule
\end{tabular}}
\end{table}

}

\section{Targeting-resolution sensitivity}\label{s:jres}

The targeting lattice need not share the initial fit's resolution: the
$J=30$ cell-level model is nested in the $J=60$ one, so the initial fit
can be refined by piecewise-constant bin splitting (the same hazard in
continuous time) and targeted on the finer lattice, where the coarsened
data, censoring factors, and score system are rebuilt at $J=60$.
Table~\ref{tab:jres} reports the resulting $2\times 2$ design (stopping
rule $\times$ resolution) on every scenario--size cell.  Resolution does
not change the calibration: coverage is $0.942$--$0.954$ in every arm and
cell and differs by at most $0.003$ between the two resolutions, bias
differences between the two resolutions are at most of the order of
$10^{-3}$ with no consistent net gain, and the certificate arms differ
from the initial by at most about $0.001$ in coverage and $0.0002$ in
average absolute bias at both resolutions.  The small differences that do
appear are a bookkeeping effect of re-binning the coarsened data --
events move to the finer bins' right edges and terminal-bin exposure is
truncated, shifting fitted survival down by $O(1/J)$ on average over the grid -- rather
than the finer model extracting additional signal.  We therefore keep
$J=30$ throughout.

\begin{table}
\centering
\caption{\label{tab:jres}Targeting-resolution sensitivity (initial fit at $J=30$;
targeting at $J=30$ vs a refined $J=60$ lattice; oracle coverage and
average absolute bias, $|$b$|$, $\times 10^3$ on the 361-point evaluation grid).  ``$t$'' arms use
the $t$-stopping rule; ``cert.''\ arms use the absolute certificate
rule.}
{\footnotesize\setlength{\tabcolsep}{3pt}
\begin{tabular}{@{}lccccccccccc@{}}
\toprule
& & \multicolumn{2}{c}{initial} & \multicolumn{2}{c}{$t$, $J{=}30$} & \multicolumn{2}{c}{$t$, $J{=}60$} & \multicolumn{2}{c}{cert., $J{=}30$} & \multicolumn{2}{c}{cert., $J{=}60$} \\
Scenario & $n$ & cov & $|$b$|$ & cov & $|$b$|$ & cov & $|$b$|$ & cov & $|$b$|$ & cov & $|$b$|$ \\
\midrule
Independent uniform & 100 & 0.954 & 3.33 & 0.951 & 2.87 & 0.951 & 2.99 & 0.954 & 3.33 & 0.954 & 3.33 \\
Skew-heavy & 100 & 0.943 & 3.88 & 0.946 & 2.48 & 0.946 & 2.74 & 0.943 & 3.88 & 0.943 & 3.88 \\
Heavy-tailed & 100 & 0.950 & 3.72 & 0.951 & 2.49 & 0.952 & 2.40 & 0.950 & 3.72 & 0.950 & 3.72 \\
Nonlinear (no covariate) & 100 & 0.953 & 4.30 & 0.952 & 3.02 & 0.952 & 2.98 & 0.953 & 4.29 & 0.953 & 4.29 \\
Nonlinear (with $X$) & 100 & 0.952 & 4.59 & 0.951 & 3.29 & 0.952 & 3.18 & 0.952 & 4.57 & 0.952 & 4.58 \\
\addlinespace[2pt]
Independent uniform & 400 & 0.949 & 1.45 & 0.951 & 1.23 & 0.949 & 2.08 & 0.949 & 1.54 & 0.949 & 1.69 \\
Skew-heavy & 400 & 0.946 & 1.44 & 0.947 & 1.55 & 0.947 & 1.01 & 0.946 & 1.44 & 0.946 & 1.44 \\
Heavy-tailed & 400 & 0.948 & 2.83 & 0.948 & 2.80 & 0.949 & 2.15 & 0.948 & 2.82 & 0.948 & 2.79 \\
Nonlinear (no covariate) & 400 & 0.942 & 2.37 & 0.943 & 1.99 & 0.943 & 1.73 & 0.942 & 2.32 & 0.942 & 2.26 \\
Nonlinear (with $X$) & 400 & 0.942 & 2.33 & 0.944 & 2.34 & 0.944 & 1.80 & 0.942 & 2.32 & 0.942 & 2.30 \\
\addlinespace[2pt]
Independent uniform & 800 & 0.948 & 0.78 & 0.948 & 0.68 & 0.948 & 0.72 & 0.948 & 0.69 & 0.947 & 0.75 \\
Skew-heavy & 800 & 0.944 & 1.19 & 0.945 & 1.24 & 0.944 & 1.07 & 0.944 & 1.19 & 0.944 & 1.17 \\
Heavy-tailed & 800 & 0.946 & 1.55 & 0.946 & 1.55 & 0.948 & 0.84 & 0.946 & 1.52 & 0.946 & 1.31 \\
Nonlinear (no covariate) & 800 & 0.943 & 2.09 & 0.945 & 1.81 & 0.942 & 2.10 & 0.943 & 2.10 & 0.942 & 2.21 \\
Nonlinear (with $X$) & 800 & 0.942 & 1.96 & 0.944 & 1.76 & 0.943 & 1.91 & 0.943 & 1.96 & 0.942 & 2.00 \\
\bottomrule
\end{tabular}}
\end{table}

\section{Supplement to Diabetic Retinopathy Study analysis}\label{sec:realsupp}
\subsection{Data preprocessing code in R}

The following snippet shows our construction (rescaling to $[0,1]$ and pairing eyes).%
\footnote{Age is a patient--level variable; using $X$ for both eyes is appropriate.}
\begin{quote}\small
\verb|library(survival); data("diabetic")|\par
\verb|min  <- min(diabetic$time) - 1e-3;  max  <- max(diabetic$time) + 1e-3|\par
\verb|t    <- (diabetic$time - min)/(max - min)|\par
\verb|x    <- diabetic$age|\par
\verb|x    <- (x - min(x[diabetic$trt==0]) + 1e-3)/|\par
\verb|        (max(x[diabetic$trt==0]) - min(x[diabetic$trt==0]) + 2e-3)|\par
\verb|dat  <- data.frame(tt1  = t[diabetic$trt==0],     # untreated eye| \par
\verb|                    tt2  = t[diabetic$trt==1],     # treated eye| \par
\verb|                    delt1= diabetic$status[diabetic$trt==0],| \par
\verb|                    delt2= diabetic$status[diabetic$trt==1],| \par
\verb|                    x    = x[diabetic$trt==0],    # age (scaled)| \par
\verb|                    w    = 0, type = 1, dgp_type = "1")|
\end{quote}

\subsection{Covariate-adjusted results}
The analysis in this subsection includes \emph{age at diagnosis} as a scalar covariate $X$ (rescaled to $[0,1]$). The working data set is thus
\[
\big\{(Y_{1i},Y_{2i},\delta_{1i},\delta_{2i},X_i)\,:\,i=1,\ldots,n\big\},
\]
where $\delta_{k}$ is the observed event indicator for eye $k$. Specifically, in our estimator of Section~\ref{sec:target} the half-line hazards $d\Lambda_k(u\mid\cdot)$ are fitted with cross-validated HAL Poisson working models (age included as a covariate) and updated by the targeting step; the targeted $W^*_{kn}$ are then substituted into the modified self-consistency equation \eqref{eq:msc}, which is solved for $S$.

\begin{figure}
\centering
\includegraphics[width=\textwidth]{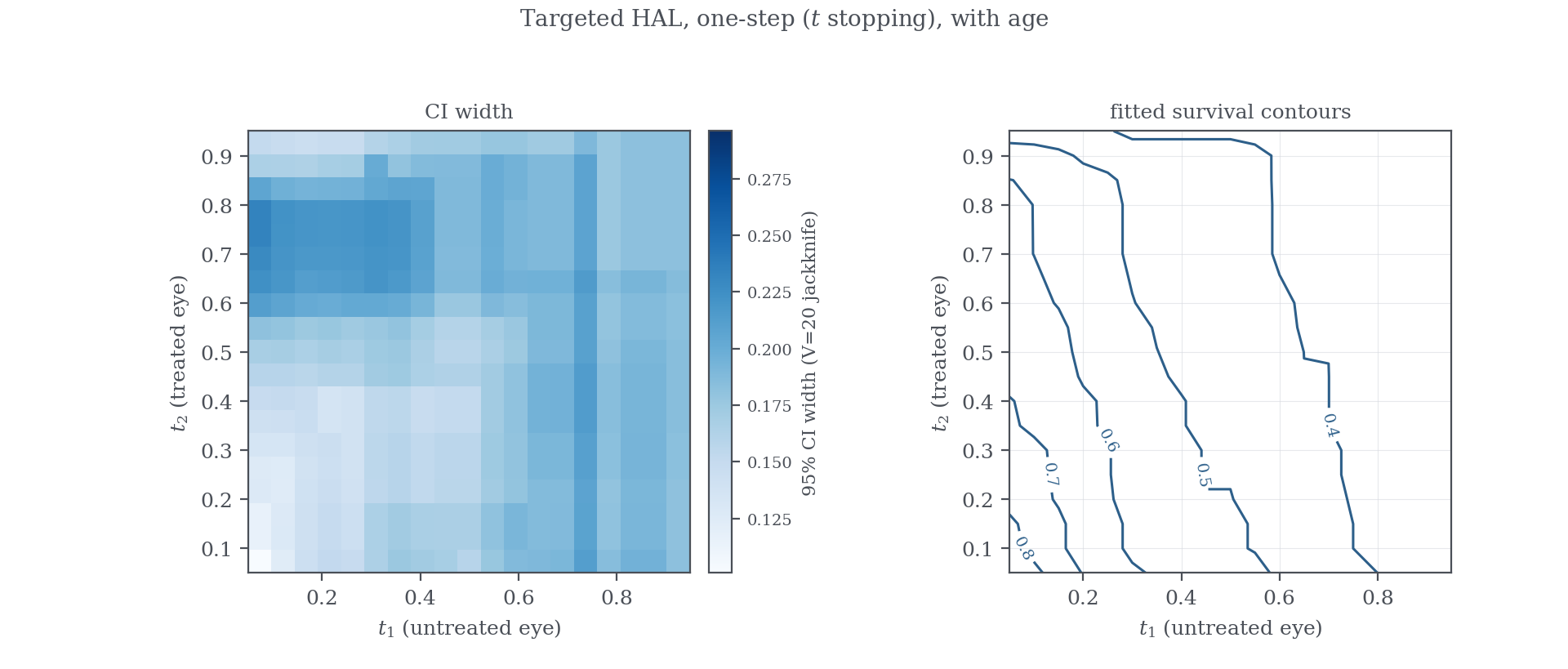}
\caption{Pruitt Targeted HAL, with age: $V=20$ jackknife 95\% CI width (left) and fitted survival contours (right).}
\label{fig:tda-cov}
\end{figure}

Comparing Figures \ref{fig:tda-nocov} and \ref{fig:tda-cov} shows that the contour locations of the two targeted fits are very close; differences are small and mainly near the edges. Age changes little in this dataset: the median CI width of the targeted fit is $0.180$ against $0.181$ and its treated-eye half-width at $t=0.86$ is $0.079$ in both; the late-band maxima are $0.258$ against $0.297$ for the targeted fits and $0.207$ against $0.264$ for the initial fits, and every value above $0.207$ comes from the rows $t_2\ge 0.90$, past the last treated-eye failure. Up to $t_2=0.85$ the late-band maximum of every fit is $0.207$, attained at $t_1=0.75$, where all the estimates coincide; the maxima of Pruitt HAL and Pruitt Targeted HAL without covariate, at $t_2=0.95$, each rest largely on one or two of the twenty jackknife refits.

Over most of the unit square the targeted surface coincides with the initial HAL fit: the median absolute movement across the interior evaluation grid is about $0.0005$, consistent with the small initial score residuals of Section~\ref{sec:real-data}. The update concentrates past the last treated-eye failure ($0.844$): from $t_2=0.87$ on it lowers the treated-eye marginal survival of the initial fit by up to $0.035$, to $0.63$, while the Kaplan--Meier estimate stays at $0.67$, because it raises the fitted hazard in the bin $(0.867,0.9]$ for pairs no longer at risk there, whose hazard values the working likelihood does not constrain. The $V=20$ jackknife quantifies this region (Table~\ref{tab:drs-tail-supp}): the treated-eye marginal at $t=0.86$ is $0.67\pm 0.09$ under the initial fit without age, against $0.68\pm 0.08$ for the targeted fit without age and $0.68\pm 0.08$ with age, and at $t=0.95$ it is $0.66\pm 0.15$, against $0.63\pm 0.17$ and $0.63\pm 0.14$ -- in the sparse tail both targeted estimates are higher by at most $0.01$ up to $t=0.86$ and lower from $t=0.87$ to $0.95$, and the initial's point value lies well inside the targeted intervals.

Without covariate, Pruitt Kernel differs most from Pruitt HAL just past the last treated-eye failure, where its fixed-bandwidth smoothing has the least data: at $t_2=0.85$ its treated-eye margin is $0.654$, against $0.671$ for the Kaplan--Meier estimate and for Pruitt HAL. Its largest difference from Pruitt Targeted HAL over the interior evaluation grid, $0.038$ at $(t_1,t_2)=(0.30,0.95)$, comes from the late drop of the targeted fit: there Pruitt Kernel and Pruitt HAL agree to $0.005$.

\begin{table}
\ylon
\centering
\caption{\yl{DRS data: treated-eye marginal survival $S(0,0.86)$ with its $V=20$ jackknife standard error (SE) and 95\% half-width ($t_{19,0.975}\cdot\widehat{SE}$); median 95\% CI width over the interior evaluation grid ($0<t_1,t_2<1$); and maximal CI width over the points of that grid in the late-treatment band $t_2\in[0.7,0.95]$ (``late band'').}}
\label{tab:drs-tail-supp}
{\footnotesize
\begin{tabular}{lccccc}
\toprule
Estimator & $S(0,0.86)$ & SE & Half-width & Median width & Max width, late band \\
\midrule
Pruitt Kernel (\textsc{nocov})        & 0.654 & 0.048 & 0.100 & 0.178 & 0.207 \\
Pruitt HAL (\textsc{nocov})           & 0.670 & 0.041 & 0.087 & 0.180 & 0.264 \\
Pruitt HAL (\textsc{with X})          & 0.669 & 0.043 & 0.090 & 0.178 & 0.207 \\
Pruitt Targeted HAL (\textsc{nocov})    & 0.680 & 0.038 & 0.079 & 0.181 & 0.297 \\
Pruitt Targeted HAL (\textsc{with X}) & 0.680 & 0.038 & 0.079 & 0.180 & 0.258 \\
\midrule
Kaplan--Meier (treated eye) & 0.671 & & & & \\
\bottomrule
\end{tabular}
}
\end{table}

\clearpage


\begin{thebibliography}{34}
\expandafter\ifx\csname natexlab\endcsname\relax\def\natexlab#1{#1}\fi

\bibitem[{Azzalini \& Capitanio(2003)}]{azzalini2003distributions}
\textsc{Azzalini, A.} \& \textsc{Capitanio, A.} (2003).
\newblock Distributions generated by perturbation of symmetry with emphasis on
  a multivariate skew {$t$}-distribution.
\newblock \textit{Journal of the Royal Statistical Society: Series B
  (Statistical Methodology)} \textbf{65}, 367--389.

\bibitem[{Betensky \& Finkelstein(1999)}]{betensky1999non}
\textsc{Betensky, R.~A.} \& \textsc{Finkelstein, D.~M.} (1999).
\newblock A non-parametric maximum likelihood estimator for bivariate interval
  censored data.
\newblock \textit{Statistics in Medicine} \textbf{18}, 3089--3100.

\bibitem[{Bibaut \& van~der Laan(2019)}]{bibaut2019fast}
\textsc{Bibaut, A.} \& \textsc{van~der Laan, M.~J.} (2019).
\newblock Fast rates for empirical risk minimization of the population risk.
\newblock \textit{Electronic Journal of Statistics} \textbf{13}, 3702--3730.

\bibitem[{Bickel(1988)}]{bickel1988}
\textsc{Bickel, P.~J.} (1988).
\newblock Some contributions to the theory of nonparametric estimation of
  multivariate survival functions.
\newblock In \textit{Statistical Decision Theory and Related Topics IV}.
  Springer.

\bibitem[{Cai \& van~der Laan(2020{\natexlab{a}})}]{cai2020nonparametric}
\textsc{Cai, W.} \& \textsc{van~der Laan, M.} (2020{\natexlab{a}}).
\newblock Nonparametric bootstrap inference for the targeted highly adaptive
  least absolute shrinkage and selection operator (lasso) estimator.
\newblock \textit{The international journal of biostatistics} \textbf{16},
  20170070.

\bibitem[{Cai \& van~der Laan(2020{\natexlab{b}})}]{cai2020one}
\textsc{Cai, W.} \& \textsc{van~der Laan, M.~J.} (2020{\natexlab{b}}).
\newblock One-step targeted maximum likelihood estimation for time-to-event
  outcomes.
\newblock \textit{Biometrics} \textbf{76}, 722--733.

\bibitem[{Campbell(1981)}]{campbell1981}
\textsc{Campbell, G.} (1981).
\newblock Nonparametric bivariate estimation with randomly censored data.
\newblock \textit{Biometrika} \textbf{68}, 417--422.

\bibitem[{Campbell \& F{\"o}ldes(1982)}]{campbell1982}
\textsc{Campbell, G.} \& \textsc{F{\"o}ldes, A.} (1982).
\newblock Large sample properties of nonparametric bivariate estimators with
  censored data.
\newblock In \textit{Nonparametric Statistical Inference}, B.~V. Gnedenko,
  M.~L. Puri \& I.~Vincze, eds. Amsterdam: North-Holland, pp. 103--122.

\bibitem[{Dabrowska(1988)}]{dabrowska1988}
\textsc{Dabrowska, D.~M.} (1988).
\newblock Kaplan--meier estimate on the plane.
\newblock \textit{Annals of Statistics} \textbf{16}, 1475--1489.

\bibitem[{Dempster et~al.(1977)Dempster, Laird \& Rubin}]{dempster1977maximum}
\textsc{Dempster, A.~P.}, \textsc{Laird, N.~M.} \& \textsc{Rubin, D.~B.}
  (1977).
\newblock Maximum likelihood from incomplete data via the em algorithm.
\newblock \textit{Journal of the Royal Statistical Society: Series B}
  \textbf{39}, 1--38.

\bibitem[{{Diabetic Retinopathy Study Research
  Group}(1976)}]{diabetic1976preliminary}
\textsc{{Diabetic Retinopathy Study Research Group}} (1976).
\newblock Preliminary report on effects of photocoagulation therapy.
\newblock \textit{American Journal of Ophthalmology} \textbf{81}, 383--396.

\bibitem[{Efron(1967)}]{efron1967}
\textsc{Efron, B.} (1967).
\newblock The two sample problem with censored data.
\newblock \textit{Proceedings of the Fifth Berkeley Symposium on Mathematical
  Statistics and Probability} \textbf{4}, 831--853.

\bibitem[{Gill(1983)}]{gill1983large}
\textsc{Gill, R.} (1983).
\newblock Large sample behaviour of the product-limit estimator on the whole
  line.
\newblock \textit{The annals of statistics} , 49--58.

\bibitem[{Gill(1989)}]{gill1989}
\textsc{Gill, R.~D.} (1989).
\newblock Non- and semi-parametric maximum likelihood estimators and the von
  mises method.
\newblock \textit{Scandinavian Journal of Statistics} \textbf{16}, 97--128.

\bibitem[{Gill(1992)}]{gill1992}
\textsc{Gill, R.~D.} (1992).
\newblock Multivariate survival analysis.
\newblock \textit{Theory of Probability and Its Applications} \textbf{37},
  18--31.

\bibitem[{Gill et~al.(1995)Gill, van~der Laan \& Wellner}]{gill1995inefficient}
\textsc{Gill, R.~D.}, \textsc{van~der Laan, M.~J.} \& \textsc{Wellner, J.~A.}
  (1995).
\newblock Inefficient estimators of the bivariate survival function for three
  models.
\newblock \textit{Annales de l'Institut Henri Poincar{\'e}, Probabilit{\'e}s et
  Statistiques} \textbf{31}, 545--597.

\bibitem[{Hanley \& Parnes(1983)}]{hanley1983}
\textsc{Hanley, J.~A.} \& \textsc{Parnes, M.~N.} (1983).
\newblock Nonparametric estimation of a multivariate distribution in the
  presence of censoring.
\newblock \textit{Biometrics} \textbf{39}, 129--139.

\bibitem[{Huster et~al.(1989)Huster, Brookmeyer \& Self}]{huster1989modelling}
\textsc{Huster, W.~J.}, \textsc{Brookmeyer, R.} \& \textsc{Self, S.~G.} (1989).
\newblock Modelling paired survival data with covariates.
\newblock \textit{Biometrics} \textbf{45}, 145--156.

\bibitem[{Langberg \& Shaked(1982)}]{langberg1982}
\textsc{Langberg, N.~A.} \& \textsc{Shaked, M.} (1982).
\newblock On the identifiability of multivariate life distribution functions.
\newblock \textit{Annals of Probability} \textbf{10}, 773--779.

\bibitem[{Li et~al.(2026)Li, Ertefaie \& van~der Laan}]{li2026v}
\textsc{Li, Y.}, \textsc{Ertefaie, A.} \& \textsc{van~der Laan, M.} (2026).
\newblock The {V}-fold jackknife for semiparametric inference: variance
  estimation, confidence intervals, and simultaneous confidence bands.
\newblock arXiv preprint arXiv:2607.22493.

\bibitem[{Prentice \& Cai(1992)}]{prentice1992covariance}
\textsc{Prentice, R.~L.} \& \textsc{Cai, J.} (1992).
\newblock Covariance and survivor function estimation using censored
  multivariate failure time data.
\newblock \textit{Biometrika} \textbf{79}, 495--512.

\bibitem[{Pruitt(1991)}]{pruitt1991strong}
\textsc{Pruitt, R.~C.} (1991).
\newblock Strong consistency of self-consistent estimators: general theory and
  an application to bivariate survival analysis.
\newblock Tech. rep., Technical report.

\bibitem[{Robins et~al.(2012)Robins, Li, Tchetgen \& van~der
  Vaart}]{robins2008higher}
\textsc{Robins, J.~M.}, \textsc{Li, L.}, \textsc{Tchetgen, E.~J.} \&
  \textsc{van~der Vaart, A.~W.} (2012).
\newblock Higher order influence functions and minimax estimation of nonlinear
  functionals.
\newblock \textit{Probability Theory and Related Fields} \textbf{153}, 1--45.

\bibitem[{Robins et~al.(2017)Robins, Mukherjee, van~der Vaart \&
  Ventura}]{robins2017minimax}
\textsc{Robins, J.~M.}, \textsc{Mukherjee, R.~F.}, \textsc{van~der Vaart, A.}
  \& \textsc{Ventura, V.} (2017).
\newblock Minimax estimation of a functional on a structured high-dimensional
  model.
\newblock \textit{The Annals of Statistics} \textbf{45}, 1951--1987.

\bibitem[{Rytgaard \& van~der Laan(2024)}]{rytgaard2024onestep}
\textsc{Rytgaard, H. C.~W.} \& \textsc{van~der Laan, M.~J.} (2024).
\newblock One-step targeted maximum likelihood estimation for targeting
  cause-specific absolute risks and survival curves.
\newblock \textit{Biometrika} \textbf{111}, 129--145.

\bibitem[{Tsai et~al.(1986)Tsai, Leurgans \& Crowley}]{tsai1986}
\textsc{Tsai, W.-Y.}, \textsc{Leurgans, S.} \& \textsc{Crowley, J.} (1986).
\newblock Nonparametric estimation of a bivariate survival function in the
  presence of censoring.
\newblock \textit{Annals of Statistics} \textbf{14}, 1351--1365.

\bibitem[{Turnbull(1976)}]{turnbull1976empirical}
\textsc{Turnbull, B.~W.} (1976).
\newblock The empirical distribution function with arbitrarily grouped,
  censored and truncated data.
\newblock \textit{Journal of the Royal Statistical Society: Series B
  (Methodological)} \textbf{38}, 290--295.

\bibitem[{van~der Laan \& Gruber(2016)}]{van2016one}
\textsc{van~der Laan, M.} \& \textsc{Gruber, S.} (2016).
\newblock One-step targeted minimum loss-based estimation based on universal
  least favorable one-dimensional submodels.
\newblock \textit{The international journal of biostatistics} \textbf{12},
  351--378.

\bibitem[{van~der Laan(1996{\natexlab{a}})}]{vanderlaanthesis}
\textsc{van~der Laan, M.~J.} (1996{\natexlab{a}}).
\newblock \textit{Efficient and Inefficient Estimation in Semiparametric
  Models}, vol. 114 of \textit{CWI Tracts}.
\newblock CWI.

\bibitem[{van~der Laan(1996{\natexlab{b}})}]{van1996efficient}
\textsc{van~der Laan, M.~J.} (1996{\natexlab{b}}).
\newblock Efficient estimation in the bivariate censoring model and repairing
  npmle.
\newblock \textit{The Annals of Statistics} \textbf{24}, 596--627.

\bibitem[{van~der Laan(1997)}]{vanderlaan1997nonparametric}
\textsc{van~der Laan, M.~J.} (1997).
\newblock Nonparametric estimators of the bivariate survival function under
  random censoring.
\newblock \textit{Statistica Neerlandica} \textbf{51}, 178--200.

\bibitem[{van~der Laan(2017{\natexlab{a}})}]{van2017generally}
\textsc{van~der Laan, M.~J.} (2017{\natexlab{a}}).
\newblock A generally efficient targeted minimum loss based estimator.
\newblock \textit{U.C. Berkeley Division of Biostatistics Working Paper Series}
  \textbf{400}.

\bibitem[{van~der Laan(2017{\natexlab{b}})}]{van2017uniform}
\textsc{van~der Laan, M.~J.} (2017{\natexlab{b}}).
\newblock Uniform consistency of the highly adaptive lasso estimator of
  infinite dimensional parameters.
\newblock \textit{U.C. Berkeley Division of Biostatistics Working Paper Series}
  \textbf{398}.

\bibitem[{Van~der Laan \& Rose(2018)}]{van2018targeted}
\textsc{Van~der Laan, M.~J.} \& \textsc{Rose, S.} (2018).
\newblock \textit{Targeted learning in data science}.
\newblock Springer.

\end{thebibliography}
\end{document}